\documentclass[12pt,a4paper]{article}
\usepackage[left=26mm,right=26mm,top=25mm,bottom=26mm]{geometry}
\usepackage{amsmath,amssymb,amsthm,mathtools}
\usepackage[colorlinks,linkcolor=teal,citecolor=teal,urlcolor=teal]{hyperref}
\usepackage{xcolor}
\usepackage{graphicx,booktabs,array,amsfonts,mathrsfs}
\usepackage{tikz}
\hypersetup{bookmarksnumbered=true,pdfauthor={Di Wu},pdftitle={The (p,p) Norm of aI+bH}}
\newsavebox{\angbox}
\newcommand{\fitdisplay}[1]{\begingroup\sbox{\angbox}{$\displaystyle #1$}%
\ifdim\wd\angbox>.935\linewidth\resizebox{.935\linewidth}{!}{\usebox{\angbox}}\else\usebox{\angbox}\fi\endgroup}
\newcommand{\program}[1]{\textnormal{\detokenize{#1}}}
\theoremstyle{definition}
\newtheorem{thm}{Theorem}[section]
\newtheorem{lem}[thm]{Lemma}
\newtheorem{prop}[thm]{Proposition}
\newtheorem{cor}[thm]{Corollary}
\newtheorem{ext}{Theorem}
\newtheorem{extprop}[ext]{Proposition}

\newtheorem{definition}[thm]{Definition}

\newcommand\R{\mathbb R}
\newcommand\C{\mathbb C}
\newcommand\T{\mathbb T}
\newcommand\hp{\theta_p}
\newcommand\dd{\mathrm d}
\newcommand\sg{\operatorname{sgn}}

\newcommand\SCE{\mathcal S}
\newcommand\Lop{\mathcal L}
\numberwithin{equation}{section}
\numberwithin{figure}{section}
\allowdisplaybreaks
\title{The $(p,p)$ Norm of $aI+bH$\\[3pt]\large Homogeneous Obstacles, a Three-Leaf Formula, and the Critical Radius}
\author{Di Wu\thanks{School of Science, Zhejiang University of Science and Technology,
Hangzhou 310023, P.R. China. E-mail address: \texttt{wudi08@mails.ucas.ac.cn}.
Supported by the National Natural Science Foundation of China (Grant No.~12001488).}}
\date{}
\begin{document}
\maketitle
\vspace{-8pt}

\begin{abstract}
Let $1<p<\infty$, $a,b\in\C$, and $\hp\coloneqq\pi/p$. Set
$q(t)\coloneqq|\cos t|^p$ and $R(t)\coloneqq|a\cos t+b\sin t|^p$.
For a discrete signed measure $\nu=\sum_j w_j\delta_{t_j}$, write $\nu(h)\coloneqq\sum_j w_j h(t_j)$. We prove that
\[
 \|aI+bH_\R:L^p(\R;\R)\to L^p(\R;\C)\|^p
 =B_3,\qquad
 B_j\coloneqq\max_{\nu\in\mathcal D_j}\frac{\nu(R)}{\nu(q)}
 \quad(j=2,3).
\]
Here $\mathcal D_2$ consists of the critical pairs $\delta_t+\delta_{t+\hp}$, while
$\mathcal D_3$ additionally contains the strict triples
\[
 \sin C\,\delta_{t_1}-\sin(A+C)\,\delta_{t_2}
 +\sin A\,\delta_{t_3},
 \qquad A=p(t_2-t_1),\quad C=p(t_3-t_2),
\]
with $t_1<t_2<t_3$, $0<A,C<\pi$, and $\pi<A+C<2\pi$.
The proof decomposes the leaf weights of any finite tree into a convex combination of root-preserving terms and a nonnegative combination of unrooted basic directions. If an unrooted direction has negative cost, one can choose a root and construct a sequence of trees with at most three leaves each whose costs tend to $-\infty$. A four-point counterexample shows that this need not be possible at a prescribed root.

For $p\ge2$, we always have $B_3=B_2$. For $1<p<2$, we establish a coefficient-wise finite one-variable criterion, and prove that for $a\ne0$ the equality $B_2=B_3$ holds on and outside the critical circle $|b/a|=\tau_c(p)$, and that $\tau_c(p)$ is the smallest radius guaranteeing equality across all phases. The proof of the exterior conclusion involves interval computations. In the strict regime, the norm is determined by three contact angles; for purely imaginary ratios, it reduces to a single-variable maximum. At the end of the paper we also derive a variational formula for complex inputs.
\end{abstract}

{\small\noindent\textbf{2020 Mathematics Subject Classification.} Primary 42A50;
Secondary 31A05, 26A51.\par}

\medskip
{\small\noindent\textbf{Remark:} The assertion in Theorem~\ref{mapmain} that ``for $1<p<2$, every coefficient on and outside the critical circle satisfies $B_2=B_3$'' relies on a computer-assisted interval proof, detailed in Appendices~\ref{rcomp}--\ref{highbox}. Showing that no smaller radius suffices requires only a purely imaginary counterexample; showing that the critical radius does suffice requires the interval verification described there. The remaining general conclusions of this paper do not depend on that verification. The fixed numerical example in Section~\ref{algebraic} and the numerical bounds in Appendix~\ref{appbound} involve only finitely many rational operations that can be checked item by item by hand.\par}

\clearpage
\section{Introduction}\label{sec:intro}

\subsection{Subharmonic functions and norm estimates}\label{subharmbasics}
\paragraph{Definition and local criterion.}
Let $\Omega\subset\C$ be a domain. An upper semicontinuous function
$U:\Omega\to[-\infty,\infty)$ that is not identically $-\infty$ is called \emph{subharmonic} if for every closed disk
$\overline{D(w,\rho)}\subset\Omega$ the circular sub-mean-value inequality holds:
\begin{equation*}
 U(w)\le \frac{1}{2\pi}\int_0^{2\pi}U(w+\rho e^{i\vartheta})\,\dd\vartheta .
\end{equation*}
One may equivalently replace the right-hand side by the area mean over the disk. In practice, for an upper semicontinuous function $U$, it suffices to find at each center $w$ a sequence of radii $\rho_n\downarrow0$ for which the circular sub-mean-value inequality holds; similarly, a single sequence of radii suffices when using area means. The sequence of radii may depend on the center.

To justify this local criterion, fix any closed disk $\overline{D(w_0,\rho_0)}\subset\Omega$, and let $h$ be harmonic on the open disk, continuous on the closed disk, and satisfy $U\le h$ on the boundary. If $U-h$ were positive at some interior point, then for sufficiently small $\epsilon>0$ the function
\[
 U(\zeta)-h(\zeta)+\epsilon\bigl(|\zeta-w_0|^2-\rho_0^2\bigr)
\]
would attain a positive maximum on the closed disk, necessarily at an interior point. At this point, choose a sufficiently small circle provided by the criterion. The mean of $U$ is at least its center value, the mean of $h$ equals its center value, and the mean of the quadratic term strictly exceeds its center value by $\epsilon\rho_n^2$, contradicting maximality. For area means, the excess is $\epsilon\rho_n^2/2$, yielding the same contradiction. Hence $U\le h$ inside the disk. Approximating $U$ on the boundary monotonically from above by continuous functions and taking their Poisson extensions yields the circular sub-mean-value inequality on the disk; integrating in the radius then gives the area version. In particular, subharmonicity is a local property. See Rad\'o \cite{Ra} and Ransford \cite{Ransford}, Chapter~2.

\paragraph{Holomorphic composition and subharmonic estimates.}
If $P:\Omega_1\to\Omega$ is holomorphic, then $U\circ P$ is subharmonic; if $P$ is constant and $U(P)=-\infty$, the composition is identically $-\infty$ and can be handled directly in sub-mean-value inequalities. When $P$ is nonconstant, near each point we may introduce local analytic coordinates in which $P$ takes the form $P(w)+\xi^m$, where $m$ is the local multiplicity. The maximum principle argument above applies verbatim to any bounded open set whose closure is compactly contained in the domain (by subtracting a sufficiently large constant from the quadratic term). Transporting test disks and harmonic comparison functions via biholomorphic coordinate changes shows that subharmonicity is preserved under such changes of variables. Consequently, the power map is handled away from branch points by local inverses, and only branch points need separate inspection. At $\xi=0$, the image of $|\xi|=\rho$ traverses the circle of radius $\rho^m$ uniformly $m$ times, so the sub-mean-value inequality is precisely that of $U$ at $P(w)$. This is why sub-mean-value inequalities apply to compositions with analytic polynomials throughout the paper.

\paragraph{The Hilbert transform and the obstacle.}
We equip $\R$ with Lebesgue measure and $\T=\R/\mathbb Z$ with normalized Haar measure, and use $e^{-2\pi i t\xi}$ as the Fourier transform kernel. The Hilbert transform on the line and the conjugate function operator on the circle are defined by
\[
 H_{\R}u(t)\coloneqq \frac1\pi\lim_{\varepsilon\downarrow0}
 \int_{|s|>\varepsilon}\frac{u(t-s)}s\,\dd s,\qquad
 \widehat{H_{\T}u}(j)\coloneqq -i\sg(j)\widehat u(j),\quad \sg(0)=0.
\]
The multiplier on the line is $-i\sg(\xi)$. We rely on the classical boundedness of both operators on $L^p$ for $1<p<\infty$, and omit the subscript on $H$ when the domain is clear from context. Write $N_{\mathbb F}(T)$ for the operator norm from $L^p(\mathbb F)$ inputs to complex-valued outputs, where $\mathbb F=\R$ or $\C$ specifies the input scalar field and the underlying measure space is indicated separately. Matrices use the corresponding $\ell^p$ convention. The quantities sought in this paper are
\begin{align*}
 B_{p,a,b}&\coloneqq N_{\R}(aI+bH_{\R}),\\
 B(p,a,b)&\coloneqq B_{p,a,b}^{\,p}
 =\inf\{B\ge0:\ \|(aI+bH_{\R})u\|_p^p\le B\|u\|_p^p\ \text{for all real }u\}.
\end{align*}
Both $B_2$ and $B_3$ below are compared with the second line. When written simply as $B$, the symbol denotes a candidate inequality constant or its optimal value, always in units of the $p$-th power of the norm.
Throughout, we write $z=x+iy=r e^{i\theta}$ and $\hp\coloneqq \pi/p$. For a candidate $B$, set
\[
 F_B(z)\coloneqq B|x|^p-|ax+by|^p=r^pf_B(\theta),
\]
\[
 q(t)\coloneqq |\cos t|^p,\quad R(t)\coloneqq |a\cos t+b\sin t|^p,\quad f_B\coloneqq Bq-R.
\]
A real trigonometric polynomial $u$ and its conjugate form the boundary values $u+iH_{\T}u$ of an analytic polynomial $P$. If there exists a subharmonic function $G\le F_B$ with $G(P(0))\ge0$, then the circular sub-mean-value inequality for $G\circ P$ gives
\[
 0\le G(P(0))\le \int_\T G(u+iH_\T u)\le\int_\T F_B(u+iH_\T u).
\]
The middle circular mean is precisely the normalized integral over $\T$. Cole's theorem provides the converse. Thus we can first identify which constants $B$ necessarily fail, and then determine whether excluding all failures produces a minorant.

\subsection{Real ratios and norms on real versus complex inputs}\label{mzsection}
For arbitrary complex coefficients, define the maximum of the critical two-point quotient by
\[
 B_2(p,a,b)\coloneqq\max_{t\in[0,\pi]}\frac{R(t)+R(t+\hp)}{q(t)+q(t+\hp)}.
\]
The two cosines cannot vanish simultaneously since $0<\hp<\pi$. The quotient is continuous and $\pi$-periodic, so the maximum is attained. We often suppress the arguments.
\begin{ext}[HKV \cite{HKV}, Theorem~4.1 and Corollary~4.4; DGZ \cite{DGZ}, Theorem~1]
For real coefficients $a,b$, the optimal inequality constant for real inputs on both the line and the circle is $B_2$.
\end{ext}
Formula (4.2) of HKV expresses this quotient in terms of a phase; reversing the sign of the phase simply reflects the variable and swaps the two points. DGZ gives a direct proof on the line, and after Theorem~1 (\cite{DGZ}, p.~2) uses the Marcinkiewicz--Zygmund theorem to reduce to real inputs. We clarify here for which complex coefficients that reduction remains valid.

\paragraph{Vector-valued extension and complexification.}
Let $X,Y$ be $\sigma$-finite measure spaces and let $T:L^p(X;\R)\to L^p(Y;\R)$ be a bounded real-linear operator of norm $M$. The Marcinkiewicz--Zygmund theorem \cite{MZ} with equal exponents yields
\[
 \left\|\left(\sum_{j=1}^m |Tu_j|^2\right)^{1/2}\right\|_{L^p(Y)}
 \le M\left\|\left(\sum_{j=1}^m |u_j|^2\right)^{1/2}\right\|_{L^p(X)}
 \qquad (u_j\ \text{real-valued}).
\]
The sharp constant here is exactly $M$; keeping a single component and taking the supremum recovers the reverse bound. See Grafakos \cite{Gr}, p.~386, Theorem~5.5.1(a) (real-valued part with $q=p$), and p.~401, Exercise~5.5.7.

To make the constant explicit, take independent real standard normal variables $g_1,\ldots,g_m$ and put $c_p=\mathbb E|g_1|^p$. For real numbers $v_j$, the linear combination $\sum_j g_j v_j$ has the same distribution as $(\sum_j v_j^2)^{1/2}g_1$. Applying this identity pointwise and invoking Tonelli's theorem gives
\begin{align*}
 c_p\int_Y\Big(\sum_j|Tu_j|^2\Big)^{p/2}
 &=\mathbb E\bigg\|T\Big(\sum_jg_ju_j\Big)\bigg\|_p^p\\
 &\le M^p\,\mathbb E\Big\|\sum_jg_ju_j\Big\|_p^p
 =M^pc_p\int_X\Big(\sum_j|u_j|^2\Big)^{p/2}.
\end{align*}
Canceling $c_p>0$ yields the stated inequality. Truncating and applying monotone convergence shows that the componentwise extension $T\otimes I_{\ell^2}:L^p(X;\ell^2_\R)\to L^p(Y;\ell^2_\R)$ also has norm $M$.

Taking just two components $u,v$, define $T_\C(u+iv)=Tu+iTv$. Since $Tu$ and $Tv$ are real-valued,
\[
 \|T_\C(u+iv)\|_p
 =\big\|(|Tu|^2+|Tv|^2)^{1/2}\big\|_p
 \le M\big\|(u^2+v^2)^{1/2}\big\|_p=M\|u+iv\|_p .
\]
Restricting to $v=0$ gives $\|T_\C\|=M$. For the two-component statement alone, one may alternatively apply the real inequality to $u\cos\theta-v\sin\theta$ and average over $\theta\in[0,2\pi]$; because $Tu$ and $Tv$ are real, both sides pick up the exact same factor $(2\pi)^{-1}\int_0^{2\pi}|\cos\theta|^p\,\dd\theta$.

\paragraph{Coefficients with real ratio.}
The condition $\Im(\overline a b)=0$ is equivalent to the existence of $|\lambda|=1$ and $a_0,b_0\in\R$ such that $(a,b)=\lambda(a_0,b_0)$. When $a\ne0$ this simply means $b/a\in\R$, with $\lambda=a/|a|$; when $a=0\ne b$, take $\lambda=b/|b|$; when both vanish, $\lambda$ is arbitrary. Because $H$ preserves real-valued functions on both $\R$ and $\T$, the preceding argument applies to $T=a_0I+b_0H$. Multiplying by $\lambda$ changes neither the output modulus nor the two-point quotient, so on both spaces we have
\begin{equation}
 {\quad N_\C(aI+bH)=N_\R(aI+bH)=B_2(p,a,b)^{1/p}
          \quad\bigl(\Im(\overline a b)=0\bigr).\quad}
 \label{eq:mzphase}
\end{equation}
If no common phase can be factored out, then $aI+bH$ need not map real functions to real functions, so the modulus-squared identity fails; $I+iH$ at $p=2$ is an example where the two norms differ (see below).

\subsection{Known results for special coefficients}
Set $p'\coloneqq p/(p-1)$ and $p^*\coloneqq \max(p,p')$. All quantities in this subsection are operator norms themselves. M.~Riesz's conjugate function theorem \cite{Riesz} establishes boundedness for $1<p<\infty$, so estimates proved on trigonometric polynomials extend to all of $L^p$. Determining sharp constants is a further problem. The following three examples also serve to check our frequency conventions and input classes.

\paragraph{The pure Hilbert transform.}
Pichorides' constant \cite{Pi} is $\cot(\pi/(2p^*))$; real coefficients preserve real values, so real and complex inputs give the same norm. The introduction of HKV (p.~238) also reviews the earlier results of Gohberg--Krupnik for $p=2^n$ and the work of Cole.

\paragraph{$I+i\tau H$ on real inputs.}
For real $u$, the output modulus is exactly $(u^2+\tau^2(Hu)^2)^{1/2}$. When $p\ge2$, the triangle inequality in $L^{p/2}$ gives
\[
 \|(I+i\tau H)u\|_p^2
 \le\|u\|_p^2+\tau^2\|Hu\|_p^2
 \le(1+\tau^2\cot^2(\pi/(2p)))\|u\|_p^2 .
\]
Evaluating the critical two-point quotient at $\pi/2\pm\pi/(2p)$ yields the matching lower bound; this is HKV Theorem~5.2, equation~(5.7). For $p<2$, $p/2<1$ so the triangle inequality in $L^{p/2}$ fails, and Section~\ref{sec:pure} computes the norm from the three-point quotient. In particular, for $\tau=1$, combining HKV Theorem~5.5 on $1<p<2$ with the lower bound at $\pm\pi/(2p)$ and the $p\ge2$ formula yields
\[
 N_\R(I+iH)=
 \begin{cases}\sec(\pi/(2p)),&1<p\le2,\\
 \csc(\pi/(2p)),&2\le p<\infty
 \end{cases}
 =\csc(\pi/(2p^*)).
\]
Estimates relating real parts and moduli of analytic functions can be compared with Ess\'en \cite{Es}, Sections~1--2, and Verbitsky \cite{Ve} (cited as [V] in \cite{HKV}) on real and imaginary parts of Hardy space functions. The identity above can be checked directly by substitution; general complex ratios do not fall under those two papers.
Now consider $1<p<2$ with parameter $\tau\ge0$. The pair $\pm\pi/(2p)$ symmetric about zero gives the candidate norm $(1+\tau^2\tan^2(\pi/(2p)))^{1/2}$. HKV Theorems~5.3 and~5.5 establish the matching upper bound for $\tau\ge\sqrt{1-p/3}$ or $\tau_c(p)\le\tau\le1$, where the threshold equation is given in Section~\ref{sec:pure}. For $0<\tau<\tau_c(p)$, HKV excludes this symmetric candidate; that alone does not rule out a translated critical pair achieving the true norm, which requires comparing against the entire maximum $B_2$.

\paragraph{$I+iH$ on complex inputs.}
On the line, the multiplier is $1+\sg\xi$, which agrees almost everywhere with twice the positive-frequency projection. The Riesz projection constant of Hollenbeck--Verbitsky \cite{HV} gives $N_\C(I+iH)=2\csc(\pi/p)$ (see also HKV (1.9)). On the circle, $I+iH_\T$ multiplies the zero frequency by $1$, whereas twice the projection retaining the constant term multiplies it by $2$, so they are not literally the same operator. Section~\ref{sec:transfer} removes this discrepancy via zero-mean transference. At $p=2$, the two norms are $\sqrt2$ and $2$, already distinct.

\paragraph{The Gohberg--Krupnik lower bound for complex inputs.}
Set $D_\pm\coloneqq (|a-ib|\pm |a+ib|)/2$. The Gohberg--Krupnik estimate \cite{GK}, cited as (1.8) on p.~240 of HKV \cite{HKV}, states that
\[
 N_\C(aI+bH_\R)\ge
 \sqrt{|b|^2\cot^2\hp+D_-^2}+\sqrt{|b|^2\cot^2\hp+D_+^2}.
\]
Both the pure Hilbert transform and $I+iH$ above attain equality. In general, a strictly larger lower bound may occur. For instance, when $p=4$ and $a=b=1$, the right-hand side is $1+\sqrt3$, whereas the matrix in the next subsection maps $(1,-1)$ to $(2+\sqrt2,\sqrt2)$, so the fourth power of its norm is at least
\[
 \frac{(2+\sqrt2)^4+(\sqrt2)^4}{2}=36+24\sqrt2>(1+\sqrt3)^4.
\]
This shows that the earlier lower bound differs in general from the matrix-induced norm. Below we prove the matrix comparison separately for each input field.

\paragraph{Literature on transference and subharmonic methods.}
de Leeuw \cite{Leeuw} is one of the foundational references on multiplier restriction. Berkson--Gillespie \cite{BG}, Theorem~(3.8), treats multipliers taking two constant values on the positive and negative half-lines, allowing the zero frequency on the circle to lie on the connecting segment; here the two values are $a-ib$ and $a+ib$, with midpoint $a$. Results for general complex multipliers do not automatically cover our real-input restriction, so Section~\ref{sec:transfer} rewrites the tests and limits following Grafakos \cite{Gr}. The preface and Chapters~7--8 of Gamelin \cite{Ga} locate Cole's conjugate-operator theory. The polynomial criterion actually invoked here is HKV Theorem~2.1; the continuous version is proved separately.

Rad\'o \cite{Ra}, pp.~1--12, treats the definition, integral means, and construction of subharmonic functions. Levin \cite{Le}, Section~7.3 and Sections~8.1--8.2, relates angular-domain comparisons, trigonometric convexity, and homogeneous subharmonic functions. In particular, Section~8.2 already studies trigonometric convexity on arbitrary open intervals, including upper envelopes, propagation of $-\infty$, and continuity. We start from this classical interval formulation and focus on finite-tree decompositions and which obstacles admit finite minorants.

\subsection{Norm lower bounds}
For a fixed field $\mathbb F=\R$ or $\C$, denote by $N_{\rm mat},N_{\rm line},N_{\rm circ},N_{\rm zero}$ the norms of the matrix, the line operator, the circle operator, and its restriction to zero-mean functions, respectively, always allowing complex-valued outputs. In this subsection we prove
\[
 N_{\rm mat}\ \underset{\text{homogeneous truncation}}{\le}\ N_{\rm line}\
 \underset{\text{stereographic projection}}{\le}\ N_{\rm zero}\
 \underset{\text{subspace inclusion}}{\le}\ N_{\rm circ}.
\]
Thus the same matrix lower bound applies to both circle problems. Proposition~\ref{transfer} (Section~\ref{sec:transfer}) will establish equality of the last three norms via two-way multiplier transference. The stereographic projection in Proposition~\ref{sphere} supplies only one direction in the chain. Note that the one-variable three-point formula for real inputs does not transfer to complex inputs.

\subsubsection{Matrix lower bound}
\begin{prop}[Truncated homogeneous test functions]\label{lower}
For all complex coefficients and each $\mathbb F\in\{\R,\C\}$,
\[
 N_{\mathbb F}(aI+bH_\R)\ge N_{\mathbb F}(aI+b\mathfrak h),\qquad
 \mathfrak h\coloneqq \begin{pmatrix}\cot\hp&-\csc\hp\\ \csc\hp&-\cot\hp\end{pmatrix}.
\]
\end{prop}
\begin{proof}
Let $g_-,g_+$ denote the functions equal to $|x|^{-1/p}$ on the negative and positive half-lines, respectively, and zero on the opposite half-line. Neither lies in $L^p$. Following \cite{DCL}, equations~(10)--(13), set $A_\delta=\{\delta<|x|<1/\delta\}$ and define
\[
 \phi_\delta=|x|^{-1/p}\mathbf1_{A_\delta},\qquad
 \psi_\delta=|x|^{-1/p}\sg x\,\mathbf1_{A_\delta},
 \qquad \|\phi_\delta\|_p=\|\psi_\delta\|_p=(-4\log\delta)^{1/p}.
\]
By Lemma~2 of \cite{DCL} (equations~(22a)--(22b)),
\[
 H_\R\phi_\delta=\tan\tfrac{\pi}{2p}\,\psi_\delta+r_\delta,\qquad
 H_\R\psi_\delta=-\cot\tfrac{\pi}{2p}\,\phi_\delta+s_\delta,
\]
where $\|r_\delta\|_p,\|s_\delta\|_p\le K$ with $K$ independent of $\delta$. The Hilbert transform in \cite{DCL} is $\frac1\pi\mathrm{pv}\int f(x)/(\zeta-x)\,\dd x$, which matches the sign convention of $H_\R$ here.

Given any nonzero $\mathbf c=(c_-,c_+)^{\mathsf T}\in\mathbb F^2$, set $\alpha\coloneqq(c_-+c_+)/2$, $\beta\coloneqq(c_+-c_-)/2$, and $u_\delta\coloneqq(c_-g_-+c_+g_+)\mathbf1_{A_\delta}=\alpha\phi_\delta+\beta\psi_\delta$. Then
\[
 \|u_\delta\|_p^p=(|c_-|^p+|c_+|^p)\,2\log(1/\delta)
 =\|\mathbf c\|_p^p\,2\log(1/\delta),
\]
and
\[
 (aI+bH_\R)u_\delta
 =(a\alpha-b\beta\cot\tfrac{\pi}{2p})\phi_\delta
 +(a\beta+b\alpha\tan\tfrac{\pi}{2p})\psi_\delta
 +b(\alpha r_\delta+\beta s_\delta).
\]
Using $\csc\hp-\cot\hp=\tan\tfrac{\pi}{2p}$ and $\cot\hp+\csc\hp=\cot\tfrac{\pi}{2p}$, when the part outside $b(\alpha r_\delta+\beta s_\delta)$ is expressed back in $(g_-,g_+)$ coordinates, its coefficient vector is precisely $(aI+b\mathfrak h)\mathbf c$, whose $L^p$ norm equals $\|(aI+b\mathfrak h)\mathbf c\|_p\bigl(2\log(1/\delta)\bigr)^{1/p}$. Since $|\alpha|+|\beta|\le|c_-|+|c_+|$, the reverse triangle inequality yields
\[
 \left|\frac{\|(aI+bH_\R)u_\delta\|_p}{\|u_\delta\|_p}
 -\frac{\|(aI+b\mathfrak h)\mathbf c\|_p}{\|\mathbf c\|_p}\right|
 \le\frac{2^{1-1/p}|b|K}{(2\log(1/\delta))^{1/p}}.
\]
The right-hand side is independent of $\mathbf c$. Letting $\delta\downarrow0$ and taking the supremum proves the proposition. Choosing $\mathbf c=(1,1)$ and $(-1,1)$ recovers $\phi_\delta$ and $\psi_\delta$; for $a=0,b=1$, these two tests give equations~(14a) and~(14b) of \cite{DCL}, Lemma~1, for $1<p\le2$ and $2\le p<\infty$, respectively.
\end{proof}

\paragraph{Homogeneous kernels and extremal sequences.}
Let $Tf(x)=\int_0^\infty K(x,y)f(y)\,\dd y$, where $K\ge0$ and $K(cx,cy)=c^{-1}K(x,y)$ for all $c>0$. Set $p'=p/(p-1)$ and assume $k(t)=K(1,e^t)e^{t/p'}$ is integrable. The isometry $Uf(s)=e^{s/p}f(e^s)$ gives
\[
 UTU^{-1}g(s)=\int_\R k(t)g(s+t)\,\dd t .
\]
Hence $\|T\|\le\|k\|_1$. Taking $g=\mathbf1_{[-L,L]}$, the output on $|s|\le L-A$ is at least $\int_{-A}^A k$. Letting $L\to\infty$ and then $A\to\infty$ yields the reverse inequality, with extremal sequence $x^{-1/p}\mathbf1_{(e^{-L},e^L)}$. Both the Hardy kernel $x^{-1}\mathbf1_{0<y<x}$ and the Hilbert integral kernel $(x+y)^{-1}$ satisfy these assumptions.

Consider the uncentered Hardy--Littlewood maximal operator $M$ on $\R$. By the main theorem of Grafakos and Montgomery-Smith \cite{GMS}, $C=\|M\|_p$ is the positive root of
\[
 (p-1)C^p-pC^{p-1}-1=0 .
\]
Set $r=C^{-p}$. For $x>0$, averaging $|y|^{-1/p}$ over $[-rx,x]$ gives $p'(1+r^{1/p'})x^{-1/p}/(1+r)=Cx^{-1/p}$. For $\phi_\delta$, when $L\delta<x<1/\delta$ and $L>1/r$, deleting $|y|\le\delta$ reduces the average by at most $2p'L^{-1/p'}x^{-1/p}$. The negative half-line follows by reflection. Integrating, letting $\delta\downarrow0$, and then $L\to\infty$ confirms extremality.

The distributional kernel $a\delta_0+(b/\pi)\operatorname{pv}(1/x)$ of $aI+bH$ is likewise homogeneous of degree $-1$. For real inputs, the uniform error bound above shows that even if the real coefficients on the two half-lines are allowed to vary with $\delta$, the optimal limiting quotient of this truncated family is only $B_2^{1/p}$. In the strict regime of Corollary~\ref{imagcut}, it cannot produce an extremal sequence.

\paragraph{Two comparisons and the spectral radius.}
Separating the two cases of Proposition~\ref{lower}, set $T\coloneqq aI+bH_\R$ and $A_0\coloneqq aI+b\mathfrak h$. Then
\begin{align*}
 \text{(i)}\quad\|T\|_{L^p(\R;\R)\to L^p(\R;\C)}
 &\ge\|A_0\|_{\ell^p(\R^2)\to\ell^p(\C^2)},\\
 \text{(ii)}\quad\|T\|_{L^p(\R;\C)\to L^p(\R;\C)}
 &\ge\|A_0\|_{\ell^p(\C^2)\to\ell^p(\C^2)}.
\end{align*}
Since $\mathfrak h^2=-I$ and $\operatorname{tr}\mathfrak h=0$, its complex eigenvalues are $\pm i$. Testing only the corresponding eigenvectors in (ii) reduces to the weaker spectral-radius bound
$\rho(A_0)=\max\{|a+ib|,|a-ib|\}$. For example, when $a=0,b=1,p\ne2$, the spectral radius is $1$, whereas the first column already has $\ell^p$ length at least $\csc\hp>1$. We do not classify equality cases here.

\subsubsection{Stereographic projection and the line-to-circle comparison}
\begin{prop}\label{sphere}
For both input fields, the operator norm on the line does not exceed the norm restricted to zero-mean functions on the circle. Below is a direct proof without Fourier sampling.
\end{prop}
\begin{proof}
Parameterize the circle by the angle $\theta\in(-\pi,\pi)$ with probability measure $\dd\theta/(2\pi)$. The conjugate kernel is $\cot((\theta-\varphi)/2)$, truncated symmetrically in circular distance. This sign is verified by the Abel kernel $2\sum_{j\ge1}r^j\sin(j\theta)=2r\sin\theta/(1-2r\cos\theta+r^2)$: its positive-frequency multiplier is $-ir^j$, its negative-frequency multiplier is the conjugate, and subtracting the value at the center allows smoothness to pass to the principal value.

Set $\vartheta(v)=2\arctan v$, so $\dd\theta/(2\pi)=\dd v/[\pi(1+v^2)]$. Fix $f\in C_c^\infty(\R;\mathbb F)$ and define $g_L(\vartheta(L+t))\coloneqq f(t)$. Since $f$ is compactly supported, $g_L$ vanishes identically near the omitted point of the circle and extends smoothly. By the half-angle difference identity,
\[
 \frac{1+(L+t)(L+s)}{(t-s)(1+(L+s)^2)}
 =\frac1{t-s}+\frac{L+s}{1+(L+s)^2}.
\]
The sign of the first term corresponds to writing the output angle before subtracting the integration angle.

For fixed $L,t$, removing an arc of radius $\varepsilon$ on the circle removes an interval $(t-\delta_-,t+\delta_+)$ on the line. By Taylor expansion of $\tan(\theta/2)$ at that point,
$\delta_\pm=\tfrac12(1+(L+t)^2)\varepsilon+O_{L,t}(\varepsilon^2)$.
In the singular term, $f(s)-f(t)$ cancels the denominator singularity, and the difference between the constant term and the symmetric truncation has absolute value $|f(t)\log(\delta_+/\delta_-)|\to0$. Taking the principal value for each $L$ and then letting $L\to\infty$ gives
\[
 H_\T g_L(\vartheta(L+t))=H_\R f(t)+
 \frac1\pi\int_\R f(s)\frac{L+s}{1+(L+s)^2}\,\dd s.
\]
The final term is independent of $t$ and is $O_f(L^{-1})$ since the support of $f$ is fixed.

Put $m_L\coloneqq \int_\T g_L$. Changing variables gives $m_L=O_f(L^{-2})$. Define $u_L\coloneqq g_L-m_L$, which preserves the input field, has zero mean, and satisfies $H_\T u_L=H_\T g_L$. The normalized inputs satisfy
\[
 \pi L^2\|g_L\|_p^p=\int_\R |f(t)|^p\frac{L^2}{1+(L+t)^2}\,\dd t
 \longrightarrow\|f\|_p^p,\qquad
 (\pi L^2)^{1/p}|m_L|=O_f(L^{2/p-2})\to0.
\]
The first limit uses uniform convergence on the compact support of $f$, and the second uses $p>1$. By the triangle inequality, $u_L$ has the same normalized limit. If the restricted norm is $N_0$, then
\begin{align*}
 \|(aI+bH_\R)f\|_p^p
 &\le\liminf_{L\to\infty}\int_\R
 |(aI+bH_\T)u_L(\vartheta(L+t))|^p
 \frac{L^2}{1+(L+t)^2}\,\dd t\\
 &\le N_0^p\|f\|_p^p .
\end{align*}
The first inequality follows from pointwise convergence and Fatou's lemma; it requires neither compact support of the output nor uniform boundedness of the weight on the whole line. Density completes the proof. This argument establishes the upper bound on the line; the reverse inequality is supplied by Gaussian restriction in Section~\ref{sec:transfer}.
\end{proof}

\subsection{Difficulties of the angular obstacle and outline of the paper}

By Proposition~\ref{transfer} and Cole's theorem, the optimal constant is the least $B$ for which the angular obstacle $f_B$ admits a finite $p$-sine-convex minorant. We call the distribution $\Lop g=g''+p^2g$ the \textbf{curvature} of $g$; $p$-sine-convexity is equivalent to nonnegative curvature. HKV \cite{HKV}, Theorem~3.5, Corollary~3.6, and Theorem~3.7, construct minorants using sign patterns and contact conditions in specific sectors. General existence problems allow much more complex sign changes: for instance, $1+\varepsilon\cos(2nt)$ with $0<\varepsilon<1$ admits the zero minorant, while its curvature $p^2+\varepsilon(p^2-4n^2)\cos(2nt)$ can have arbitrarily many sign changes.

The remainder of the paper is organized as follows. Section~\ref{sec:phi} formulates local interpolation as the growth of finite trees and establishes the short-interval formula. Section~\ref{sec:trees} proves that on any long interval, checking whether tree costs are bounded below at every root reduces to two families of unrooted basic measures (Theorem~\ref{main} and Proposition~\ref{treebound}), and gives four-point counterexamples showing that a fixed original root generally does not yield a divergent three-leaf sequence (Propositions~\ref{seqfour} and~\ref{sameroot}). Section~\ref{sec:norm} applies this criterion to the obstacle $Bq-R$ to establish the real-input norm formula $B=B_3$ and its matrix-family formulation (Theorem~\ref{norm} and Corollary~\ref{family}). Section~\ref{sec:twopoint} studies the range of validity of the two-point formula and evaluates the norm in the strict regime: it proves $B_3=B_2$ for all $p\ge2$ (Theorem~\ref{C2}), and for $1<p<2$ establishes the finite one-variable criterion for all equality parameters (Theorem~\ref{all}), the exact formula for purely imaginary ratios (Theorem~\ref{pure}), the unique three-contact equations in the strict regime (Theorem~\ref{unique}), and the smallest radius ensuring equality for all phases (Theorem~\ref{mapmain}). Section~\ref{complex} establishes the variational formula for complex inputs and deduces the real-input norm of the discrete Hilbert transform (Theorem~\ref{cnorm} and Corollary~\ref{dresult}). Appendix~\ref{appbound} supplies the endpoint inequalities needed for the second-moment estimate when $2<p<3$, and Appendices~\ref{rcomp}--\ref{highbox} provide the endpoint bounds and interval verifications for the uniform-radius theorem.

\section{Multiplier transfer on subspaces and Cole's theorem}\label{sec:transfer}
In the preceding section we obtained a matrix lower bound on the line. To determine when this lower bound is sharp, we need to relate the norms on the whole line, on the whole circle, and on the mean-zero subspace of the circle. Among the three, the mean-zero space is the most convenient for Cole's test, because the center of an analytic polynomial is fixed at zero.

\subsection{Gaussian restriction from the line to the circle}
\begin{ext}[Grafakos \cite{Gr}, Section~4.3.2 (pp.~275--280), one-dimensional form of Theorems~4.3.7 and~4.3.10]
Let $m$ be bounded and measurable, let $T_m$ be the Fourier multiplier on the line, and let $S_L$ be the multiplier on the circle with symbol $m(j/L)$. If at every sampling point $j/L$ the average of $m$ over shrinking symmetric intervals converges to the prescribed value at that point, and $T_m$ is bounded on $L^p$, then $\|S_L\|\le\|T_m\|$. If $m$ is Riemann integrable on compact intervals and $\sup_{L>0}\|S_L\|<\infty$, then $\|T_m\|\le\sup_{L>0}\|S_L\|$.
\end{ext}
Here we need only the forward direction at $L=1$; general $L$ follows by dilation. To justify restricting the inputs, set $p'=p/(p-1)$ and $W_\varepsilon(t)\coloneqq e^{-\pi\varepsilon t^2}$. Lemmas~4.3.8 and~4.3.9 and equation~(4.3.13) of \cite{Gr} yield
\[
 \langle S_1P,Q\rangle=\lim_{\varepsilon\downarrow0}\sqrt{\varepsilon}
 \langle T_m(PW_{\varepsilon/p}),QW_{\varepsilon/p'}\rangle,\quad
 \lim_{\varepsilon\downarrow0}\sqrt{\varepsilon}\|PW_{\varepsilon/p}\|_p^p=\|P\|_{L^p(\T)}^p.
\]
The dual side uses $p'$. If we estimate only real inputs, it suffices to take the trigonometric polynomial $P$ to be real-valued; multiplying by a real Gaussian preserves reality. The dual test function $Q$ must be allowed to be complex-valued so as to detect the full norm of the complex output. For complex inputs, both $P$ and $Q$ are arbitrary complex-valued trigonometric polynomials. This gives the two forward inequalities separately. Note that multiplying by a Gaussian does not in general preserve zero integral, so this step uses only the bound on the full line.

\begin{proof}[Proof of Gaussian restriction]
Call $m$ regular at $\xi_0$ if
$(2h)^{-1}\int_{-h}^h m(\xi_0+s)\,\dd s\to m(\xi_0)$. Here we use the complex average; if one replaced it by the average of the absolute difference, the sign function would fail at the origin. Set $K_\delta(s)\coloneqq \delta^{-1}e^{-\pi s^2/\delta^2}$. Writing
$A(h)=\int_{-h}^h[m(\xi_0+s)-m(\xi_0)]\,\dd s$, we have $A(h)=o(h)$ and $|A(h)|\le4\|m\|_\infty h$ (choosing a pointwise bounded representative). Integration by parts gives
\[
 (K_\delta*m)(\xi_0)-m(\xi_0)
 =-\int_0^\infty K_\delta'(h)A(h)\,\dd h
 =\int_0^\infty 2\pi v^2e^{-\pi v^2}\frac{A(\delta v)}{\delta v}\,\dd v\to0.
\]
The boundary terms vanish by the linear growth and Gaussian decay, and the limit follows by dominated convergence.

Write $P=\sum c_j e^{2\pi ijt}$ and $Q=\sum d_k e^{2\pi ikt}$ as finite sums, and set $\alpha=1/p$, $\beta=1/p'$, so that $\alpha+\beta=1$. Using $\widehat W_{\varepsilon\alpha}=K_{\sqrt{\varepsilon\alpha}}$, the coefficient of $c_j\overline{d_k}$ in the pairing is
\begin{align*}
 &\sqrt\varepsilon\int m(\xi) K_{\sqrt{\varepsilon\alpha}}(\xi-j)
 K_{\sqrt{\varepsilon\beta}}(\xi-k)\,\dd\xi\\
 &\qquad=e^{-\pi(j-k)^2/\varepsilon}
 (m*K_{\sqrt{\varepsilon\alpha\beta}})(\beta j+\alpha k).
\end{align*}
Completing the square uses $\beta(\xi-j)^2+\alpha(\xi-k)^2=(\xi-\beta j-\alpha k)^2+\alpha\beta(j-k)^2$. If $j\ne k$, the convolution is bounded while the prefactor tends to zero; if $j=k$, regularity yields $m(j)$. Finite summation therefore gives $\sum_j m(j)c_j\overline{d_j}$.

For any continuous periodic function $V$, $\sqrt\varepsilon\int_\R V W_\varepsilon\to\int_\T V$. One checks this first frequency by frequency, obtaining $e^{-\pi j^2/\varepsilon}$, and then approximates $V$ uniformly by trigonometric polynomials; since both integration weights have total mass one, the error on either side is bounded by the uniform error. Taking $V=|P|^p$ and $|Q|^{p'}$ and letting $N$ be the bound on the line for the chosen input class, we obtain
\[
 |\langle S_1P,Q\rangle|\le N\lim_{\varepsilon\downarrow0}
 (\sqrt\varepsilon\|PW_{\varepsilon/p}\|_p^p)^{1/p}
 (\sqrt\varepsilon\|QW_{\varepsilon/p'}\|_{p'}^{p'})^{1/p'}
 =N\|P\|_p\|Q\|_{p'}.
\]
For real inputs we have $c_{-j}=\overline{c_j}$, and this restriction is imposed only on $P$ throughout. Taking the dual supremum over arbitrary complex $Q$ and extending by density on the input domain gives the result. For a general sampling scale we use $D_Lu(t)=u(Lt)$; the symbol of $D_L T_mD_L^{-1}$ is $m(\xi/L)$, and the two dilation norm factors cancel.
\end{proof}

\subsection{Reverse transfer from the mean-zero circle subspace to the line}
For a compactly supported smooth input $u$, define its periodization $U_L(t)\coloneqq\sum_{j\in\mathbb Z}u(L(t-j))$. This choice makes the constant term proportional to the integral on the line.
For a general symbol, fix a test class $\mathcal X\subset C_c^\infty(\R;\mathbb F)$. If for every $u\in\mathcal X$ the function $U_L$ belongs to a given subspace $Y_L$ for all sufficiently large $L$, then
\[
 \|T_m u\|_p\le\limsup_{L\to\infty}\|S_L|_{Y_L}\|\ \|u\|_p .
\]
Here $m$ is assumed bounded and locally Riemann integrable, and the circle operator is assumed to act on the periodized test functions compatibly with the multiplier definition. Explicitly, substituting $s=L(t-j)$ term by term over one period assembles the integrals into the real axis; at frequency $k$ only $e^{-2\pi iks/L}$ survives, so the Fourier coefficient is $L^{-1}\widehat u(k/L)$. Periodizing a second, complex-valued test function $v$, Parseval's pairing gives
\[
 L\langle S_LU_L,V_L\rangle
 =L\sum_k m(k/L)L^{-1}\widehat u(k/L)L^{-1}\overline{\widehat v(k/L)} .
\]
Smoothness ensures absolute convergence. If both supports are contained in $[-K,K]$, then for $L>2K$ only the zero translate survives in the central period, so $\|U_L\|_p=L^{-1/p}\|u\|_p$ and $\|V_L\|_{p'}=L^{-1/p'}\|v\|_{p'}$. Thus the factor $L$ on the left cancels exactly. For the sum, fix $J>1$ and first take the Riemann limit on $[-J,J]$. The remainder is uniformly controlled by
\[
 \frac C L\sum_{|k|>LJ}(1+|k|/L)^{-3}
 \le 2C\int_{J-1}^\infty(1+s)^{-3}\,\dd s\quad(L\ge1),
\]
and letting $J\to\infty$ recovers the pairing on the line. The assertion follows by complex duality. In particular, it is essential that only $U_L$ is required to lie in $Y_L$; restricting $V_L$ as well could measure only a quotient-space norm.
\begin{prop}\label{transfer}
For $m(\xi)=a-ib\sg\xi$ and each $\mathbb F\in\{\R,\C\}$,
\[
 N_{\mathbb F}(aI+bH_\R)=N_{\mathbb F}(aI+bH_\T)
 =N_{\mathbb F}((aI+bH_\T)|_{L^p_0(\T;\mathbb F)}),
 \]
where
\[
 L^p_0(\T;\mathbb F)\coloneqq \{u:\textstyle\int_\T u=0,\ u\in L^p(\T;\mathbb F)\}.
\]
\end{prop}
\begin{proof}
At the origin the average of the constant values on the two sides is $a=m(0)$, and $m$ is continuous everywhere else. The operator $S_L$ is the same for every $L>0$. By forward restriction and subspace inclusion, the right-hand side is at most the middle term, which in turn is at most the left-hand side.

For the reverse direction, take $u\in C_c^\infty(\R;\mathbb F)$ with $\int u=0$, and an arbitrary complex test function $v\in C_c^\infty$. Denote by $U_L$ and $V_L$ their periodizations as above. Term-by-term change of variables yields
$\widehat U_L(j)=L^{-1}\widehat u(j/L)$, and in particular $\widehat U_L(0)=0$. For real inputs every term is real; for complex inputs no extra condition is needed. For $L$ sufficiently large the translated supports are disjoint, so
$L\|U_L\|_p\|V_L\|_{p'}=\|u\|_p\|v\|_{p'}$. The standard reverse identity is
\[
 L\langle S_LU_L,V_L\rangle
 =\frac1L\sum_j m(j/L)\widehat u(j/L)\overline{\widehat v(j/L)}
 \longrightarrow\langle T_m u,v\rangle.
\]
The compact part is handled by Riemann sums, and the tail is controlled uniformly by the rapid decay of the Fourier transform. Hence the absolute value of the left-hand side is bounded by the norm restricted to the mean-zero subspace of the circle times $\|u\|_p\|v\|_{p'}$; the test function $v$ has no zero-mean restriction. Taking the dual yields the desired estimate on the line.

Finally, for any $u\in C_c^\infty(\R;\mathbb F)$, choose a real-valued function $\chi\in C_c^\infty(\R)$ with $\int_\R\chi=1$. Set $u_L(t)\coloneqq u(t)-(\int_\R u)\,L^{-1}\chi(t/L)$, so that $u_L\in C_c^\infty(\R;\mathbb F)$ and $\int_\R u_L=0$. The $L^p$ norm of the perturbation satisfies
\[
 \|u-u_L\|_p=\Bigl|\int_\R u\Bigr|\,L^{-1+1/p}\|\chi\|_p=\Bigl|\int_\R u\Bigr|\,L^{-1/p'}\|\chi\|_p\longrightarrow0\qquad(L\to\infty),
\]
because $p>1$ implies $1/p'>0$ (note that the $L^1$ norm of this perturbation is constantly $|\int_\R u|\|\chi\|_1$ and does not vanish; only $L^p$ approximation is needed here). Combining this with the density of $C_c^\infty(\R;\mathbb F)$ in $L^p(\R;\mathbb F)$, the zero-integral test class $\{u\in C_c^\infty(\R;\mathbb F):\int_\R u=0\}$ is dense in $L^p(\R;\mathbb F)$. By the dual estimate above and the boundedness of $aI+bH_\R$ on $L^p(\R;\mathbb F)$, the left-hand side is at most the right-hand side. Moreover, the integral functional $u\mapsto\int_\T u$ is continuous on $L^p(\T;\mathbb F)$, so its kernel $L^p_0(\T;\mathbb F)$ is a closed subspace, which is precisely what allows the reverse transfer to be applied.
\end{proof}

\subsection{The zero-frequency condition and analytic polynomial centers}
Proposition~\ref{transfer} shows that the constant term may be discarded at the outset: it fixes the center of an analytic polynomial at zero without losing any of the independent frequency data carried by a complex input. We now rewrite the two input classes in the test forms required by the next subsection.
\begin{prop}[Two zero-center tests]\label{centers}
The real-input inequality is equivalent to $\int_\T F_B(P)\ge0$ for all analytic polynomials $P$ with $P(0)=0$. The complex-input inequality (with candidate constant $B$) is equivalent to $\int_\T \mathcal F_B(P,Q)\ge0$ for all pairs of analytic polynomials $(P,Q)$ with $P(0)=Q(0)=0$, where
\[
 \mathcal F_B(w_1,w_2)\coloneqq B|w_1+\overline{w_2}|^p-
 |(a-ib)w_1+(a+ib)\overline{w_2}|^p .
\]
All integrals are taken over the boundary values of the polynomials on the unit circle.
\end{prop}
\begin{proof}
For a real mean-zero trigonometric polynomial $u$, set
$P(\zeta)\coloneqq 2\sum_{j>0}\widehat u(j)\zeta^j$. Because the negative-frequency coefficients are conjugates of the positive-frequency ones, the boundary value is exactly $u+iH_\T u$. Conversely, any polynomial with $P(0)=0$ recovers its boundary value from its real part $u$. Fejér means preserve reality and the mean and converge in $L^p$; by boundedness of the operator, the inequality passes to the limit as well. Thus Proposition~\ref{transfer} allows us to take the center set $E=\{0\}$. If one worked directly on the full real space on the circle, adding a real constant to the polynomial would correspond to $E=\R$. General complex inputs do not possess this conjugate symmetry.

For a complex mean-zero trigonometric polynomial, set instead
\[
 P(\zeta)\coloneqq\sum_{j>0}\widehat u(j)\zeta^j,\qquad
 Q(\zeta)\coloneqq\sum_{j>0}\overline{\widehat u(-j)}\zeta^j .
\]
Taking the conjugate of the negative-frequency part on the boundary turns it into the analytic polynomial $Q$. Thus $u=P+\overline Q$ and $H_\T u=-iP+i\overline Q$, and substitution yields $\mathcal F_B$. Conversely, every such pair of polynomials produces a mean-zero input. Approximation by Fejér means preserves zero mean for complex inputs as well, so the polynomial tests suffice on both sides. Real inputs correspond precisely to $Q=P$, in which case the analytic polynomial of the first test is $2P$ here.
\end{proof}

\subsection{Cole's theorem and the greatest subharmonic minorant}
\begin{ext}[Cole, following HKV \cite{HKV}, Theorem~2.1]\label{cole}
Let $F:\C\to[-\infty,\infty)$ be upper semicontinuous and let $\varnothing\ne E\subset\C$. Then
$\int_\T F(P(e^{2\pi it}))\,\dd t\ge0$ holds for every analytic polynomial $P$ with $P(0)\in E$ if and only if there exists a subharmonic function $G\le F$ with $G|_E\ge0$.
\end{ext}
\begin{ext}[HKV \cite{HKV}, Theorem~2.3]\label{multi}
If $F:\C^n\to[-\infty,\infty)$ is upper semicontinuous and $\varnothing\ne E\subset\C^n$, replacing the polynomial in Theorem~\ref{cole} by a tuple of analytic polynomials with center in $E$, the same integral condition is equivalent to the existence of a plurisubharmonic function $G\le F$ satisfying $G|_E\ge0$.
\end{ext}
The first test of Proposition~\ref{centers} takes $E=\{0\}$ in Theorem~\ref{cole}. The second takes $E=\{(0,0)\}$ in Theorem~\ref{multi}. We treat real inputs first. For complex inputs, the two independent sets of frequencies can be reduced via a product argument to another application of the one-variable angle theorem; see Section~\ref{complex}.

\subsubsection{Sign of the greatest minorant on the axes}\label{axes}
For $F_B$ or $\mathcal F_B$, as soon as there exists a subharmonic or plurisubharmonic minorant that is not identically $-\infty$, the greatest minorant is nonnegative on $\R$ or $\C\times\{0\}$, respectively.

Denote the obstacle uniformly by $F$ and the minorant by $G$. Choose $z_0$ with $G(z_0)>-\infty$. For $\lambda>0$, define
$G_\lambda(w)\coloneqq\lambda^{-p}G(\lambda w)$. Scaling preserves (pluri)subharmonicity; by the $p$-homogeneity of $F$, $G_\lambda(w)\le\lambda^{-p}F(\lambda w)=F(w)$, without assuming $G$ is homogeneous. If a tuple of analytic polynomials $P$ has center zero, applying the sub-mean-value inequality to $P+z_0/\lambda$ yields
\[
 \lambda^{-p}G(z_0)=G_\lambda(z_0/\lambda)
 \le\int_\T G_\lambda(P+z_0/\lambda)
 \le\int_\T F(P+z_0/\lambda).
\]
Since the obstacle is continuous, the integrand on the right converges uniformly on the circle to $F(P)$. Letting $\lambda\to\infty$ gives the zero-center test without assuming anything about $G(0)$. For real inputs, Proposition~\ref{transfer} restores the circle inequality including the constant term. Every analytic polynomial with $P(0)\in\R$ can be written as $u+iH_\T u$, so Theorem~\ref{cole} applies with $E=\R$.

For complex inputs, the proof of Theorem~2.1 of HV \cite{HV} (p.~376, after (2.2)) uses the vanishing of an auxiliary function along the axis. There $P_+$ includes the zero frequency while $P_-$ takes only strictly negative frequencies, so $P_+f$ and $\overline{P_- f}$ have center $(\widehat f(0),0)$. Here $H_\T$ has multiplier zero at frequency zero. If $W(0)=0$ while $Z(0)$ is arbitrary, then
\[
 H_\T(Z+\overline W)=-iZ+i\overline W+iZ(0).
\]
To apply $\mathcal F_B$ to centers on the axis, we must handle the last term. Set
\[
 P(\zeta)=\zeta Z(\zeta^2),\qquad Q(\zeta)=\zeta^{-1}W(\zeta^2).
\]
Since $W(0)=0$, both are zero-center analytic polynomials. Because
$\mathcal F_B(e^{it}z,e^{-it}w)=\mathcal F_B(z,w)$ and the doubling map preserves Haar measure,
\begin{equation}\label{shiftaxis}
 \int_\T\mathcal F_B(Z,W)=\int_\T\mathcal F_B(P,Q)\ge0 .
\end{equation}
Hence Theorem~\ref{multi} applies with $E=\C\times\{0\}$.

In both cases, Cole's theorem yields a minorant that is nonnegative on the corresponding axis. The family of all minorants is locally uniformly bounded above, so the upper semicontinuous regularization of its pointwise supremum remains subharmonic or plurisubharmonic, and by continuity of the obstacle still lies below the obstacle; hence it is the greatest minorant. It is automatically nonnegative on the axis. The initially constructed $G$ need only be nontrivial; for instance, subtracting a positive constant from the greatest minorant produces a minorant that may be negative at the origin.

\subsubsection{A simplified proof for continuous obstacles}
Here we follow the high-frequency averaging, local selection of the smaller value, and countable-radius iteration in Lemma~2.2 and the proof of Theorem~2.1 of HKV \cite{HKV} (pp.~242--244). The original paper treats upper semicontinuous obstacles, approximating the cutoff radius on a given set by the modulus of a polynomial. For the finite continuous obstacles of the present problem, one can truncate with a real trigonometric polynomial and then shift everything to positive frequencies, allowing direct use of uniform approximation and dominated convergence.
If a minorant exists, sub-mean-value averaging of analytic compositions immediately yields the integral test. Conversely, set
$A_h F(z)\coloneqq \int_\T F(z+h e^{2\pi is})\,\dd s$. The key point is that replacing $F$ by $\min(F,A_hF)$ preserves all center-restricted tests.

Fix $P$ with $P(0)\in E$. Take a real trigonometric polynomial $\psi$ with $0\le\psi\le1$ and frequencies of modulus at most $m$. When $N>m$, all newly added frequencies in $P(e^{2\pi it})+h e^{2\pi iNt}\psi(t)$ are strictly positive, and the constant term is unchanged. Hence
\[
 0\le\int_\T\!\int_\T F(P(e^{2\pi it})+h e^{2\pi is}\psi(t))\,\dd s\,\dd t .
\]
This is the limit as $N\to\infty$ of the original test: approximate the continuous integrand uniformly on the two-torus by a finite Fourier sum; upon substituting $s=Nt$, a monomial has nonzero integral only when $j+Nk=0$, so for sufficiently large $N$ only the constant term remains in the finite sum.

Take $\psi$ to be the Fejér means of the indicator function of $\{t:A_hF(P(e^{2\pi it}))<F(P(e^{2\pi it}))\}$. Positivity of the kernel ensures $0\le\psi\le1$ and almost-everywhere convergence to the indicator function. All arguments stay in a single compact set on which the continuous obstacle is bounded, so dominated convergence makes the inner integral equal to the average on that set and the original value elsewhere, which is precisely the stated minimum.

Enumerate the positive rationals $h_n$ so that each repeats infinitely often, and set $F_0\coloneqq F$ and $F_n\coloneqq \min(F_{n-1},A_{h_n}F_{n-1})$. Each $F_n$ remains continuous, and testing constant polynomials gives $F_n|_E\ge0$. The limit $U\coloneqq \inf_n F_n$ is upper semicontinuous. Along the subsequence with $h_n=h$, we have $F_n\le A_hF_{n-1}$; subtracting the integrand from a common upper bound and applying monotone convergence gives $U\le A_hU$. Any real radius is approximated by rational radii; by upper semicontinuity and reverse Fatou,
$\limsup_j A_{h_j}U(z)\le A_hU(z)$, so the inequality persists. Centered at a point of $E$, $U$ is bounded above on every finite disk and has nonnegative mean on every circle, so the integral of its negative part does not exceed that of its positive part; integrating over the radius yields local integrability. Thus $U$ is subharmonic. Every subharmonic $V\le F$ satisfies $V\le A_hV$ and therefore by induction $V\le F_n$, so $U$ is also the greatest minorant. The reference for the general upper semicontinuous version remains \cite{HKV}, Theorem~2.1.
\begin{lem}\label{hom}
For a continuous obstacle $F$ that is positively homogeneous of degree $p$, if the condition for $E=\{0\}$ holds, then there exists a greatest subharmonic minorant $G$, which is finite everywhere, $p$-homogeneous, and satisfies $G(0)=0$. If $F(-z)=F(z)$, then $G$ is also even.
\end{lem}
\begin{proof}
Let $G=U=\inf_n F_n$ be obtained from the Cole iteration above. It is the greatest subharmonic minorant, i.e., every subharmonic function $V\le F$ satisfies $V\le G$. Indeed, if $V\le F_{n-1}$, then by the sub-mean-value inequality and monotonicity of circular means,
\[
 V\le A_{h_n}V\le A_{h_n}F_{n-1}.
\]
Combined with $V\le F_{n-1}$, this gives $V\le F_n$. Induction from $V\le F_0$ followed by taking the infimum proves the comparison. Since $E=\{0\}$, we have $0\le G(0)\le F(0)=0$.

Fix $\lambda>0$ and set $G_\lambda(z)=\lambda^{-p}G(\lambda z)$. Scaling maps circles to circles and multiplying by a positive constant preserves subharmonicity, so $G_\lambda$ is subharmonic. By homogeneity of $F$,
\[
 G_\lambda(z)\le\lambda^{-p}F(\lambda z)=F(z).
\]
Maximality therefore gives $G_\lambda\le G$, that is, $G(\lambda z)\le\lambda^pG(z)$. Replacing $\lambda$ by $1/\lambda$ and applying this inequality at $\lambda z$ yields
\[
 G(z)=G\bigl((1/\lambda)(\lambda z)\bigr)\le\lambda^{-p}G(\lambda z).
\]
Combining both directions gives $G(\lambda z)=\lambda^pG(z)$.

If $F$ is even, then $z\mapsto G(-z)$ is also a subharmonic minorant of the same obstacle, so $G(-z)\le G(z)$. Replacing $z$ by $-z$ gives $G(z)\le G(-z)$, so $G$ is even.

The comparison above allows $G$ to take the value $-\infty$. If $-\infty$ occurred along a ray, homogeneity together with the short-angle interpolation of the next lemma would propagate it to every direction, contradicting $G\not\equiv-\infty$. Finiteness is thus completed by Lemma~\ref{sector}.
\end{proof}

\par\noindent\textbf{Remark (on HKV's homogeneity argument).}
In the remarks following the proof of Theorem~2.1 on p.~244 of HKV \cite{HKV}, the authors consider the pointwise supremum
\[
 z\longmapsto\sup_{\lambda>0}\lambda^{-p}G(\lambda z).
\]
The original remark directly invokes subharmonicity of this supremum without explaining why it is upper semicontinuous; a pointwise supremum of a family of upper semicontinuous functions need not be upper semicontinuous, so subharmonicity of each rescaled function alone does not imply this step. Lemma~\ref{hom} uses instead the maximality obtained from the iteration: comparing fixed-scale minorants one by one and then inverting the scale yields the reverse inequality, so no prior knowledge of subharmonicity of the supremum is required, and the homogeneity conclusion is unaffected.

\paragraph{Scale of the angular-sector comparison.}
When two rays are fixed, a harmonic candidate must maintain $r^p$ growth along each ray. The polar Laplacian gives
$\Delta(r^p k(\theta))=r^{p-2}(k''+p^2k)$, so the candidate angular function can only be a linear combination of $\cos(p\theta)$ and $\sin(p\theta)$. The values on the two rays form a $2\times2$ linear system with determinant $\sin p(s-\ell)$. An opening smaller than $\hp$ not only makes the determinant nonzero, it also guarantees that both interior weights are positive. For an unbounded sector, once the boundary curve is solved one must control the boundary at infinity; this is why a slightly larger exponent is introduced.

\begin{extprop}[HKV \cite{HKV}, Proposition~3.3; see also Levin \cite{Le}, Section~8.2, Problem~2]\label{localangle}
Let $J$ be an open interval of length less than $2\pi$ and let $g$ be continuous on $J$. On the open sector $r>0,\ \theta\in J$, the function $r^pg(\theta)$ is subharmonic if and only if $g$ satisfies the short-angle interpolation inequality of the lemma below, i.e., $g$ is $p$-sine-convex. Here HKV's angular variable $p\theta$ has been rescaled back to $\theta$.
\end{extprop}
This proposition presupposes continuity, and the sector excludes the origin. To apply it to Lemma~\ref{hom}, we must first rule out the value $-\infty$, and in the converse direction we must adjoin the origin.
\begin{lem}[Phragmén--Lindelöf comparison on sectors]\label{sector}
If a homogeneous subharmonic function $G\not\equiv-\infty$ is dominated by a continuous homogeneous obstacle and satisfies $G(0)=0$, then $g(\theta)=G(e^{i\theta})$ is finite and satisfies
\[
 g(t)\le\frac{\sin p(s-t)g(\ell)+\sin p(t-\ell)g(s)}{\sin p(s-\ell)}
 \qquad(\ell<t<s,\ s-\ell<\hp).
\]
Conversely, any finite $2\pi$-periodic function with this property defines a subharmonic function $r^pg(\theta)$ on the entire plane, taking the value zero at the origin.
\end{lem}
\begin{proof}
First replace the two endpoint values by arbitrary finite upper bounds, and denote by $H_0$ the resulting angular function multiplied by $r^p$. It is harmonic in the sector, and $G-H_0$ is nonpositive on the two rays with upward growth at most $Cr^p$. Choose $p<\kappa<\pi/(s-\ell)$ and set $\beta=(s+\ell)/2$. The positive harmonic function
$r^\kappa\cos\kappa(\theta-\beta)$ is at least $cr^\kappa$ on the closed sector, for some $c>0$. Subtracting an arbitrarily small positive multiple of it makes the difference nonpositive on large circular arcs, and its limsup at the vertex is also nonpositive. Applying the maximum principle on truncated sectors and letting the multiple tend to zero yields the comparison. If one endpoint value were $-\infty$, we could send its finite upper bound arbitrarily low, forcing the interior to be identically $-\infty$; propagating around the circle in short steps rules this out.

Once finiteness and the short-angle inequality are established, continuity follows on each short angular interval from the convex coordinates of Proposition~\ref{short}. Conversely, any finite interpolating function is continuous for the same reason. By Proposition~\ref{localangle}, subharmonicity holds on every small sector avoiding the origin, and hence on the entire punctured plane. Continuity and periodicity give $|r^pg|\le Cr^p\to0$, so the function extends continuously to zero at the origin.

It remains to verify the sub-mean-value inequality at the origin. In the short-angle interpolation inequality, set $\ell=\theta$, let $s\uparrow\theta+\hp$, and fix $t\in(\theta,\theta+\hp)$. Then $\sin p(s-t)\to\sin p(t-\theta)$, $\sin p(t-\ell)=\sin p(t-\theta)$, and the denominator $\sin p(s-\theta)\to0^+$. If $g(\theta)+g(\theta+\hp)<0$, the right-hand side would tend to $-\infty$, contradicting the finiteness of $g(t)$; hence $g(\theta)+g(\theta+\hp)\ge0$. Integrating over $\theta$ and using $2\pi$-periodicity yields $\int_0^{2\pi}g\ge0$, so for every $r>0$,
\[
 \frac1{2\pi}\int_0^{2\pi}r^pg(\theta)\,\dd\theta
 =r^p\cdot\frac1{2\pi}\int_0^{2\pi}g\ge0=G(0).
\]
By the local criterion in Section~\ref{subharmbasics}, each nonzero point can be tested with small circles avoiding the origin, and the origin can be tested with any sequence of radii tending to zero. Since $G$ is continuous on the whole plane, this proves that $G$ is subharmonic on all of $\C$. HKV \cite{HKV} (p.~250, at the end of the proof of Theorem~3.5) also computes the circular average at the origin; here we make explicit the local criterion combining this step with subharmonicity on the punctured plane to conclude subharmonicity on the whole plane.
\end{proof}

\paragraph{Distributional form.}
For a continuous angular function $g$ on an open sector,
\[
\begin{aligned}
 &r^pg(\theta)\text{ is subharmonic}\\
 &\qquad\Longleftrightarrow\ \Lop g\coloneqq g''+p^2g\ge0
                       \quad\text{in the sense of distributions}\\
 &\qquad\Longleftrightarrow\ g\text{ is }p\text{-sine-convex}.
\end{aligned}
\]

For nonnegative smooth compactly supported radial and angular test functions $\eta,\psi$, with radial support bounded away from zero, integration by parts gives
\[
 \langle\Delta(r^pg),\eta(r)\psi(\theta)\rangle
 =\left(\int_0^\infty r^{p-1}\eta(r)\,\dd r\right)\langle\Lop g,\psi\rangle .
\]
Choosing a nonzero $\eta$, the prefactor is strictly positive, giving necessity. Conversely, on smaller sectors we convolve in the angular variable with a nonnegative smooth kernel; the constant-coefficient operator $\Lop$ commutes with convolution, so the smooth approximants have nonnegative Laplacian. Locally uniform convergence passes the sub-mean-value inequality to the limit. The second equivalence is given in Corollary~\ref{dist}. These tests do not pass through the origin; extension across the origin still uses the argument of the preceding paragraph.
\begin{cor}\label{bridge}
$B\ge B(p,a,b)$ if and only if there exists a finite $\pi$-periodic $p$-sine-convex function below $f_B$. Necessity follows from the evenness of the greatest minorant; sufficiency follows simply by applying Cole's theorem with $E=\{0\}$.
\end{cor}

\section{\texorpdfstring{$\phi$-convexity and $\phi$-convex envelopes}{φ-convexity and φ-convex envelopes}}\label{sec:phi}
In this section we construct interpolation envelopes on general open intervals, examine how local minorants extend, and derive a two-point formula on short intervals.

\subsection{\texorpdfstring{$\phi$-convexity}{φ-convexity}}
\begin{definition}[Convexity, minorants, and envelopes]
Let $I$ be a nonempty open interval, possibly with infinite endpoints. Given $0<L\le\infty$ and an arbitrary function
$\phi:(0,L)\to(0,\infty)$, we call a triple $\ell<t<s$ admissible if all three points lie in $I$ and $s-\ell<L$. Write
\[
 P_{\ell,s}h(t)\coloneqq
 \frac{\phi(s-t)}{\phi(s-\ell)}h(\ell)+
 \frac{\phi(t-\ell)}{\phi(s-\ell)}h(s).
\]
A function $h:I\to[-\infty,\infty)$ is called \textbf{$\phi$-convex} if $h(t)\le P_{\ell,s}h(t)$ for every admissible triple. Both weights are strictly positive, so if either endpoint value is $-\infty$ then the right-hand side is $-\infty$. We do not require the two weights to sum to one.

Given a pointwise finite obstacle $f:I\to\R$, any such function satisfying $h\le f$ is called a \textbf{$\phi$-convex minorant}. If one of them is pointwise no smaller than every other minorant, it is called the \textbf{$\phi$-convex envelope} of $f$, denoted $\SCE_\phi f$. It is allowed to be identically $-\infty$; if it is finite everywhere, it is called nontrivial.
\end{definition}
\begin{lem}[Pointwise supremum]\label{sup}
If a nonempty family of $\phi$-convex functions admits a common pointwise finite upper bound, then its pointwise supremum is also $\phi$-convex.
\end{lem}
\begin{proof}
Set $H_*(t)\coloneqq\sup_u u(t)$; the common upper bound rules out $+\infty$. Fix an admissible triple $\ell<t<s$. For every member $u$ of the family,
\[
 u(t)\le P_{\ell,s}u(t)\le P_{\ell,s}H_*(t).
\]
The second step uses only nonnegativity of the two coefficients. The right-hand side is independent of $u$, so taking the supremum on the left completes the proof. The suprema at the two endpoints need not be attained by the same member.
\end{proof}

\begin{definition}[Finite trees, tree weights, and admissible weight tuples]\label{treeweights}
Starting from a root at position $t$, at each node one either stops to form a leaf or chooses an admissible interpolation with that node as its interior point, attaching the two endpoints as child nodes with the corresponding coefficients labeling the edges. Allowing only finitely many branchings produces a \textbf{finite tree} $T$. Its height is the maximum number of edges from the root to a leaf; a single leaf of height zero is permitted.

The weight of a leaf is the product of the edge coefficients along the path from the root to that leaf, with the empty product equal to one. Summing the weights of leaves at the same position yields the \textbf{tree weight} $\tau_T\coloneqq\sum_i w_i\delta_{t_i}$, where $\delta_{t_i}$ is the point mass. Write $\tau_T(h)\coloneqq\sum_i w_i h(t_i)$.

More generally, a finite nonempty tuple $(t_i,w_i)_i$ of positions and positive weights is called \textbf{admissible} for the root $t$ if every $\phi$-convex function satisfies the \textbf{Jensen-type inequality}
\[
 h(t)\le\sum_i w_i h(t_i).
\]
\end{definition}
Every tree weight is admissible: for a single leaf equality holds; at a branching node one applies the respective inequalities to the two subtrees, multiplies by the two positive edge weights, and adds them to obtain the inequality for the whole tree. We do not assume that every admissible tuple can be realized by some tree.

\begin{prop}[Existence and three equivalent representations of the envelope]\label{three}
The envelope always exists. Let $\mathcal H_f$ be the family of all $\phi$-convex minorants, and define
\[
 f_0\coloneqq f,\qquad
 f_{n+1}(t)\coloneqq\min\{f_n(t),\inf_{\ell<t<s}P_{\ell,s} f_n(t)\},
\]
where the infimum ranges only over admissible endpoint pairs. Then
\[
 \SCE_\phi f(t)=\sup_{u\in\mathcal H_f}u(t)
 =\lim_{n\to\infty}f_n(t)
 =\inf_{T:\,\text{root at }t}\tau_T(f).
\]
All three expressions are either finite everywhere or identically $-\infty$. Continuity of the obstacle is not required.
\end{prop}
\begin{proof}
\textbf{Short-step propagation via positive weights.}
For any candidate $W$ not taking $+\infty$ that satisfies the one-step inequality $W(t)\le P_{\ell,s}W(t)$, if $W(t_*)=-\infty$, then $W(t)=-\infty$ for all $t\in I$ with $0<|t-t_*|<L$. Indeed, since $I$ is open, we may choose a third point on the side of $t$ opposite to $t_*$ so that the total span remains strictly less than $L$; in this step the coefficient of $W(t_*)$ is strictly positive. Dividing the segment from $t_*$ to any target point into finitely many such short steps extends the conclusion to the entire interval. Below we verify this one-step inequality for each expression without assuming their equality in advance.

\textbf{First expression.} The identically $-\infty$ function belongs to $\mathcal H_f$, and $f$ is a common upper bound. Lemma~\ref{sup} gives the one-step inequality for the supremum, so once $-\infty$ occurs it occurs everywhere. If it is finite everywhere, the inequality is precisely $\phi$-convexity. In both cases the supremum lies below $f$, so it belongs to $\mathcal H_f$ and pointwise dominates every member, hence is the unique greatest element.

\textbf{Second expression.} Retaining the current value makes $f_n$ nonincreasing; set $g\coloneqq\inf_n f_n$. Passing to the limit for fixed endpoints gives
\[
 g(t)\le\lim_{n\to\infty}P_{\ell,s}f_n(t)=P_{\ell,s}g(t).
\]
If one endpoint tends to $-\infty$, the other is bounded above by the initial value $f$, so the equality still holds. By short-step propagation, $g$ is either identically $-\infty$ or finite and $\phi$-convex. Moreover, $g\le f$. For any $u\in\mathcal H_f$, if $u\le f_n$, then $u(t)$ is bounded above both by $f_n(t)$ and by every interpolation $P_{\ell,s}f_n(t)$, so $u\le f_{n+1}$. Induction from $u\le f_0$ gives $u\le g$, proving maximality.

\textbf{Third expression.} Denote the tree infimum by $W_{\rm tree}(t)$. The single leaf ensures $W_{\rm tree}(t)\le f(t)$. Fixing an admissible branching and attaching two independently chosen subtrees to the new root gives
\[
 W_{\rm tree}(t)\le
 \frac{\phi(s-t)}{\phi(s-\ell)}\tau_{T_1}(f)
 +\frac{\phi(t-\ell)}{\phi(s-\ell)}\tau_{T_2}(f).
\]
If one endpoint infimum is $-\infty$, fixing a single leaf at the other endpoint pushes the right-hand side arbitrarily low. If both are finite, we may approach the two infima independently because the choices of left and right subtrees do not constrain each other. Thus $W_{\rm tree}(t)\le P_{\ell,s}W_{\rm tree}(t)$. Short-step propagation handles $-\infty$, and when finite everywhere $W_{\rm tree}$ is a $\phi$-convex minorant. Conversely, for every candidate $u$, the Jensen-type inequality for trees yields $u(t)\le\tau_T(u)\le\tau_T(f)$; taking the infimum over trees gives $u(t)\le W_{\rm tree}(t)$, including the case where the infimum is $-\infty$.
\end{proof}

\paragraph{Iteration depth and tree height.}
The infimum over height zero is $f_0$. If the infimum over height at most $n$ is $f_n$, then keeping old trees or branching at the root and attaching two trees of height at most $n$ exhausts all trees of height at most $n+1$. The same independent approximation yields $f_{n+1}$, and every finite tree eventually appears.
\paragraph{Order of limit and infimum.}
Encode stopping as a choice $\star$ with $P_\star u(t)\coloneqq u(t)$, and combine it with all admissible endpoint pairs to form $\mathcal A_t$. For the nonincreasing sequence $f_n$ with $g=\inf_n f_n$, every fixed choice $\eta$ satisfies
\[
 P_\eta g(t)=\inf_n P_\eta f_n(t).
\]
When both endpoint limits are finite this is the limit of a finite sum; if one limit is $-\infty$, the other term is bounded above by the initial value, so the equality still holds. Hence
\[
 \inf_{\eta\in\mathcal A_t}P_\eta g(t)
 =\inf_{(\eta,n)\in\mathcal A_t\times\mathbb N_0}P_\eta f_n(t)
 =\inf_n f_{n+1}(t)=g(t).
\]
Both operations exchanged in the middle are infima—greatest lower bounds over the entire set of values—without assuming attainment or convergence of optimal endpoints with $n$. The two branches of a tree need not continue simultaneously; the single-leaf option makes it valid to stop on one side while continuing on the other. A tree of height at most $n$ has at most $2^n$ leaves; conversely, along any path in a binary tree with $k$ leaves, each branching splits off at least one additional leaf, so the height is at most $k-1$. Both exhaustions yield the same full-tree infimum, though fixed depth and fixed leaf count are distinct problems.
\paragraph{Periodicity.}
As in the scaling comparison of Lemma~\ref{hom}, we apply the transformation and its inverse once each. Suppose $I=\R$ (more generally, the domain is invariant under translation by $\pm T$), $T>0$, and $f(t+T)=f(t)$. Set $g\coloneqq \SCE_\phi f$. Translation preserves the relative order and spacings of any three interpolation points, so both $t\mapsto g(t+T)$ and $t\mapsto g(t-T)$ are $\phi$-convex. Moreover, $g(t\pm T)\le f(t\pm T)=f(t)$, so both are minorants of the same obstacle. By maximality in Proposition~\ref{three},
\[
 g(t+T)\le g(t),\qquad g(t-T)\le g(t).
\]
Evaluating the second inequality at $t+T$ gives $g(t)\le g(t+T)$, hence $g(t+T)=g(t)$. No subtraction is used, so the argument also covers $g\equiv-\infty$.

\begin{prop}[When single leaves can be omitted]\label{leaf}
If $\phi$ is continuous with $\phi(0+)=0$ and $f$ is upper semicontinuous, then at every root the single-leaf weighted sum can be controlled from above to arbitrary accuracy by proper branchings. For general real-valued obstacles, the single leaf must be retained.
\end{prop}
\begin{proof}
Fix $s>t$ with $s-t<L$, and let $\ell\uparrow t$. The two weights tend to $1$ and $0$, and from $f(\ell)\le f(t)+\varepsilon$ we get $\limsup P_{\ell,s}f(t)\le f(t)+\varepsilon$. Letting $\varepsilon\downarrow0$ gives the claim. If $f$ equals $-1$ at a single interior point and $0$ elsewhere, then every direct two-leaf weighted sum at that root equals $0$, whereas the single-leaf sum is $-1$. Thus the value at the root itself cannot in general be dropped in the short two-leaf formula or at the start of the iteration. Nor can general positive weights be replaced by symmetric small spacings in the limit, since $2\phi(h)/\phi(2h)$ need not tend to $1$.
\end{proof}

\subsection{\texorpdfstring{Weights $\phi$ with the gluing property}{Weights φ with the gluing property}}
The envelope representations for general positive weights are now established. We next ask when a function satisfying short interpolation near every point must satisfy interpolation on every admissible span. We select weights obeying a four-point identity to establish this gluing property.
The next two lemmas are used only when the positive weight additionally satisfies the following four-point identity. Placing four points in order with adjacent spacings $A,C,D>0$ of total length less than $L$, we require
\begin{equation}\label{glue}
 \phi(A+C)\phi(C+D)=\phi(A)\phi(D)+\phi(A+C+D)\phi(C).
\end{equation}
\begin{lem}[Four-point gluing]\label{local}
A finite function that is locally $\phi$-convex on an open interval is $\phi$-convex on the entire interval.
\end{lem}
\begin{proof}
Denote the values at the four ordered points by $u_0,u_1,u_2,u_3$. Assuming interpolation on the first three points and the last three points separately gives
\[
 \phi(A+C)u_1\le\phi(C)u_0+\phi(A)u_2,\quad
 \phi(C+D)u_2\le\phi(D)u_1+\phi(C)u_3.
\]
Multiply the first inequality by $\phi(C+D)$ and substitute the second. After rearranging, the coefficient of $u_1$ simplifies by \eqref{glue} to $\phi(A+C+D)\phi(C)$. Dividing by the positive factor $\phi(C)$ gives
$\phi(A+C+D)u_1\le\phi(C+D)u_0+\phi(A)u_3$.
Conversely, substituting the first inequality into the second yields
$\phi(A+C+D)u_2\le\phi(D)u_0+\phi(A+C)u_3$.
Now subdivide any admissible closed interval, including the designated interior point in the mesh. By compactness, choose the Lebesgue number of the local covering and refine the mesh so that every pair of adjacent subintervals has total length below it; then every three consecutive points satisfy the interpolation inequality. Deleting any non-designated interior point affects only the three-point inequalities centered at its left and right neighbors, each preserved by the four-point elimination above (only one of the two is needed next to an endpoint). Deleting down to three points yields the conclusion.
\end{proof}
\begin{lem}[Seam lemma]\label{seam}
Suppose two finite $\phi$-convex functions on the left and right segments take the same value at the junction $\beta$, and admit $\phi$-convex extensions $u,v$ to a common small neighborhood crossing $\beta$ that continue the left and right segments, respectively. If both extensions are differentiable at $\beta$ with $u'(\beta)<v'(\beta)$, then splicing $u$ on the left with $v$ on the right remains $\phi$-convex.
\end{lem}
\begin{proof}
$v(\beta+h)-u(\beta+h)=(v'(\beta)-u'(\beta))h+o(|h|)$. Hence sufficiently close to $\beta$ we have $u\ge v$ on the left and $v\ge u$ on the right. The spliced function locally equals $\max(u,v)$, so Lemmas~\ref{sup} and~\ref{local} apply. If the extensions have only one-sided derivatives, one must ensure separately that the difference-quotient limits are strictly positive on both sides. Knowing only the inner slopes of the original two segments cannot replace this comparison of extensions.
\end{proof}

When the slopes are equal the linear term vanishes, and the argument above cannot be applied directly; that case is handled instead via the convex coordinates of Proposition~\ref{short} (under the $X$-coordinate, $\phi$-convexity is ordinary convexity) or the distributional form of Corollary~\ref{dist} ($\Lop h\ge0$).

\subsection{The three smooth weights under the four-point identity}
The following classification holds only for kernels obeying the four-point identity. The supremum, tree, and iteration representations did not use this hypothesis.
\begin{thm}[Classification of positive weights]\label{class}
Let $0<L\le\infty$ and let $\phi\in C^2([0,L))$ (with right derivatives at zero) be strictly positive on $(0,L)$. Suppose \eqref{glue} holds for all $A,C,D>0$ with $A+C+D<L$. Then $\phi'(0)>0$, and after dividing by $\phi'(0)$ the weight is precisely one of
\[
 h,\qquad \frac{\sinh(\omega h)}{\omega},\qquad
 \frac{\sin(\omega h)}{\omega}\quad(\omega>0).
\]
In the last case one must have $L\le\pi/\omega$. Conversely, each weight satisfies the four-point identity on its positivity interval.
\end{thm}
\begin{proof}
Fix positive $C,D$ with $C+D<L$. Letting $A\downarrow0$, both sides contain $\phi(C)\phi(C+D)$, which cancels to leave $\phi(0)\phi(D)=0$. Since $\phi(D)>0$, we must have $\phi(0)=0$. Thus $k=\phi'(0)=\lim_{h\downarrow0}\phi(h)/h\ge0$.

Differentiating \eqref{glue} with respect to $A$ and taking the right limit at zero gives the Wronskian identity
\begin{equation}\label{wr}
 \phi'(C)\phi(C+D)-\phi(C)\phi'(C+D)=k\phi(D).
\end{equation}
If $k=0$, dividing by $\phi(C)\phi(C+D)$ yields
$(\log\phi)'(C)=(\log\phi)'(C+D)$. Any two admissible positive spacings can be written as $C$ and $C+D$, so the logarithmic derivative is constant on the connected interval. Integrating gives $\phi(h)=Ke^{\lambda h}$ with $K>0$, contradicting $\phi(0)=0$ as $h\downarrow0$. Hence $k>0$.

Differentiating \eqref{wr} from the right with respect to $D$ and letting $D\downarrow0$ gives
\[
 \phi'(C)^2-\phi(C)\phi''(C)=k^2.
\]
Set $m\coloneqq \phi''(0)$. By continuity of the second derivative,
$\phi(C)=kC+o(C)$, $\phi'(C)=k+mC+o(C)$, and
$\phi''(C)=m+o(1)$. The left-hand side equals $k^2+(2km-km)C+o(C)$, so $km=0$, i.e., $m=0$. No third derivative is used here.

Differentiating \eqref{glue} twice with respect to $A$ and taking the limit at zero yields
\[
 \phi''(C)\phi(C+D)=\phi''(0)\phi(D)+\phi''(C+D)\phi(C).
\]
The first term vanishes. Dividing again by the product of two positive values shows that $\phi''/\phi$ is constant across any two points. Writing this constant as $0$, $\omega^2$, or $-\omega^2$ and solving the initial-value problem $\phi(0)=0$, $\phi'(0)=k$ yields the three forms. The first positive zero of sine restricts $L$; the zero itself does not enter admissible interpolations. The converse verification follows the table below: substitute the coordinate-difference factorization and cancel positive factors; any common constant multiple appears squared on both sides of \eqref{glue}.
\end{proof}
\subsection{Coordinates for the three weights and the short-interval formula}
Here $p$ denotes only the interpolation frequency. Take $p>0$ and $\hp=\pi/p$. An open interval of length at most $\hp$ is called a \textbf{short interval}, and one of length strictly greater than $\hp$ is called a \textbf{long interval}. Choose the positive function $w$ and increasing coordinate $X$ according to the table below:
\[
\begin{array}{c|c|c|c}
\phi(h)&L&w(t)&X(t)\\ \hline
h&\infty&1&t\\
\sinh(ph)&\infty&\cosh(pt)&\tanh(pt)\\
\sin(ph)&\hp&\cos p(t-\beta)&\tan p(t-\beta)
\end{array}
\]
The last row requires $I\subset(\beta-\hp/2,\beta+\hp/2)$, so the full open interval is allowed to have length exactly $\hp$, while every single span remains strictly less than $\hp$. The hyperbolic row imposes no restriction on the interval. Expanding the angle-difference formulas in each row gives
\[
 \phi(s-\ell)=w(s)w(\ell)[X(s)-X(\ell)].
\]
For any admissible four points one may locally choose coordinates from the table. Substituting this identity into \eqref{glue} and canceling the product of the four values of $w$ leaves precisely $(U+V)(V+W)=UW+(U+V+W)V$, where $U,V,W$ are the three coordinate increments.

\begin{prop}\label{short}
On any interval where the coordinates in the table are valid, $\phi$-convexity of $h$ is equivalent to ordinary convexity of $H_0(X(t))=h(t)/w(t)$. The envelope is given by
\[
 \SCE_\phi f(t)=\min\{f(t),\inf_{\ell<t<s}P_{\ell,s}f(t)\}.
\]
Every finite $\phi$-convex function is continuous on its open domain and locally possesses finite left and right derivatives.
\end{prop}
\begin{proof}
Dividing the interpolation inequality by $w(t)$, the left-endpoint coefficient becomes $(X(s)-X(t))/(X(s)-X(\ell))$ and the right-endpoint coefficient is its complement to $1$. Multiplying down the layers of a tree, let $t_j$ be the distinct leaf positions and $\omega_j$ the combined weights at repeated leaves. Then $\lambda_j=\omega_j w(t_j)/w(t)$ satisfy
\[
 \lambda_j\ge0,\qquad \sum_j\lambda_j=1,\qquad
 \sum_j\lambda_j X(t_j)=X(t),\qquad
 \frac{\tau_T(f)}{w(t)}=\sum_j\lambda_j\frac{f(t_j)}{w(t_j)} .
\]
One-dimensional Carathéodory's theorem guarantees that the barycenter can be represented using at most two points. To control the cost simultaneously, consider the compact polytope defined by the first three conditions. If a feasible vector has three or more positive entries, one can solve within its positive support for a nonzero vector $\eta$ satisfying $\sum\eta_j=\sum\eta_j X(t_j)=0$. Moving a small step along $\pm\eta$ remains feasible, so such a vector is not a vertex. By the Minkowski--Carathéodory theorem, the original vector is a convex combination of vertices having at most two positive entries. Since the last equality is linear in the weights, we may choose a vertex of minimal cost. A single-point vertex must lie at the root, and a two-point vertex must straddle the root and is uniquely determined by the barycenter condition; both correspond to valid trees. The converse holds because these trees lie in the family of finite trees. Continuity and existence of one-sided derivatives follow from the monotonicity of difference quotients of finite convex functions and the smoothness of the coordinates in the table.
\end{proof}

\subsection{Transformations of weights under two changes of variables}
\paragraph{Hyperbolic sine.}
Set $u\coloneqq e^{pt}$, $u_1\coloneqq e^{p\ell}$, and $u_2\coloneqq e^{ps}$. Then
\[
 \sinh p(s-t)=\tfrac12(u_2/u-u/u_2)=\frac{u_2^2-u^2}{2u_2u},
 \qquad \sinh p(s-\ell)=\frac{u_2^2-u_1^2}{2u_2u_1}.
\]
Dividing the first by the second introduces $u_1/u$; the ratio for the right weight introduces $u_2/u$. Multiplying the original inequality by $u$ yields
\[
 u h(t)\le
 \frac{u_2^2-u^2}{u_2^2-u_1^2}\,u_1h(\ell)
 +\frac{u^2-u_1^2}{u_2^2-u_1^2}\,u_2h(s).
\]
Thus the barycentric coordinate after the first change of variables is still the square. Setting $v\coloneqq u^2$ and $J\coloneqq \exp(2pI)$, define
\[
 (Tf)(v)=\sqrt v\, f\left(\frac{\log v}{2p}\right),\qquad
 (T^{-1}k)(t)=e^{-pt}k(e^{2pt}).
\]
Direct composition yields the identity map. Because the multipliers are strictly positive, both directions preserve order as well as pointwise suprema and infima, including $-\infty$. The inequality above is precisely ordinary convexity of $Th$ with respect to $v$. Matching all minorants one-to-one and denoting the ordinary lower convex envelope by $\operatorname{co}$, we obtain
\[
 \SCE_{\sinh(p\,\cdot)} f(t)=e^{-pt}(\operatorname{co}Tf)(e^{2pt}).
\]
In explicit calculations one takes $v_1<v<v_2$ in $J$, takes the minimum of $Tf(v)$ with the infimum of $[(v_2-v)Tf(v_1)+(v-v_1)Tf(v_2)]/(v_2-v_1)$, and multiplies by $e^{-pt}$. Rewriting in the original variable recovers the hyperbolic two-leaf formula. Here $I$ may be unbounded.

\paragraph{Short sine interval.}
Take $I\subset(\beta,\beta+\hp)$ and set $w(t)\coloneqq \sin p(t-\beta)>0$, $X(t)\coloneqq \cot p(t-\beta)$. Here $X$ is strictly decreasing: if $\ell<t<s$, then $X(\ell)>X(t)>X(s)$. Expanding the difference of cotangents gives
\[
 X(t)-X(s)=\frac{\cos p(t-\beta)\sin p(s-\beta)-\sin p(t-\beta)\cos p(s-\beta)}
 {w(t)w(s)}=\frac{\sin p(s-t)}{w(t)w(s)}.
\]
Hence for $k(X(t))=h(t)/w(t)$,
\[
 k(X(t))\le\frac{X(t)-X(s)}{X(\ell)-X(s)}k(X(\ell))
 +\frac{X(\ell)-X(t)}{X(\ell)-X(s)}k(X(s)).
\]
Both weights on the right are positive and sum to $1$. Choosing $\operatorname{arccot}$ with values in $(0,\pi)$, the transformed obstacle is
$\sqrt{1+v^2}\,f(\beta+p^{-1}\operatorname{arccot}v)$. Taking its ordinary lower convex envelope, evaluating at $v=X(t)$, and multiplying by $w(t)$ gives the desired envelope. If the length of $I$ is exactly $\hp$, both endpoints are open, the image of $X$ is the entire line, and any two actual endpoints still have span strictly less than $\hp$. Crossing a zero of sine destroys order preservation under division, so a long interval cannot share this coordinate chart.

\begin{cor}[Multi-point form]
Let $h$ be $\phi$-convex on one of the coordinate intervals above. In any of these coordinates, writing $k(X(t))=h(t)/w(t)$ (with $w=e^{-pt}$ in the exponential coordinate), the ordinary barycentric condition
$\sum_j\lambda_j=1,\ \sum_j\lambda_jX(t_j)=X(t),\ \lambda_j\ge0$
implies $h(t)\le\sum_j\lambda_j w(t)h(t_j)/w(t_j)$.
\end{cor}
\begin{proof}
First drop any zero weights. For two points this is the formula already proved. For three or more points, average the first two coordinates in proportion to their share of their combined weight; the resulting coordinate stays in the interval. Apply induction to the shortened list and the two-point inequality to the merged pair. Finally multiply by $w(t)$. Only the ordinary weights are normalized; the leaf weights after returning to the original variable need not sum to $1$.
\end{proof}
Henceforth we refer to the last row as $p$-sine-convexity and write the envelope as $\SCE_p f$. It admits another useful local criterion.
\begin{cor}\label{dist}
A continuous function $h$ is $p$-sine-convex if and only if $\Lop h=h''+p^2h\ge0$ in the sense of distributions. When $h$ is continuous and piecewise smooth, each junction contributes the right derivative minus the left derivative times the unit mass at that point.
\end{cor}
\begin{proof}
Take the increasing tangent coordinate $X=\tan p(t-t_0)$ and $w=\cos p(t-t_0)>0$, so that $w''=-p^2w$ and $w^2X'=p$ (in the decreasing cotangent coordinate the second constant is $-p$, and the same cancellation holds). Differentiating $h=wH_0(X)$, the cross-term coefficient $2w'X'+wX''$ vanishes, giving $\Lop h=w(X')^2 H_0''(X)$. In the continuous case, approximate by smooth convolution in the coordinate variable and pass to the limit in distributions (after changing variables, the test function is multiplied by a smooth positive factor). Positivity is thus equivalent to $H_0''\ge0$, which is equivalent to convexity because convolution preserves positivity and locally uniform limits preserve interpolation. Lemma~\ref{local} glues the local statements together. Integrating by parts twice on each piece, the boundary terms involving function values cancel, leaving the jumps in the first derivative (including jump zero).
\end{proof}

\clearpage

\section{Nontriviality on long intervals: finite trees and three-point unrooted directions}\label{sec:trees}
The coordinate charts of Section~\ref{sec:phi} settle short intervals. On a long interval, a single tree may cross several short intervals, so one cannot eliminate leaves using a single barycentric coordinate. In this section we first identify the directions that cause weighted sums to run out of control, and only afterward determine the pointwise value of the envelope.

Except in paragraphs discussing operator thresholds, $p$ in this section denotes only the sine frequency, and the tree results hold for every $p>0$. Changing the angular variable to $u=pt$, each edge weight depends only on the new angular distance, the short-cell condition becomes span less than $\pi$, and derivative jumps at nodes are all multiplied by the same positive constant. We keep the original angular distance below.\par
Throughout, $I$ remains an open interval with $|I|>\hp$, with no periodicity assumed.
\begin{definition}[Cost and unrooted basic directions]\label{cost}
Throughout this paper we refer to a \textbf{weighted sum} of obstacle values simply as a \textbf{cost}. In a rooted tree, leaf weights are determined by products of interpolation weights along successive levels. For another given tuple of positive weights $w_i$, write $\nu\coloneqq\sum_i w_i\delta_{t_i}$. We write respectively
\[
 \tau_T(f)=\sum_{\text{leaf }j}w_j(T) f(t_j),\qquad
 \nu(f)\coloneqq\sum_i w_i f(t_i).
\]
The former is compared against the value at the root, while the latter is compared against zero in the unrooted test below. An unrooted test does not presuppose the existence of a tree having those weights as its leaf weights.

For any $\ell<s<\beta$, set
$A\coloneqq p(s-\ell)$, $C\coloneqq p(\beta-s)$, and $S\coloneqq A+C$. The two basic measures that will appear are
\begin{align}
 &\delta_\ell+\delta_{\ell+\hp},\label{pair}\\
 &\sin C\,\delta_\ell-\sin S\,\delta_s+\sin A\,\delta_\beta,
 \qquad 0<A,C<\pi,\quad \pi<S<2\pi.\label{triple}
\end{align}
The first is called a critical pair and the second a strict triple. All points must lie in $I$. Both are positive measures, yet neither specifies a root.
We call these two classes of measures and their positive multiples \textbf{unrooted basic directions}. A positive multiple does not change the sign of the cost.
\end{definition}

\begin{thm}\label{main}
For any real-valued $f$, the following three conditions are equivalent:
\begin{enumerate}
\item There exists a finite $p$-sine-convex minorant.
\item For every fixed root, the costs of genuine trees with at most three leaves are bounded below (the lower bound may depend on the root).
\item Every measure in \eqref{pair} and \eqref{triple} has nonnegative cost.
\end{enumerate}
When these conditions hold, the value of the envelope at any root equals the infimum of the costs of the single leaf and of two-leaf trees with span strictly less than $\hp$.
\end{thm}

\subsection{Necessity of the two unrooted costs from local interpolation}
Start with a finite minorant $g$, without introducing matrices for the moment. For a critical pair $\ell,\beta=\ell+\hp$, fix $\ell<t<\beta$. Shifting the right endpoint left by $\varepsilon$, short interpolation yields
\[
 g(t)\sin p(\beta-\varepsilon-\ell)
 \le g(\ell)\sin p(\beta-\varepsilon-t)
       +g(\beta-\varepsilon)\sin p(t-\ell).
\]
The left-hand side tends to zero. By interior continuity of $g$, the right-hand side tends to
$\sin p(t-\ell)[g(\ell)+g(\beta)]$. Since the prefactor is positive, the pair sum must be nonnegative. Using $g\le f$ allows us to replace $g$ by $f$; no continuity assumption is imposed on $f$ itself.

Now consider a strict triple. To the left of $\beta$, take $\eta=\beta-\hp$. The conditions $S>\pi$ and $C<\pi$ give $\eta>\ell$ and $\eta<s$, respectively, so $\eta$ can be interpolated by $\ell$ and $s$. Chaining the critical-pair inequality just proved with short interpolation gives
\[
 -g(\beta)\le g(\eta)\le
 \frac{\sin p(s-\eta)}{\sin A}g(\ell)
 +\frac{\sin p(\eta-\ell)}{\sin A}g(s).
\]
The two numerators are $\sin(\pi-C)=\sin C$ and $\sin(S-\pi)=-\sin S$. Multiplying by $\sin A$ and rearranging yields precisely \eqref{triple}. Thus both weights emerge naturally from necessity. The difficulty ahead lies in sufficiency: local interpolations can cross the same region repeatedly, so knowing the limit for one kind of three-leaf tree alone does not control all deep trees.
\subsection{Potential of a single branching and derivative jumps}
\paragraph{Introducing the potential.}
A tree records not only where the leaves lie, but also the order of the intermediate steps. If each step of a tree is viewed as a linear inequality, the interior function values cancel upon taking a weighted sum. We need a record that still reveals the nonnegativity of every step coefficient after forgetting the order of the steps. To that end, write the error of a single branching,
$\lambda g(\ell)+\mu g(\beta)-g(t)$, as $\int G\,\dd(\Lop g)$. If $G$ satisfies the homogeneous equation away from the three points, integration by parts leaves only the three slope jumps. Extending by zero outside the endpoints fixes the endpoint values, and the coefficient $-1$ at the root fixes the height. This uniquely determines the single arch in the next lemma.

\paragraph{Sign convention for slope jumps.}
For a continuous, compactly supported curve $V$ solving the homogeneous equation piecewise, take a smooth compactly supported test function $\psi$. Integrating by parts twice on each piece gives
\[
 \int_{u}^{v} V(\psi''+p^2\psi)\,\dd t
 =[V\psi'-V'\psi]_{u+}^{v-}.
\]
An interior point $s$ receives $V(s)\psi'(s)-V'(s-)\psi(s)$ from the left piece and the corresponding negative lower boundary term from the right piece. Adding them leaves only $(V'(s+)-V'(s-))\psi(s)$. Hence a positive jump corresponds to an upward change in slope, consistent with the seam condition of Section~\ref{sec:phi}.

\begin{lem}[Single arch and tree potential]\label{arch}
Let $\ell<t<\beta$ with $\beta-\ell<\hp$. Write
$\lambda=\sin p(\beta-t)/\sin p(\beta-\ell)$ and
$\mu=\sin p(t-\ell)/\sin p(\beta-\ell)$. Define
\[
 G_{\ell,t,\beta}(s)=\frac1p
 \begin{cases}
 \lambda\sin p(s-\ell),&\ell\le s\le t,\\
 \mu\sin p(\beta-s),&t<s\le\beta,\\
 0,&\text{otherwise}.
 \end{cases}
\]
Then $G_{\ell,t,\beta}$ is continuous and nonnegative, and $\Lop G=\lambda\delta_\ell+\mu\delta_\beta-\delta_t$. Every finite tree rooted at $t$ admits a nonnegative compactly supported potential $V$ satisfying $\Lop V=\tau_T-\delta_t$.
\end{lem}
\begin{proof}
Both pieces take the value $\sin p(t-\ell)\sin p(\beta-t)/(p\sin p(\beta-\ell))$ at $t$. Each open piece solves the homogeneous equation. From the zero slope outside the endpoints we read off the endpoint jumps $\lambda,\mu$. The jump at the root is
\[
 -\mu\cos p(\beta-t)-\lambda\cos p(t-\ell)
 =-\frac{\sin[p(t-\ell)+p(\beta-t)]}{\sin p(\beta-\ell)}=-1.
\]
This is the origin of the factor $1/p$. Assign to each node the path product passed down from the root, with the root carrying $1$. Multiplying each branching arch by its node's weight and summing yields $V$. Every non-root internal node receives a positive jump from its parent arch and an equal negative jump from its own arch, canceling node by node. Even if positions coincide, canceling node by node before merging positions still works. For a single leaf, $V=0$.
\end{proof}

\subsection{Linear conditions on a fixed mesh}
Choose $t_0<\cdots<t_N$ containing all nodes, inserting extra points if necessary so that
$h_j=p(t_j-t_{j-1})\in(0,\pi)$. The heights at both outer endpoints are set to zero, adding grid points outside the original support if needed. Given interior heights $u=(u_1,\ldots,u_{N-1})$, set $u_0=u_N=0$. On the $j$-th cell define
\[
 V_u(t)=\frac{u_{j-1}\sin p(t_j-t)+u_j\sin p(t-t_{j-1})}{\sin h_j},
\]
and extend by zero outside $[t_0,t_N]$. Nonvanishing of $\sin h_j$ ensures uniqueness of the homogeneous solution with prescribed endpoint values, so inserting extra points does not change the original potential. Both weights are positive, so nonnegativity of the curve is equivalent to $u\ge0$. Define the $(N+1)\times(N-1)$ matrix $M$ by
\begin{align*}
 (Mu)_0&=p u_1\csc h_1,\qquad (Mu)_N=p u_{N-1}\csc h_N,\\
 (Mu)_j&=p\{u_{j-1}\csc h_j-(\cot h_j+\cot h_{j+1})u_j+
 u_{j+1}\csc h_{j+1}\}\quad(1\le j<N).
\end{align*}
The derivative at the right end of cell $j$ is $p(-u_{j-1}\csc h_j+u_j\cot h_j)$, and at the left end of the next cell is $p(-u_j\cot h_{j+1}+u_{j+1}\csc h_{j+1})$. Subtracting the former from the latter gives the interior rows. Thus $\Lop V_u=\sum_j(Mu)_j\delta_{t_j}$.

\paragraph{Calibration on a single branching.}
Take only the three points $\ell,t,\beta$, and write $U\coloneqq p(t-\ell)$, $W\coloneqq p(\beta-t)$. The sole column is
$p(\csc U,-\cot U-\cot W,\csc W)^{\mathsf T}$. Multiplying by the root height
$\sin U\sin W/[p\sin(U+W)]$ gives $(\lambda,-1,\mu)^{\mathsf T}$, because $\cot U+\cot W=\sin(U+W)/(\sin U\sin W)$. Adding the unit vector at the middle row leaves precisely the leaf weights.

Denote by $e_{j_0}$ the unit vector corresponding to the fixed root $t_{j_0}$. Lemma~\ref{arch} gives points in
\[
 \mathcal P\coloneqq \{u\ge0:m(u)=e_{j_0}+Mu\ge0\},\quad
 K\coloneqq \{v\ge0:Mv\ge0\}.
\]
Every genuine tree produces a point in $\mathcal P$; we do not require the converse realization yet. If $v\in K$, then $u+\gamma v\in\mathcal P$ for every $\gamma\ge0$. Conversely, if the entire ray is feasible, dividing both sets of inequalities by $\gamma$ and letting $\gamma\to\infty$ yields $v\in K$. Thus $K$ is the recession cone. Write the directional cost as $C_f(v)=\sum_j(Mv)_jf(t_j)$.

\paragraph{The relaxed condition.}
Given $u\in\mathcal P$, it is not immediately clear whether a rooted tree realizes $m(u)$ exactly. The argument below uses only two facts: first, if all relaxed vectors have costs bounded below uniformly, then all genuine trees are controlled by the same bound; second, if a genuine tree achieves a very low cost, it is itself a relaxed vector. If the unrooted vector extracted from it has negative cost, one must still construct genuine trees from it; this step is supplied by Lemma~\ref{witness}.

On a fixed mesh, $m(u)$ is affine. For $\gamma\ge0$, direct computation gives
\[
 m(u+\gamma v)(f)= f(t_{j_0})+
 \sum_j(Mu)_j f(t_j)+\gamma C_f(v).
\]
If $C_f(v)<0$, the right-hand side tends to $-\infty$. However, changing the mesh changes even the dimension of the height vector; even if the minimum on each mesh is finite, the lower bounds might depend on the mesh. The root-elimination step below handles this by first choosing a tree whose cost lies below a prescribed number and then converting it into a direction on the same mesh that can be scaled arbitrarily.
\paragraph{Choice of the critical half-wave.}
To turn a rooted inequality into an unrooted one, we must add a positive unit jump at the root without introducing negative jumps elsewhere. Solving the homogeneous equation starting at the root with height zero and slope one uniquely yields $\sin p(t-\ell)/p$; its first zero to the right of $\ell$ is precisely $\ell+\hp$, before which it is nonnegative, and at which its slope is $-1$. Truncating there produces exactly the second positive unit jump. The length, normalization, and cost threshold in the next lemma are all determined by this.

\begin{lem}[Choose the tree first, then fix the mesh]\label{erase}
If the full-tree infimum is $-\infty$ at some point, then on some finite short-cell mesh there exists $v\in K$ with $C_f(v)<0$.
\end{lem}
\begin{proof}
Propagation in Proposition~\ref{three} lets us pick $\ell,\ell+\hp\in I$ and a tree rooted at $\ell$ with $\tau_T(f)<-f(\ell+\hp)$. Add to its potential the function
\[
 P(t)=p^{-1}\sin p(t-\ell)\ \ (\ell\le t\le\ell+\hp),\qquad P=0\ \text{outside}.
\]
The slope changes from $0$ to $1$ at the left endpoint and from $-1$ to $0$ at the right endpoint, so
$\Lop(V+P)=\tau_T-\delta_\ell+\delta_\ell+\delta_{\ell+\hp}$.
This potential is nonnegative, all jumps are nonnegative, and the total cost is strictly negative. Only now do we place all nodes, both endpoints, and any required extra grid points on a single mesh and record its heights. A sequence of trees may continually change meshes, so the sequence cannot be treated as an unbounded sequence inside a single fixed polytope.
\end{proof}

\subsection{Restricting a negative cost to a single support segment}
\paragraph{Order of the two minimizations.}
A contiguous positive-height segment may be very long; even with few jumps, many interior points may serve solely for interpolation. If one minimized only the number of positive heights, a perturbation could eliminate a positive jump without eliminating any height; if one minimized only the number of positive jumps, hitting zero height could split the segment into two new endpoints. Below we minimize the ordered pair lexicographically, so both boundary events produce a strict decrease.

\begin{lem}\label{reduce}
If $K$ contains a negative-cost direction, then the same mesh contains a basic measure of negative cost.
\end{lem}
\begin{proof}
First partition the positive heights into maximal contiguous index segments. For each segment, retain only its own positive heights and set all others to zero. Every row inside the segment sees only its two neighbors, so its jump is unchanged. Every row at zero height outside the segment retains only nonnegative neighbor terms; even if two segments share a zero point, the jump at that point splits cleanly into its left and right contributions. Thus each segment belongs to $K$, and their costs add up. At least one segment has negative cost.

Among all single-segment negative-cost vectors, minimize first the number $k$ of positive heights and then the number $m$ of positive jumps at those positions. If $m\ge2$, let $\eta$ vary only on these $k$ positions and impose
\[
 (M\eta)_j=0\quad(u_j>0,\ (Mu)_j=0),\qquad \sum_j\eta_j=0.
\]
There are at most $k-m+1<k$ linear conditions, so a nonzero solution exists. The zero-sum condition forces both positive and negative components. Choose the sign of $\eta$ so that $C_f(\eta)\le0$. Along $u+\gamma\eta$, divide each decreasing positive height by its rate of decrease and each decreasing interior positive jump by its rate of decrease, and take the step size to be the minimum of all these ratios. Among finitely many positive ratios, at least one comes from a decreasing height, so the step size is finite and positive. Rows outside the segment remain nonnegative by nonnegativity of the heights. At the boundary, the cost is still negative. If a height vanishes, re-segmenting yields a smaller $k$; otherwise an interior positive jump vanishes and $m$ decreases. Both contradict minimality.

Let $\ell,\beta$ be the nearest zero-height points to the left and right of the positive segment. The curve is strictly positive in the interior of every cell. If $m=0$, derivatives match at all interior nodes, so the segment leaves $\ell$ with positive slope and stops at its first zero; thus $\beta-\ell=\hp$ and the endpoint jumps are equal. If $m=1$, let $s$ be the unique interior jump location, with endpoint jumps $\lambda_1,\lambda_3>0$. Neither arc hits zero before $s$, so $0<A,C<\pi$. Continuity gives
$\lambda_1\sin A=\lambda_3\sin C$, so we may write
$(\lambda_1,\lambda_3)=\kappa(\sin C,\sin A)$. The middle jump is
\[
 -\lambda_3\cos C-\lambda_1\cos A=-\kappa\sin S>0.
\]
Hence $\pi<S<2\pi$, giving a positive multiple of \eqref{triple}. Conversely, given these two endpoint slopes, drawing one positive arc from each side produces this basic potential.
\end{proof}

\subsection{Constructing genuine three-leaf trees from a negative unrooted cost}
\begin{lem}\label{witness}
If an unrooted basic direction $\nu$ satisfies $\nu(f)<0$, then there exist a fixed root $s$ and a family of genuine three-leaf trees whose costs at $s$ tend to $-\infty$.
\end{lem}
\begin{proof}
Let $\ell<s<\beta$, $A=p(s-\ell)$, $C=p(\beta-s)$, with $0<A,C<\pi$ and $\pi\le A+C<2\pi$. In the critical-pair case, choose $s$ arbitrarily between the two endpoints. Write
\[
 \nu=\sin C\,\delta_\ell-\sin(A+C)\,\delta_s+\sin A\,\delta_\beta .
\]
In the critical case $\nu$ is the equal-weight pair multiplied by $\sin A$. Take $s$ as the fixed root, branch first to $\ell$ and $r$, and then branch from $r$ to $s$ and $\beta$, where $u=p(r-s)\in(0,\pi-A)$. Since $\pi-A\le C$, both branchings are admissible. The first-level weights are $\sin u/\sin(A+u)$ and $\sin A/\sin(A+u)$, and the second-level weights are $\sin(C-u)/\sin C$ and $\sin u/\sin C$. Multiplying out the three leaf weights and using
$\sin A\sin(C-u)=\sin C\sin(A+u)-\sin(A+C)\sin u$ yields the exact identity
\[
 \tau_r=\delta_s+\frac{\sin u}{\sin C\sin(A+u)}\,\nu .
\]
The derivative of the coefficient is $\sin A/[\sin C\sin^2(A+u)]>0$, with endpoint limits $0$ and $+\infty$. Thus when $\nu(f)<0$, the cost drops from $f(s)$ to $-\infty$ while all three leaf positions stay fixed.
\end{proof}
\begin{proof}[Proof of the equivalence in Theorem~\ref{main}]
A finite minorant gives a lower bound at the root at each branching, so (1) implies (2). The contrapositive of Lemma~\ref{witness} shows that (2) implies (3). If no finite minorant exists, Proposition~\ref{three} and Lemmas~\ref{erase} and~\ref{reduce} produce a basic measure of negative cost. This closes the cycle. Here propagation applies only to the full-tree infimum; the root of the three-leaf trees is chosen separately from the support of the basic direction. Concrete counterexamples are given in Section~\ref{fourtrees}.
\end{proof}

\paragraph{Separating the criticality condition from the pointwise formula.}
Above we sought a single negative direction, so we could choose the sign of the perturbation according to the given obstacle without increasing the cost. To obtain an obstacle-independent exact decomposition for every tree, one cannot discard the perturbation of the opposite sign. In the next subsection we retain both endpoints and express the original vector as a convex combination of them, separating the part that still carries a unit root from the purely unrooted part.

\subsection{Complete decomposition on a fixed mesh}
To avoid ambiguity, a point of a set is called an extreme point (vertex) below if it cannot be written as the midpoint of two distinct feasible points. If a point lies in the relative interior of a nondegenerate line segment, taking small equal steps to both sides violates this condition, so allowing arbitrary strict convex combinations yields the same definition.

\begin{prop}\label{decomp}
Every $u\in\mathcal P$ is a convex combination of the zero potential and admissible single arches on the mesh rooted at $t_{j_0}$, plus a nonnegative linear combination of basic unrooted potentials. Every $v\in K$ requires only the latter part.
\end{prop}
\begin{proof}
\par\smallskip\noindent\textbf{Step 1: Identify the rooted vertices.}
When the feasible height vector is zero, nonnegativity of coordinates prevents it from being the midpoint of two distinct feasible points. If there is a positive-height segment not containing the root, isolating that segment yields $v\in K$; subtracting it leaves nonnegative mass at zero rows inside the segment and preserves the other segments and the root outside, so $u-v$ remains feasible. Adding it is also feasible, so a vertex cannot contain such a segment. A nonzero vertex can have only one positive segment, and it must contain the root.

If this segment has $k$ positive heights and some interior position satisfies $m(u)_j>0$, then requiring $(M\eta)_j=0$ on all zero-mass rows inside the segment imposes at most $k-1$ equations. Take a nonzero solution and extend it by zero outside the segment. Sufficiently small positive and negative steps preserve the positive heights and positive masses, and rows at zero height outside remain automatically feasible, again ruling out being a vertex. Hence all masses inside the segment vanish, i.e., only the root has jump $-1$, and all other jumps are zero.

Denote the zero endpoints by $\ell,\beta$, the root by $t$, and the root height by $q_0>0$. Set $U=p(t-\ell)$ and $W=p(\beta-t)$. Positivity of the two arcs implies $0<U,W<\pi$. The derivative condition at the root is
\[
 1=pq_0(\cot U+\cot W)=pq_0\,\frac{\sin(U+W)}{\sin U\sin W}.
\]
Hence $U+W<\pi$, and the resulting root height is precisely that of the single arch in Lemma~\ref{arch}. Conversely, if a single arch is written as the midpoint of two feasible points, both points must have zero height outside the segment and zero mass inside. By the equation above, the solution of the homogeneous equation with zero endpoint values and root jump $-1$ is unique, so the two points coincide.

\par\smallskip\noindent\textbf{Step 2: Reduce the unbounded problem to a compact slice.}
Consider
\[
 Q=\{(\sigma,u):\ \sigma\ge0,\ u\ge0,\ \sigma e_{j_0}+Mu\ge0,\
 \sigma+\textstyle\sum_j u_j=1\}.
\]
It is closed and all its coordinates lie in $[0,1]$. If a point is not a vertex, extend a feasible line segment through it in both directions to the boundary. Every linear constraint active at the point stays active along the segment, and each endpoint gains at least one new equality (otherwise the segment could be extended further). Expressing the point as a convex combination of the two endpoints strictly reduces the number of slack inequalities, so finitely many steps yield a decomposition into vertices.

When $\sigma>0$, dividing by $\sigma$ gives a point of $\mathcal P$. If this point were the midpoint of two distinct points, prepending first coordinate $1$ to each, dividing each by its coordinate sum, and mixing in proportion to the original sums would reconstruct the slice point; thus a slice vertex must correspond to a rooted vertex. Conversely, if both endpoints of a slice decomposition have positive first coordinate, dropping the first coordinate and weighting by it gives a rooted decomposition. If one endpoint has first coordinate zero, dividing the other by its first coordinate yields a feasible point plus a nonzero direction, and moving equally in both directions along it rules out being a vertex.

The face $\sigma=0$ is precisely the unit-height-sum slice of $K$. For multiple segments, normalizing each segment separately yields a nontrivial convex decomposition. For a single segment with at least two interior positive jumps, taking small steps in both directions along the sum-preserving perturbation of Lemma~\ref{reduce} also rules out being a vertex. Hence the vertices here can only be the two basic potentials.

\par\smallskip\noindent\textbf{Step 3: Undo the normalization.}
Divide $(1,u)$ by its coordinate sum, decompose, and multiply back by the original sum to get
$(1,u)=\sum_i c_i(\sigma_i,u^{(i)})$. The coefficients $c_i\sigma_i$ of terms with positive first coordinate sum to $1$, multiplying heights $u^{(i)}/\sigma_i$; terms with zero first coordinate remain as directions. For $(0,v)$, all terms must have zero first coordinate, with the zero vector represented by the empty sum.
\end{proof}
\begin{proof}[Proof of the pointwise part of Theorem~\ref{main}]
Decompose the tree height by Proposition~\ref{decomp}, applying the affine map $m$ to the rooted part and the linear map $M$ to the directional part. Since the convex coefficients sum to $1$, the root mass is counted exactly once. When all basic costs are nonnegative, every tree cost is at least the infimum over the single leaf and short two-leaf trees. The reverse inequality holds because those two classes are genuine trees. If $f$ is upper semicontinuous, Proposition~\ref{leaf} allows dropping single leaves. Choosing a single term here preserves non-increasing cost; the exact equality decomposition of the original tree weight generally involves multiple terms.
\end{proof}

\begin{cor}[Support preservation and explicit lower bound]\label{leafkeep}
For a fixed genuine tree, every term with positive coefficient in the decomposition uses only the original leaf positions. If all basic costs are nonnegative and $t+\hp\in I$, then
\[
 -f(t+\hp)\le \SCE_p f(t)\le f(t).
\]
If only $t-\hp\in I$, one may use $-f(t-\hp)$ as the lower bound.
\end{cor}
\begin{proof}
Mapping the decomposition of Proposition~\ref{decomp} to measures gives
\[
 \tau_T=\lambda_0\delta_t+\sum_j\lambda_j\tau_{\ell_j,t,\beta_j}
        +\sum_k c_k\nu_k,\qquad
 \lambda_0+\sum_j\lambda_j=1 .
\]
Here $\tau_{\ell_j,t,\beta_j}$ is the two-leaf measure of a single branching. Every coefficient and measure on the right is nonnegative. If a grid point carries no leaf in the original tree, the left-hand side has mass zero there, so no positive-coefficient term on the right can place positive mass there. Thus although extra grid points help describe the curve, the decomposition introduces no new leaves. Multiple terms may still coexist.

Adding the critical half-wave starting at $t$ to the potential of each rooted term adds jumps at the two endpoints and cancels the root. The unrooted part of Proposition~\ref{decomp} expresses the resulting cost as a nonnegative combination of basic costs. Therefore every rooted cost plus $f(t+\hp)$ is nonnegative. Taking the infimum over all trees gives the lower bound; the upper bound comes from the single leaf. The left half-wave from $t-\hp$ to $t$ also has both jumps equal to $1$. If the root sits in the middle of a finite interval too short on either side to fit a half-wave, Theorem~\ref{main} still applies; it requires only that a half-wave fit somewhere inside the interval.
\end{proof}

\paragraph{An alternative test for upper semicontinuous obstacles.}
If the cost of $\ell,\ell+\hp$ is strictly negative, fix an interior point $s$ and shift the right endpoint slightly to the right. Both outer weights tend to the same positive number, the middle weight tends to zero, and the limsup of the obstacle value at the right endpoint does not exceed the original value. Hence the limsup of the strict-triple cost is strictly negative. Under an open interval and upper semicontinuity, this allows checking failure using strict triples alone. The exact decomposition on a fixed mesh still retains critical pairs, because moving an endpoint changes the mesh.

\paragraph{Leaf-count thresholds for genuine trees.}
In this paragraph take $I=\R$ and $1<p<\infty$, and focus on $f_B=Bq-R$ from Section~\ref{sec:intro}. Denote by $\mathcal D_2$ the set of all critical pairs \eqref{pair}, and by $\mathcal D_3$ the union of $\mathcal D_2$ with all strict triples \eqref{triple}. Set
\[
 B_j=\sup_{\nu\in\mathcal D_j}\frac{\nu(R)}{\nu(q)}
 \qquad (j=2,3).
\]
Adjacent points have angular distance in $(0,\pi)$, so the cosines cannot vanish simultaneously and every denominator is strictly positive. Here $B_2$ agrees with Section~\ref{sec:intro}. Both suprema are finite and attained; see Lemma~\ref{compact}.

For $n\ge1$, let $F_{n,B}(t)$ be the infimum of costs of genuine trees rooted at $t$ with at most $n$ leaves for $f_B$. Set
\[
 B_n^{\rm tree}=\inf\{B\ge0:\ F_{n,B}(t)>-\infty\ \text{for every }t\}.
\]
\begin{prop}\label{treebound}
$B_1^{\rm tree}=0$, $B_2^{\rm tree}=B_2$, and $B_n^{\rm tree}=B_3$ for all $n\ge3$. If $B\ge B_3$, then $F_{n,B}=\SCE_p f_B$ for all $n\ge2$.
\end{prop}
\begin{proof}
The single-leaf value is finite. If $B<B_2$, pick a negative critical pair, fix an interior root, and let the right endpoint approach the critical position from the left. The numerator of the two-leaf cost tends to a positive sine factor times the negative pair sum, while the denominator tends to $0^+$, so the cost diverges. Conversely, assume $B\ge B_2$. Set $U=p(t-\ell)$, $W=p(s-t)$, and $S=U+W<\pi$. When $S\le\pi/2$, both weights are at most $1$ and the cost is bounded below by $-2\|f_B\|_\infty$. When $S>\pi/2$, set $\varepsilon=\pi-S$; then
\[
 |\sin W-\sin U|=|\sin(U+\varepsilon)-\sin U|\le\varepsilon,\quad
 |f_B(s)-f_B(\ell+\hp)|\le\|f_B'\|_\infty\varepsilon/p.
\]
Hence the numerator $\sin W f_B(\ell)+\sin U f_B(s)$ is at least
$\sin U[f_B(\ell)+f_B(\ell+\hp)]-\varepsilon(\|f_B\|_\infty+\|f_B'\|_\infty/p)$.
The pair term is nonnegative and the denominator satisfies $\sin\varepsilon\ge2\varepsilon/\pi$, yielding a uniform lower bound.

Now fix $n\ge3$. If $B<B_3$, there exists an unrooted basic direction $\nu$ with $\nu(f_B)<0$. Lemma~\ref{witness} gives a root $s$ with $F_{3,B}(s)=-\infty$, hence $F_{n,B}(s)=-\infty$, which already refutes the universal condition in the definition. One need not find a divergent three-leaf sequence at every pre-specified root; see the two counterexamples in Section~\ref{fourtrees}. If $B\ge B_3$, all basic costs are nonnegative, and by the pointwise part of Theorem~\ref{main}, for all $n\ge2$,
\[
 \SCE_p f_B(t)\le F_{n,B}(t)\le F_{2,B}(t)=\SCE_p f_B(t)>-\infty .
\]
Therefore $B_n^{\rm tree}=B_3$ for all $n\ge3$.
\end{proof}

\subsection{Four-point counterexamples and the meaning of the three-leaf test}\label{fourtrees}

\paragraph{Growing, pruning, and grafting.}
Replacing a leaf by an internal node with two new leaves is called \emph{growing}. The iteration of Proposition~\ref{three} can be carried out one branching at a time. A single branching adds one leaf; a single iteration round may include multiple branchings. Selecting fewer leaves from the original leaf set with the same root and non-increasing cost is called \emph{pruning}. On a short interval, Proposition~\ref{short} supplies such pruning, typically changing the original leaf weights.

Keeping the root and leaf positions fixed while reattaching subtrees to alter the branching order is called \emph{grafting}. To lower the cost by grafting, one must first verify that every branching in the new tree is admissible, and then compare leaf weights. The first example below shows that for a fixed leaf set the branching order may fail to simplify; the second shows that even when changing leaves is allowed, fixing the original root can obstruct three-leaf divergence. Write $d=\hp$.

\paragraph{A spacing observation.}
Every node lies in the closed convex hull of its descendant leaf positions. This follows by induction down the levels, since each parent lies strictly between its two children. In particular, if the leaf positions can be split into nonempty left and right groups such that the minimum of the right group minus the maximum of the left group is at least $d$, then they cannot be precisely the leaves of a genuine tree. Otherwise, pick a node having descendants in both groups at maximum depth from the root. Its two subtrees must each lie in a single group, so the two child roots are at distance at least $d$, contradicting admissibility. The argument also applies when leaf positions repeat.

\begin{prop}[Four points cannot always be merged sequentially]\label{seqfour}
There exist a fixed root and four leaf positions that can be grouped into two pairs, merged separately, and combined into the root, yet cannot be built by merging two leaves first and then adding one leaf at a time up to the root. Even allowing any permutation of the four leaves, no such sequential tree exists.
\end{prop}
\begin{proof}
On the real line take $h=d/10$, root $0$, and
\[
 (x_1,x_2,x_3,x_4)=h(-11,-3,3,11).
\]
Indicate a merge by parentheses. In $((x_1x_2)(x_3x_4))$, choose the two child roots as $-4h$ and $4h$. All three parents lie strictly between their two children, and all three spans equal $8h<d$.

The final step of any sequential merge must combine a single leaf with the subroot of the other three. If that single leaf is $x_1$ or $x_4$, its distance to the root is already $11h$, so the final span is even larger. If it is $x_2$, then among the remaining three leaves $x_3-x_1=14h>d$, so by the spacing observation $x_1$ cannot form a subtree with $x_3,x_4$. If it is $x_3$, the same reason with $x_4-x_2=14h>d$ rules it out. All four cases are exhausted. Among pairwise groupings, only the original pairing is admissible, since $x_1$ can only pair with $x_2$.
\end{proof}

Here sequential merging means adding one leaf at a time to an existing subtree. Simply listing the four leaf positions in increasing order does not change how many leaves sit in each of the two subtrees under the root. The example above rules out grafting from pairwise merging to sequential merging before any cost comparison is even made.

\paragraph{At a fixed root, deleting a redundant point can also change the infimum.}
Order the distinct leaf positions as $x_1<\cdots<x_n$. Call $x_j$ redundant if $x_{j+1}-x_{j-1}<d$, meaning simply that the two adjacent points can still form a short interpolation after deleting $x_j$. Write
\[
 F_{\le n}(t)=\inf_{\substack{T\text{ rooted at }t\\T\text{ has at most }n\text{ leaves}}}\tau_T(f),
 \qquad F_{\rm fin}(t)=\inf_{n\ge1} F_{\le n}(t).
\]
The leaf positions in the infimum are free to range over the whole interval.

\begin{prop}[Difference between four and three leaves at the same root]\label{sameroot}
There exist a bounded continuous obstacle $f$ on the real line and a root $x$ such that
\[
 F_{\le4}(x)=-\infty,\qquad
 F_{\le3}(x)=-\frac{\sin 0.45}{\sin 1.05}>-\infty .
\]
The four leaves can be kept fixed at the same set of positions containing a redundant point. There is another root $s$ satisfying $F_{\le3}(s)=-\infty$.
\end{prop}
\begin{proof}
Take $p=3/2$, $d=2\pi/3$, and (in radians)
\[
 x_1=0.2,\qquad x=0.5,\qquad x_2=0.9,\qquad x_3=1.9,\qquad x_4=3.2 .
\]
First prescribe only $f(x_2)=-1$ and $f(x_1)=f(x_3)=f(x_4)=0$. Since $x_3-x_1=1.7<d$, the point $x_2$ is redundant. On the other hand, $x_4-x=2.7>d$, so merging the first three leaves first and then attaching $x_4$ cannot produce the root $x$.

\smallskip\noindent\textbf{Step 1: Unbounded four-leaf cost.}
In $((x_1x_2)(x_3x_4))$, choose the child roots
\[
 y=0.35,\qquad z_\varepsilon=y+d-\varepsilon,\qquad 0<\varepsilon<0.1 .
\]
Then $x_1<y<x<x_2$ and $x_3<z_\varepsilon<x_4$, and the three spans are $0.7$, $1.3$, and $d-\varepsilon$, all strictly less than $d$. Multiplying along the path from the root to $x_2$ gives
\begin{align*}
 w_2(\varepsilon)
 &=\frac{\sin p(z_\varepsilon-x)}{\sin p(z_\varepsilon-y)}
   \frac{\sin p(y-x_1)}{\sin p(x_2-x_1)}\\
 &=\frac{\sin(0.225+p\varepsilon)\sin 0.225}
         {\sin(p\varepsilon)\sin 1.05}
 \ \longrightarrow\ +\infty .
\end{align*}
The other three leaves have zero cost, so $\tau_{T_\varepsilon}(f)=-w_2(\varepsilon)\to-\infty$. Only the internal node $z_\varepsilon$ moves.

\smallskip\noindent\textbf{Step 2: No proper subset of the original leaf set suffices.}
The root $x$ lies between $x_1$ and $x_2$, so using only the original leaf positions requires $x_1$. Omitting $x_2$ yields zero cost. Using both $x_2$ and $x_4$ also requires $x_3$, otherwise $x_4-x_2=2.3>d$ disconnects the leaf set. Hence any proper subset giving a negative cost can use only points in $\{x_1,x_2,x_3\}$. Set
\[
 H_0(t)=-\frac{\sin p(t-x_1)}{\sin p(x_2-x_1)}.
\]
This function satisfies the interpolation equality at every admissible branching, so layer by layer $\tau_T(H_0)=H_0(x)$. On $x_1,x_2$ we have $f=H_0$, and at $x_3$ we have $f=0>H_0(x_3)$, so $\tau_T(f)\ge H_0(x)$. The two-leaf tree $(x_1x_2)$ at root $x$ attains $H_0(x)=-\sin 0.45/\sin 1.05$. In particular, after deleting any single point, even allowing repeated use of the remaining positions and arbitrary reattachments, the cost has the same finite lower bound.

\par\penalty-500
\smallskip\noindent\textbf{Step 3: Even allowing arbitrary three leaves leaves a lower bound.}
To show this, we give an explicit continuous extension of the four values. Write $r_+=\max(r,0)$, and set
\begin{gather*}
 \eta_j(t)=(1-20|t-x_j|)_+,\qquad U_j=\{t:|t-x_j|<0.05\}\quad(j=2,4),\\*
 f(t)=(1-\eta_4(t))\max\{H_0(t),-\eta_2(t)\}.
\end{gather*}
This function is bounded and continuous and takes the four prescribed values. Outside $U_2$ we have $f\ge0$, and outside $U_4$ we have $f\ge H_0$. A tree rooted at $x$ with at most three leaves cannot place leaves in both $U_2$ and $U_4$. Both intervals lie to the right of $x$. Starting at the root and following the left child at each step strictly decreases the position; since the tree is finite, this path must terminate at a leaf to the left of $x$. If both intervals contained leaves, all three leaves would be used up, and the rightmost leaf would lie at distance at least $3.2-0.9-0.1=2.2>d$ from the other two, contradicting the spacing observation. If the tree avoids $U_2$, its cost is nonnegative; if it avoids $U_4$, its cost is at least $\tau_T(H_0)=H_0(x)$. Combined with equality for the two-leaf tree in Step~2, this yields the exact infimum.

\smallskip\noindent\textbf{Step 4: Three points that force divergence.}
Consider $x_2,x_3,x_4$, where $A=1.50$ and $C=1.95$; both are less than $\pi$ while $A+C=3.45>\pi$. Equation~\eqref{triple} yields the unrooted measure
\[
 \nu=\sin 1.95\,\delta_{x_2}-\sin 3.45\,\delta_{x_3}
             +\sin 1.50\,\delta_{x_4},\qquad \nu(f)=-\sin 1.95<0.
\]
All three points lie to the right of the original root. Taking $s=x_3$ as the new root and $r=x_3+u/p$ with $0<u<\pi-1.50$, branch first to $x_2,r$ and then from $r$ to $x_3,x_4$. The identity in Lemma~\ref{witness} gives
\[
 \tau_u(f)=f(x_3)+\frac{\sin u}{\sin 1.95\,\sin(1.50+u)}\,\nu(f)
          =-\frac{\sin u}{\sin(1.50+u)}
          \xrightarrow[u\uparrow\pi-1.50]{}-\infty .
\]
To transfer this divergence to the root $x$, branch $x$ first to $x_1,x_3$, and then grow the right leaf $x_3$ via the two branchings above. Since $x_3-x_1=1.7<d$ and $f(x_1)=0$, the cost of the new tree is
\[
 \tau_{U_u}(f)=\frac{\sin p(x-x_1)}{\sin p(x_3-x_1)}\,\tau_u(f)
              =\frac{\sin 0.45}{\sin 2.55}\,\tau_u(f)\longrightarrow-\infty .
\]
In the right-hand tree of the diagram below, $x_3$ appears twice—once as the root of a subtree and once as a leaf. Viewed from the root $x$, both trees have four leaves.
\begin{center}
\setlength{\unitlength}{1pt}\small
\begin{picture}(380,107)(0,-6)
\linethickness{0.5pt}
\put(90,83){\line(-4,-3){40}}\put(90,83){\line(4,-3){40}}
\put(50,53){\line(-2,-3){20}}\put(50,53){\line(2,-3){20}}
\put(130,53){\line(-2,-3){20}}\put(130,53){\line(2,-3){20}}
\put(90,83){\circle*{3.5}}\put(90,91){\makebox(0,0){$x$}}
\put(50,53){\circle*{3.5}}\put(43,54){\makebox(0,0){$y$}}
\put(130,53){\circle*{3.5}}\put(140,54){\makebox(0,0){$z_\varepsilon$}}
\multiput(30,23)(40,0){4}{\circle*{3.5}}
\put(30,14){\makebox(0,0){$x_1$}}\put(70,14){\makebox(0,0){$x_2$}}
\put(110,14){\makebox(0,0){$x_3$}}\put(150,14){\makebox(0,0){$x_4$}}
\put(90,-1){\makebox(0,0){$T_\varepsilon$ from pairwise merging}}
\put(260,83){\line(-3,-2){30}}\put(260,83){\line(3,-2){30}}
\put(290,63){\line(-3,-2){30}}\put(290,63){\line(3,-2){30}}
\put(320,43){\line(-3,-2){30}}\put(320,43){\line(3,-2){30}}
\put(260,83){\circle*{3.5}}\put(260,91){\makebox(0,0){$x$}}
\put(290,63){\circle*{3.5}}\put(301,65){\makebox(0,0){$x_3$}}
\put(320,43){\circle*{3.5}}\put(328,45){\makebox(0,0){$r$}}
\put(230,63){\circle*{3.5}}\put(230,54){\makebox(0,0){$x_1$}}
\put(260,43){\circle*{3.5}}\put(260,34){\makebox(0,0){$x_2$}}
\put(290,23){\circle*{3.5}}\put(290,14){\makebox(0,0){$x_3$}}
\put(350,23){\circle*{3.5}}\put(350,14){\makebox(0,0){$x_4$}}
\put(290,-1){\makebox(0,0){$U_u$ grown from $x_3$}}
\end{picture}
\end{center}
Reattaching the left tree into the right tree can be viewed as a graft. Both trees share the same leaf positions. In the right tree the weight at $x_1$ is constantly $\sin 2.10/\sin 2.55$, whereas in the left tree it is $w_2(\varepsilon)\sin(0.825)/\sin(0.225)$, which tends to infinity. Thus the two families have different leaf weights, yet both drive the cost at the original root to $-\infty$.
\end{proof}

\paragraph{Quantifiers in the three-leaf test.}
By Lemmas~\ref{erase}, \ref{reduce}, and~\ref{witness} and Proposition~\ref{three}, the exact equivalences are
\begin{align*}
 \exists x\in I:\ F_{\rm fin}(x)=-\infty
 &\quad\Longleftrightarrow\quad
 \exists\,\text{unrooted basic direction }\nu:\ \nu(f)<0\\
 &\quad\Longleftrightarrow\quad
 \exists s\in I:\ F_{\le3}(s)=-\infty .
\end{align*}
Here $\nu$ itself has only a finite negative cost; only along positive multiples $\lambda\nu$ does $\lambda\nu(f)\to-\infty$. Computing directly from \eqref{pair} and \eqref{triple}, the harmonic moment $\int e^{ipt}\,\dd\nu(t)$ of any unrooted basic measure vanishes. On the other hand, the real and imaginary parts of $e^{ipt}$ satisfy the interpolation equality at every branching, so the harmonic moment of a tree weight rooted at $s$ is $e^{ips}$. Lemma~\ref{witness} supplies genuine three-leaf trees whose leaf weights are precisely $\delta_s+\lambda\nu$ as $\lambda$ ranges over $(0,\infty)$ (in the critical-pair case, an intermediate leaf is placed between the two endpoints). Proposition~\ref{sameroot} shows that the final root $s$ cannot be pre-specified to equal $x$. That example concerns a general continuous obstacle and makes no such assertion about the special obstacle family $f_B$ of Section~\ref{sec:norm}.

If all unrooted basic costs are nonnegative, the measure decomposition of Corollary~\ref{leafkeep} lets us drop the unrooted terms when comparing costs and choose a single-leaf or short two-leaf term of small cost from the rooted convex combination. If there is a negative direction, we extract it first and then select a root to construct divergent trees. Hence the three-leaf test suffices to decide nontriviality of the envelope. The entire reduction does not require reattaching any given tree into a simpler one.

\section{\texorpdfstring{The $(p,p)$ norm of $aI+bH$: a three-leaf matrix-family formula}{The (p,p) norm of aI+bH: a three-leaf matrix-family formula}}\label{sec:norm}

Fix $1<p<\infty$. By Proposition~\ref{treebound}, all tree tests with $n\ge3$ yield the same threshold $B_3$. In this section we prove that this threshold equals the $p$-th power of the operator norm, and express it as the supremum of norms of a family of matrices.

\subsection{Basic costs, denominators, and critical values}

We keep the notation $\mathcal D_2,\mathcal D_3,B_2,B_3$ from before Proposition~\ref{treebound}.

Explicitly, the critical-pair cost is $B[q(\ell)+q(\ell+\hp)]-[R(\ell)+R(\ell+\hp)]$, and the strict-triple cost is
\[
 B[\sin C\,q(\ell)-\sin S\,q(s)+\sin A\,q(\beta)]
 -[\sin C\,R(\ell)-\sin S\,R(s)+\sin A\,R(\beta)].
\]
Each supremum therefore comes directly from the linear constraint on $B$ imposed by each cost.

\begin{lem}\label{compact}
After normalizing a basic measure by its total mass, $\nu(q)$ has a strictly positive lower bound depending only on $p$. Both suprema are attained within their respective families.
\end{lem}
\begin{proof}
Every such measure satisfies $\nu(e^{ip\,\cdot})=0$. For a pair this holds by phase cancellation; for a triple, factoring out $e^{ips}$ leaves
$\sin C\,e^{-iA}-\sin S+\sin A\,e^{iC}=0$, whose imaginary part cancels and whose real part vanishes by the angle-addition formula. Translating the first point by an integer multiple of $\pi$ into $[0,\pi]$ keeps the harmonic moment zero and leaves the quotient unchanged. Since the span is at most $2\hp$, both positions and normalized weights admit a simultaneously convergent subsequence.

Merge any coinciding points in the limit and drop zero weights. A single point is impossible because the total mass is $1$ while the harmonic moment is $0$. If two points remain, the two unit vectors must be equal and opposite; since the phase span is at most $2\pi$, they can only form a critical pair. If three points remain, both adjacent phase differences lie in $(0,\pi]$. If one equals $\pi$, the third vector must also be collinear, so the other difference is also $\pi$; then the outer two vectors point in the same direction and the middle mass equals the sum of the two outer masses, giving a positive combination of two adjacent critical pairs. If both differences are strictly less than $\pi$, the total phase span cannot be at most $\pi$, since projecting onto the middle phase direction (the arithmetic mean of the outer phases) makes both endpoints nonnegative and the interior point strictly positive. The two real equations of zero harmonic moment are independent, so the kernel is one-dimensional and the weights are proportional to \eqref{triple}.

For a critical pair the spacing $\hp<\pi$, and for a strict triple the first two points are also separated by less than $\pi$, so they cannot both be zeros of cosine. Thus every limiting denominator above is strictly positive, giving a uniform lower bound by contradiction. Continuity guarantees that the limiting quotient of a maximizing sequence attains the supremum. If the limit is a sum of two pairs, its quotient is the denominator-weighted average of the two pair quotients, so at least one pair attains the supremum. For the pair family itself it suffices to maximize the first point over a compact interval.
\end{proof}

\paragraph{A boundary check.}
When $b=0$, we have $R=|a|^p q$ and all quotients are equal; even if a single sample lies in the vertical direction, no $0/0$ arises because the denominator is the sum over all weights. When $a=0$, we have $R=|b|^p|\sin t|^p$, whose numerator is nonzero at vertical points ($b\ne0$). This second example shows that checking nonvanishing of the denominator for each individual shape is not enough: if the denominator could tend to zero along degenerating shapes, one could not directly pass the quotient to the limit of a maximizing sequence. Lemma~\ref{compact} rules this out.

\begin{thm}\label{norm}
Fix real inputs and complex outputs. For all $1<p<\infty$ and $a,b\in\C$,
\[
 B(p,a,b)=B_3(p,a,b).
\]
\end{thm}
\begin{proof}
Take $B$ to be the optimal operator constant. Corollary~\ref{bridge} yields a minorant, and Theorem~\ref{main} forces every basic cost to be nonnegative. Dividing by the positive denominators gives $B(p,a,b)\ge B_3$. Conversely, when $B=B_3$, all basic costs are nonnegative, and Theorem~\ref{main} produces a finite greatest envelope. Translation by $\pi$ preserves both the obstacle and interpolation, hence maps the family of minorants bijectively onto itself; the greatest minorant must therefore be $\pi$-periodic. Corollary~\ref{bridge} yields $B(p,a,b)\le B_3$.
\end{proof}

\subsection{Equivalence of the critical value with the original operator inequality}
Three layers are easily conflated. For a given $B$, tree costs are rooted, basic-measure costs are unrooted, and the operator estimate ranges over all real inputs in the function space. Writing out the intermediate transitions explicitly:
\begin{align*}
 B\ge B_3
 &\ \Longleftrightarrow\ \nu(f_B)\ge0\quad(\nu\in\mathcal D_3)\\
 &\ \Longleftrightarrow\ \inf_{T:\,\text{root at }t}\tau_T(f_B)>-\infty
      \quad(t\in\R)\\
 &\ \Longleftrightarrow\ \text{there exists a finite periodic angular minorant}\\
 &\ \Longleftrightarrow\ \int_\T F_B(u+iH_\T u)\ge0
      \quad(u\ \text{real trigonometric polynomial, mean zero})\\
 &\ \Longleftrightarrow\ \|(aI+bH_\R)u\|_p^p\le B\|u\|_p^p
      \quad(u\in L^p(\R;\R)).
\end{align*}
The first equivalence uses positive denominators, and the second uses Theorem~\ref{main} and Proposition~\ref{three}. By Corollary~\ref{leafkeep}, every root even shares the same lower bound $-\|f_B\|_\infty$. Periodicity in the third line comes from the greatest minorant and translation symmetry of the obstacle. The fourth uses both directions of Cole's theorem for analytic polynomials, and the last uses real-input transfer. Having only a single subharmonic minorant relies on the earlier maximization step to represent it by a homogeneous angular function; having only a single finite angular minorant relies on taking the greatest envelope to inherit periodicity automatically.

Conversely, if $B<B_3$, there exists an unrooted basic measure of negative cost. From it, Lemma~\ref{witness} constructs a sequence of rooted trees, each with at most three leaves, whose tree costs tend to $-\infty$. The contrapositive of Cole's theorem guarantees that some zero-center analytic polynomial violates the integral test. This argument guarantees the existence of a violator; it does not turn the three leaves directly into three Fourier frequencies.
\subsection{Restricting two- and three-point spans to one period}
\begin{prop}\label{period}
When computing $B_3$, it suffices to retain shapes of span at most $\pi$.
\end{prop}
\begin{proof}
For any basic potential $V$, form $V_{\rm per}(t)=\sum_{j\in\mathbb Z}V(t+j\pi)$. By compact support, only finitely many terms appear on each compact segment. Both the curve and its jumps are nonnegative; for any $\pi$-periodic function, merging jumps modulo $\pi$ leaves the cost unchanged. Place all jump locations and any required extra grid points on the circle so that every cell is shorter than $\hp$. With $n\ge3$ cells around the circle, indexing modulo $n$ in the interior-row formula of the matrix from Section~\ref{sec:trees} produces $M_{\rm per}$. The one-sided derivative calculation on adjacent cells also holds across the seam.

We first show that any nonzero feasible periodic potential has at least two positive jumps. Otherwise, cut open at the unique jump (or any grid point) to get an open interval of length $\pi$ carrying a single homogeneous sine arc. For every $t$ such that both $t$ and $t+\hp$ lie in this open interval, the two values are negatives of each other yet both are nonnegative, so the arc vanishes identically on a nonempty open interval, a contradiction.

On the compact slice $u\ge0$, $M_{\rm per}u\ge0$, $\sum u_j=1$, if all heights were strictly positive, at least two rows would have strictly positive jumps. Preserving all zero rows and the total height imposes at most $n-1$ homogeneous equations, so there exists a nonzero bidirectional small perturbation. Thus every vertex has at least one zero height. Decomposing into vertices by the compact-slice argument of Proposition~\ref{decomp}, cut each vertex open at one of its zeros $\ell$, retain $[\ell,\ell+\pi]$, and extend by zero outside. The new endpoint jumps are $V'(\ell+)$ and $-V'((\ell+\pi)-)$ (where $V$ denotes the periodic potential of that vertex). Both are nonnegative by nonnegativity of $V$, and their sum equals the original jump at the seam, so the periodic cost is preserved.

Decomposing again by the unrooted part of Proposition~\ref{decomp}, every basic potential lies inside this closed segment. Restoring the total height yields an equality of action $\nu=\sum c_j\nu_j$ on both $q$ and $R$ simultaneously, so
\[
 \frac{\nu(R)}{\nu(q)}
 =\sum_j\frac{c_j\nu_j(q)}{\sum_k c_k\nu_k(q)}
 \frac{\nu_j(R)}{\nu_j(q)} .
\]
At least one short-span quotient is no smaller than the original quotient; the reverse inequality holds because the restricted family is a subfamily.
\end{proof}

\subsection{Sampling matrices and endpoint coordinates}
Write the three points as $t,t+\lambda,t+D$, where $0<\lambda,D-\lambda<\hp$, $\hp\le D<2\hp$, and we may take $D\le\pi$. When $D=\hp$ the middle weight vanishes. Define
\[
 \omega=(\sin p(D-\lambda),-\sin pD,\sin p\lambda),\quad
 E\coloneqq \begin{pmatrix}1&0\\\cos\lambda&\sin\lambda\\\cos D&\sin D\end{pmatrix},
 \quad J=\begin{pmatrix}0&-1\\1&0\end{pmatrix}.
\]
\begin{cor}[Matrix family]\label{family}
Write $\|\mathbf w\|_{p,\omega}^p=\sum_j\omega_j|w_j|^p$, ignoring zero-weight coordinates. Then
\[
 B_3=\max_{\lambda,D}\max_{0\ne v\in\R^2}
 \frac{\|E(aI+bJ)v\|_{p,\omega}^p}{\|Ev\|_{p,\omega}^p},
 \qquad B_2=N_\R(aI+b\mathfrak h)^p .
\]
\end{cor}
\begin{proof}
Set $v=(\cos t,-\sin t)^{\mathsf T}$. The row with offset $\ell$ sends $v$ to $\cos(t+\ell)$ and $Jv$ to $\sin(t+\ell)$. Hence the inner quotient is precisely the quotient of the translated shape. All real unit vectors arise in this way, and homogeneity relaxes this to nonzero real vectors. Attainment of the maximum follows from Lemma~\ref{compact} and Proposition~\ref{period}.

When $D<\pi$, take the two endpoint samples as new coordinates $u=F_Dv$, where
\[
 F_D\coloneqq \begin{pmatrix}1&0\\\cos D&\sin D\end{pmatrix},\quad
 F_D^{-1}=\begin{pmatrix}1&0\\-\cot D&\csc D\end{pmatrix},
\]
\[
 F_DJF_D^{-1}=\begin{pmatrix}\cot D&-\csc D\\\csc D&-\cot D\end{pmatrix}=:\mathfrak h_D .
\]
Multiplying the middle row by $F_D^{-1}$ yields $(\cos\lambda-\sin\lambda\cot D,\sin\lambda\csc D)$, so both input and output use the norm
\[
 \|u\|_{\lambda,D}^p=\omega_1|u_1|^p+
 \omega_2\left|\frac{\sin(D-\lambda)u_1+\sin\lambda\,u_2}{\sin D}\right|^p+
 \omega_3|u_2|^p .
\]
This is an ordinary angular change of basis; only the weights involve $p$-multiples of the angle. The maximum of the inner quotient for a fixed shape is precisely the $p$-th power of the real-input norm of $aI+b\mathfrak h_D$ in this norm. At $D=\hp$ the outer weights are equal and the common factor cancels, recovering $\mathfrak h$.

If $D=\pi$ is an admissible strict shape, the first and last rows are dependent, while the first and middle rows remain independent with positive weights. Fixing $\lambda$ and taking admissible $D\uparrow\pi$, the sampling denominator on the real unit circle has a positive minimum in the limit, so the quotient converges uniformly and taking the maximum commutes with the limit. If one instead parameterizes by $u=(1,s)^{\mathsf T}$, the omitted direction is recovered by letting $|s|\to\infty$.
\end{proof}

\section{Domain of validity of the two-point formula and the norm in the strict region}\label{sec:twopoint}
The preceding section gave the maximum quotient. Here we first establish a criterion for the two-point formula to hold, then treat the purely imaginary ratio and the case $p\ge2$. For $1<p<2$, we obtain a coefficient-by-coefficient equality criterion, a norm formula when $B_3>B_2$, and the minimal radius required for equality at every phase on the circle.

\subsection{A coefficient-by-coefficient window criterion}
For any $p>1$, by Theorem~\ref{norm}, $B_2=B_3$ is equivalent to nonnegativity of the costs of all strict triples for $f_{B_2}$. Below, for $1<p<2$, we reduce this multi-point check to comparing a single sine curve against the obstacle.

\begin{thm}\label{window}
Set $\gamma\coloneqq \pi-\hp$ and $1<p<2$. Take any starting angle $\ell$ attaining the maximum quotient over critical pairs, let $\beta=\ell+\hp$ and $f=f_{B_2}$, and put
\[
 P_\ell(t)=f(\ell)\cos p(t-\ell)+p^{-1}f'(\ell)\sin p(t-\ell).
\]
Then $B_2=B_3$ if and only if
\[
 P_\ell(t)\le f(t)\qquad(\ell-\gamma\le t\le\ell+\pi).
\]
One may also choose any starting angle and replace $B_2$ by the quotient of that pair when forming the obstacle and curve; as soon as the window test passes, that quotient is the optimal constant.
\end{thm}
\begin{proof}
Since $p>1$, $f$ is continuously differentiable, including at points where the linear combination vanishes. Because $f(t)+f(t+\hp)\ge0$ vanishes at $\ell$, its derivative vanishes there as well. Hence $P_\ell$ agrees with $f$ in both value and derivative at both endpoints.

If equality holds, let $g=\SCE_p f$, which is finite. Taking the half-wave $P$ of Lemma~\ref{erase}, we have
\[
 0=f(\ell)+f(\beta)=(f-g)(\ell)+(f-g)(\beta)+\int P\,\dd(\Lop g).
\]
The last term follows by integration by parts from $\Lop P=\delta_\ell+\delta_\beta$; one may also smooth $g$ by convolution first and then use continuity and compact support of $P$ together with local weak convergence of positive measures. All three terms are nonnegative. The half-wave is strictly positive in the interior, so $g$ solves the homogeneous equation on the main arc and touches the obstacle at both endpoints. At a contact point we have $g'_-\ge f'\ge g'_+$, while the convex coordinates of Proposition~\ref{short} imply $g'_-\le g'_+$, so the derivatives match. Uniqueness for the initial-value problem gives $g=P_\ell$ on the main arc.

Set $k\coloneqq g-P_\ell$; subtracting a homogeneous solution preserves $p$-sine-convexity. For $\beta<t<\beta+\hp$, choose $s$ in the main arc close enough to $\beta$ that $t-s<\hp$; interpolation yields
$0=k(\beta)\le\sin p(\beta-s)\,k(t)/\sin p(t-s)$, so $k(t)\ge0$. For $\ell-\hp<t<\ell$, choose $s$ in the main arc close to $\ell$ to obtain
$0=k(\ell)\le\sin p(s-\ell)\,k(t)/\sin p(s-t)$. Since $\gamma<\hp$, the entire window is covered.

Conversely, use $P_\ell$ on $[\ell,\beta]$ and $\max(P_\ell(t),P_\ell(t-\pi))$ on $[\beta,\ell+\pi]$, and extend $\pi$-periodically. The argument of the second branch before shifting lies in $[\ell-\gamma,\ell]$, so neither branch exceeds $f$. At $\beta$ the first branch touches; if the second branch also touches, its right derivative is at most $f'(\beta)$, so the right derivative of the maximum still equals that of the first branch. At $\ell+\pi$ the second branch touches; if the first also touches, its left derivative is at least $f'(\ell+\pi)$, so the left derivative of the maximum (the smaller of the two) still matches. Inside the complementary arc apply Lemma~\ref{sup}, and at junctions apply Corollary~\ref{dist}. The resulting finite minorant yields $B_3\le B_2$.

If the starting angle is arbitrary, denote its quotient by $B(\ell)$ and temporarily take $f_{B(\ell)}$ as the obstacle. Both endpoint values match automatically, and the right endpoint is an interior point of the window, where nonnegativity and vanishing of the residual force the right derivatives to match as well. The construction above gives $B_3\le B(\ell)\le B_2\le B_3$.
\end{proof}

\subsection{Exact formula for purely imaginary ratios}\label{sec:pure}
Below take $a=1$, $b=i\tau$, $\tau>0$. To distinguish from angular variables, denote by $\tau_c(p)$ the critical parameter in HKV Theorem~5.5. Set
\[
 c\coloneqq \frac{\pi}{2p},\quad \Phi_\tau(t)\coloneqq (\cos^2t+\tau^2\sin^2t)^{1/2},\quad
 \rho_\tau(\sigma)\coloneqq
 \frac{\Phi_\tau(\sigma/p)^p+|\cos\sigma|}
 {|\cos(\sigma/p)|^p+|\cos\sigma|}.
\]
\begin{ext}[HKV \cite{HKV}, Theorem~5.3~(5.10) and Theorem~5.5~(5.17)--(5.18)]
Let $1<p<2$, $\mu\coloneqq (1+\tau^2\tan^2 c)^{1/2}$, and $\kappa\coloneqq 1-\cos^{p-1}c/\sin c$.
The equation $\mu^{2-p}=1+\kappa(\mu^2-1)$ has a unique root $\mu_c$ in $\mu>1$, corresponding to
$\tau_c(p)\coloneqq\sqrt{\mu_c^2-1}/\tan c\in(0,1)$. The trivial root $\mu=1$ corresponds to $\tau=0$.
If $\tau_c(p)\le\tau\le1$ or $\tau\ge\sqrt{1-p/3}$, then for real inputs on the circle,
$\|(I+i\tau H_\T)u\|_p^p\le\mu^p\|u\|_p^p$.
\end{ext}

\begin{thm}\label{pure}
If $1<p<2$, then
\[
 B(p,1,i\tau)=\max_{\pi/2\le\sigma\le\pi}\rho_\tau(\sigma).
\]
When $\tau\ge\tau_c(p)$ we have $B_2=B_3=\mu^p$. When $0<\tau<\tau_c(p)$ the maximum is strictly greater than $\mu^p$.
\end{thm}
\begin{proof}
\textbf{Lower bound.}
The two terms in the denominator cannot vanish simultaneously. Set $u\coloneqq \sigma/p$; for $c<u<\hp$, take the three points $-u,0,u$. Equation~\eqref{triple} assigns outer weights $\sin\sigma$ and middle weight $-2\sin\sigma\cos\sigma$. Using evenness and canceling $2\sin\sigma$, the resulting quotient is precisely $\rho_\tau(\sigma)$. The left endpoint is a critical pair, and the right endpoint is obtained as a continuous limit. Hence, setting $B_*=\max\rho_\tau$, we have $B_3\ge B_*\ge\rho_\tau(\pi/2)=\mu^p>1$ and $B_2\ge\mu^p$. When $\tau\ge\tau_c(p)$, the two estimates quoted above cover the entire range, and combining with Proposition~\ref{transfer} completes this case.

\par\smallskip\textbf{Below the critical value the maximizer leaves the left endpoint.}
Now assume $0<\tau<\tau_c(p)$. Write $f_B=B|\cos t|^p-\Phi_\tau^p$. Factoring out $\cos^p t$ near $c$ and differentiating, the bracket vanishes at $B=\mu^p$, $t=c$, so
\[
 -p^{-1}f_{\mu^p}'(c)=\cos^p c\,\mu^{p-2}\tau^2\tan c\sec^2 c
 =(1-\kappa)(\mu^2-1)\mu^{p-2}.
\]
Taking the right derivative of the quotient and using that $|\cos\sigma|$ has right derivative $1$ at the left endpoint gives
\[
 \cos^p c\,\rho_\tau'(\pi/2+)
 =-p^{-1}f_{\mu^p}'(c)+1-\mu^p
 =\mu^{p-2}[\mu^{2-p}-1-\kappa(\mu^2-1)].
\]
The second derivative of the bracket with respect to $\mu$ is $-(2-p)(p-1)\mu^{-p}-2\kappa<0$ ($\kappa>0$ also follows from the critical equation). It vanishes at $1$ and at the critical $\mu$, so it is strictly positive in between. Therefore $B_*>\mu^p$.

\par\smallskip\textbf{Locating the maximizer within a half-period.}
Set $f\coloneqq f_{B_*}$ and $D(t)\coloneqq f(t)-(B_*-1)\cos(pt)$. On $[c,\hp]$ we have
\[
 D(t)=(|\cos t|^p+|\cos pt|)(B_*-\rho_\tau(pt))\ge0.
\]
If $\pi/2<t\le\hp$, set $s=\pi-t$. When $s\ge c$,
\[
 D(t)-D(s)=2(B_*-1)\sin(p\pi/2)\sin p(t-\pi/2)>0.
\]
When $s<c$, we have $f(t)=f(s)=\cos^p s[B_*-(1+\tau^2\tan^2s)^{p/2}]>0$ and $\cos pt<0$. Thus no contact occurs in either case. Choosing any maximizer $\sigma_*$ and putting $u_*\coloneqq \sigma_*/p$, we obtain $c<u_*\le\pi/2$. It is an interior point of $[c,\hp]$, so $D(u_*)=D'(u_*)=0$. Since $f'(\pi/2)=0$ whereas $p(B_*-1)\sin(p\pi/2)>0$, we have $u_*<\pi/2$.

\par\smallskip\textbf{The curvature can have only one negative interval.}
On $0<t<\pi/2$, set $\lambda\coloneqq (1+\tau^2\tan^2t)^{1/2}$ and $h=\Lop f$. To verify the sign of HKV~(5.11) here, put $W=x^2+\tau^2 y^2$ and differentiate twice directly to obtain
\[
 \Delta W^{p/2}=p(1+\tau^2)W^{p/2-1}
 +p(p-2)(x^2+\tau^4y^2)W^{p/2-2}.
\]
Using $x^2+\tau^4y^2=\tau^2 W+(1-\tau^2)x^2$, substituting $W=x^2\lambda^2$ on the unit circle, and subtracting this term gives
\begin{align*}
 h(t)&=-\cos^{p-2}t\,\varphi(\lambda),\\
 \varphi(\lambda)&=p[1+(p-1)\tau^2]\lambda^{p-2}
 -p(2-p)(1-\tau^2)\lambda^{p-4}-p(p-1)B_*,\\
 \varphi'(\lambda)&=p(2-p)\lambda^{p-5}
 [(4-p)(1-\tau^2)-(1+(p-1)\tau^2)\lambda^2].
\end{align*}
As $\lambda$ increases from $1$ to $\infty$, the bracket strictly decreases and $\varphi$ tends to a negative limit at infinity. Ignoring isolated zeros, $h$ can therefore only be all positive, negative then positive, or positive–negative–positive. The singularity near $\pi/2$ is at most $|\cos t|^{p-2}$, which is integrable since $p>1$.

\par\smallskip\textbf{Deducing the full-segment comparison from tangency.}
So far we know only $D\ge0$ on $[c,\hp]$; we still need to control $[0,c)$. Define
\[
 Z(t)=\frac{D(t)}{\sin pt},\qquad
 M_0(t)=D'(t)\sin pt-pD(t)\cos pt .
\]
Direct differentiation gives $Z'=M_0/\sin^2 pt$ and $M_0'=h\sin pt$. By evenness and $D(0)=0$ we have $D'(0)=0$, so $Z(0+)=M_0(0)=0$. Tangency gives $Z(u_*)=M_0(u_*)=0$, and sine is strictly positive on $(0,u_*]$.

If $h$ is all positive, $M_0$ rises strictly from zero and cannot return to zero. If $h$ is negative then positive, for $M_0$ to return to zero at $u_*$ it would have to remain negative beforehand, making $Z$ strictly decrease so it could not return to zero either. Only the positive–negative–positive pattern remains; denote its two sign changes by $s_1<s_2$. Initially $M_0$ is strictly positive, and since $Z$ vanishes at both endpoints, $M_0$ must become negative before $u_*$. Its first sign change from positive to negative can occur only on the strictly decreasing segment $(s_1,s_2)$. To return to zero afterward we must have $s_2<u_*$, with $M_0$ remaining negative on the final rising segment until $u_*$. Thus $Z$ increases then decreases while vanishing at both endpoints, giving $D\ge0$ on $[0,u_*]$ and simultaneously $h>0$ on $(u_*,\pi/2)$.

\par\smallskip\textbf{Constructing the minorant.}
On $[-\pi/2,\pi/2]$, take $(B_*-1)\cos pt$ for $|t|\le u_*$ and $f(t)$ elsewhere, and extend $\pi$-periodically. Evenness and the comparison just proved give the minorant inequality. The curvature is zero in the middle and nonnegative outside. The two interior junctions have no derivative jump by tangency; at the periodic junction $f$ is $C^1$ with locally integrable second derivative. Corollaries~\ref{dist} and~\ref{bridge} give $B(p,1,i\tau)\le B_*$. Combining with the lower bound finishes the proof.
\end{proof}
\begin{cor}
If $1<p<2$, $a\ne0$, and $b/a=\pm i\tau$, multiplying the formula above by $|a|^p$ gives the corresponding optimal constant.
\end{cor}
\begin{proof}
For real inputs both $u$ and $Hu$ are real, so after factoring out $a$ the two signs produce complex-conjugate outputs of equal modulus.
\end{proof}

\subsection{\texorpdfstring{The two-point formula for $p\ge2$}{The two-point formula for p≥2}}
We continue to take real inputs and complex outputs.
\begin{thm}\label{C2}
If $p\ge2$, then for all $a,b\in\C$,
\[
 B(p,a,b)=B_2(p,a,b)=N_\R(aI+b\mathfrak h)^p .
\]
\end{thm}

\paragraph{Two comparisons needed in the proof.}
Below we show that the quotient of every unrooted basic weight is at most the quotient of some critical pair. Finding a pair separately for each real projection is not enough, because the pair on the right-hand side must remain fixed when averaging. Accordingly, we first use HKV Theorem~4.1 to obtain the real-direction ratio bound \eqref{HKratio}, then build minorants for the auxiliary obstacles $\beta q-R_\lambda$ to prove the local second-moment bound of Lemma~\ref{momkey}, and finally combine the two comparisons to select a single pair valid simultaneously for all projections—avoiding constructing a separate minorant for each original complex-coefficient obstacle $B_2q-R$.
When $p=2$, every basic weight $\mu$ satisfies $\int e^{2it}\,\dd\mu(t)=0$. Its real part equates the squared integrals of sine and cosine, and its imaginary part kills the cross term, so every quotient equals $|a|^2+|b|^2$. Assume $p>2$ below.

Given a basic weight $\mu$, define two positive $\pi$-periodic functions
\[
 F(v)\coloneqq \int q(v+t)\,\dd\mu(t),\qquad Q(v)\coloneqq q(v)+q(v+\hp).
\]
Translating two or three points changes only the starting angle, leaving spacings and weights unchanged. Hence Lemma~\ref{compact} ensures that $F(v)$ and $Q(v)$ are strictly positive for all $v$. Fix a real number $h$ and choose the real coefficients $\cos h$ and $-\sin h$, making the output sample $\cos(v+t+h)$. Substituting into Theorem~\ref{norm} and using the sharp real-coefficient formula of HKV Theorem~4.1 gives
\begin{equation}\label{HKratio}
 \frac{F(v+h)}{F(v)}\le M(h):=\max_s\frac{Q(s+h)}{Q(s)} .
\end{equation}
Here the optimal starting angle on the right may depend on $h$. Maximizing in each direction first and then averaging those maxima generally yields too large a bound. To make the complex-modulus integral fall inside the two-point quotient, we need a single $s_*$ such that
\begin{equation}\label{single}
 \frac{F(h)}{F(0)}\le \frac{Q(s_*+h)}{Q(s_*)}\quad\text{for every real }h .
\end{equation}
To obtain this, we first compare second-order rates of change when first-order rates match, and then pass from local comparison to global domination.

\subsubsection{Monotone intervals of the two-point quotient}
For $\theta=v+t$, taking $q(\theta)\,\dd\mu(t)/F(v)$ as a probability weight, denote the first two moments of $\tan\theta$ by $m_1,m_2$. When $\cos\theta=0$, the two weighted integrands take the continuous value zero of $|\cos\theta|^{p-2}\cos\theta\sin\theta$ and $|\cos\theta|^{p-2}\sin^2\theta$ (using $p>2$). Setting $G\coloneqq (\log F)'$, we have
\begin{equation}\label{moment}
 G=-pm_1,\qquad G'=p[(p-1)m_2-1-pm_1^2].
\end{equation}
This follows by substituting $q'=-pq\tan\theta$ and $q''=pq[(p-1)\tan^2\theta-1]$ into $F''/F-(F'/F)^2$. We use the same formulas for $H_0=(\log Q)'$, writing its moments as $m_{j,Q}$.

\begin{lem}\label{branches}
Over one period, $H_0$ has exactly one strictly increasing arc and one strictly decreasing arc. Given the same first moment, the second moment is larger on the increasing arc. Denoting this upper boundary by $m_2=N(m_1)$, the function $N$ is strictly concave on its closed domain.
\end{lem}
\begin{proof}
Set $c\coloneqq \cos\hp$, $s=\sin\hp$, and $n=p-1$. Where both cosines are nonzero, write
$c_1=\cos v$, $c_2=\cos(v+\hp)$, $e=\sg(c_1c_2)$, and $u=\log|c_1/c_2|$.
The two slopes are $(c-c_2/c_1)/s$ and $(c_1/c_2-c)/s$, with weights $|c_j|^p/Q$. The variance of a two-point distribution equals the product of the weights times the squared difference of the slopes, so
\[
 m_{2,Q}-m_{1,Q}^2=\frac{|c_1c_2|^{p-2}s^2}{Q^2},\qquad
 \frac{1+m_{1,Q}^2}{m_{2,Q}-m_{1,Q}^2}
 =\frac{\cosh(nu)+ec}{\cosh u-ec}.
\]
For the second identity, compute $1+m_{2,Q}=(|c_1|^{p-2}+|c_2|^{p-2})/Q$, divide by the variance and subtract $1$, and use $c_1^2+c_2^2-2cc_1c_2=s^2$. By \eqref{moment}, $H_0'$ has the same sign as
$n\cosh u-\cosh(nu)-pec$. Since $n>1$, the difference of the first two terms has derivative $n(\sinh u-\sinh(nu))<0$ for $u>0$, decreasing from $p-2$ to $-\infty$. Moreover, $c=\sin(\pi(p-2)/(2p))>(p-2)/p$, as sine lies strictly above its endpoint chord. Hence the derivative is everywhere negative on the same-sign arc and positive only on a central segment of the opposite-sign arc. On each arc $u'=\tan(v+\hp)-\tan v=s/(c_1c_2)$, so $u$ runs from $-\infty$ to $+\infty$ (or vice versa), yielding precisely two turning points. At zeros of cosine $Q$ remains $C^2$, so the decreasing pieces merge by continuity. If two phases share the same $H_0$, they share the same first moment, and comparing derivatives via \eqref{moment} shows that the increasing branch gives the larger second moment.

We now parameterize this upper boundary. Set $\nu\coloneqq p-2$, $\alpha=\nu/p$, and $\xi=pu/2$. By reflection and swapping endpoints we may take $\xi\ge0$, and set $R_0=e^{-2\xi/p}$. On the opposite-sign arc the two slopes are
\[
 T=(c+R_0)/s,\qquad -S=-(c+1/R_0)/s ,
\]
with weight ratio $1:R_0^p$. For instance, $sm_{1,Q}=[c(1-R_0^p)+R_0-R_0^{p-1}]/(1+R_0^p)$. Multiplying numerator and denominator by $e^\xi$ and doing the same for the second moment gives
\begin{align*}
 Y=s m_{1,Q}&=\frac{c\sinh\xi+\sinh(\alpha\xi)}{\cosh\xi},\\
 Z=s^2 m_{2,Q}-c^2&=\frac{\cosh((2\alpha-1)\xi)+2c\cosh(\alpha\xi)}{\cosh\xi}.
\end{align*}
Define
\begin{align*}
 D&\coloneqq c+\alpha\cosh(\alpha\xi)\cosh\xi-\sinh(\alpha\xi)\sinh\xi,\\
 A_j&\coloneqq \cosh(j\xi)\sinh\xi-j\sinh(j\xi)\cosh\xi.
\end{align*}
Differentiating yields
\[
 Y'=\frac{D}{\cosh^2\xi},\quad
 \frac{\dd Z}{\dd Y}=-\frac{A_{2\alpha-1}+2cA_\alpha}{D},\quad
 D'=-(1-\alpha^2)\sinh(\alpha\xi)\cosh\xi.
\]
In the interior of the increasing arc we have $D>0$, because $u$ decreases with phase while $m_{1,Q}=-H_0/p$ also decreases. Moreover, $A_j'=(1-j^2)\cosh(j\xi)\cosh\xi>0$ for $|j|<1$. The numerator increases strictly from $0$ while the denominator decreases to $0$, so the slope decreases strictly from $0$ to $-\infty$. Reflection makes $Y$ odd and $Z$ even, preserving strict concavity on the other half as well.
\end{proof}

\subsubsection{A local second-moment bound}
\begin{lem}\label{momkey}
For each real $\lambda$, define
\[
 R_\lambda(t)\coloneqq |\cos t|^{p-2}(\sin^2t+2\lambda\cos t\sin t),\qquad
 \beta\coloneqq \max_v\frac{R_\lambda(v)+R_\lambda(v+\hp)}{Q(v)} .
\]
Then every basic weight satisfies $\int(\beta q-R_\lambda)\,\dd\mu\ge0$.
\end{lem}
\begin{proof}
By reflection we may reduce to $\lambda\ge0$. The preceding lemma shows that we are maximizing $N(m_1)+2\lambda m_1$. Since the endpoint slopes are infinite, for finite $\lambda$ the maximum lies in the interior of the increasing arc, and we may take $\xi\ge0$. Denote the maximizing pair by $\ell,\ell+\hp=\beta_0$, lying on opposite sides of the vertical angle, and retain $T,S,R_0,D$ from the preceding lemma. The stationary-point slope is $-2\lambda$, so
\begin{equation}\label{statC}
 \lambda=\frac{A_{2\alpha-1}+2c A_\alpha}{2sD}.
\end{equation}
Set $f\coloneqq \beta q-R_\lambda$. The pair sum and its derivative both vanish, so the homogeneous arc $P(t)=\operatorname{Re}(C_0 e^{ipt})$ determined by $f(\ell),f'(\ell)$ also matches at the right endpoint. We use $P$ on this segment and $f$ elsewhere. It suffices to prove $P\le f$ on the main arc and $\Lop f\ge0$ on the complementary arc. Writing $u=\tan t$ away from vertical points,
\begin{align}
 \Lop f&=|\cos t|^{p-2}\mathcal P(u),\nonumber\\
 \mathcal P(u)&=p(p-1)\beta-2-2(p-1)\nu\lambda u+\nu(1-\nu)u^2 .
 \label{quadr}
\end{align}
To check the coefficients, write $f=|\cos t|^p k(u)$ and use $u'=1+u^2$; factoring out $|\cos t|^{p-2}$ yields $p(p-1)k-2(p-1)uk'+(1+u^2)k''$, and substituting $k=\beta-2\lambda u-u^2$ gives \eqref{quadr}.

\par\smallskip\textbf{Case 1: $p>3$.}
Testing the symmetric pair $\xi=0$ gives $\beta\ge T_0^2$, where $T_0=(1+c)/s>1$. Hence in \eqref{quadr} the constant term is positive and the quadratic term is negative. On the projective line there are two sign changes, and the negative segment containing the vertical angle is connected. Here $f$ is $C^1$ and its second derivative is at worst $O(|\cos t|^{p-4})$, which is integrable. Setting $D_0\coloneqq f-P$, the double zeros at both endpoints give
$\int_\ell^{\beta_0}(\Lop f)e^{ipt}\,\dd t=0$ after integrating by parts twice. If $\Lop f$ did not change sign on the main arc, testing against the positive half-wave would give a contradiction; if it changed sign only once, testing against the sine vanishing at that point would again give a fixed-sign product and a contradiction. Hence both sign changes lie inside the main arc. The vertical point lies there with negative curvature, while the complementary arc avoids the vertical point and includes the zero-slope direction; thus the curvature is positive on the complementary arc and positive–negative–positive on the main arc.

Set $M_0\coloneqq D_0'\sin p(t-\ell)-pD_0\cos p(t-\ell)$, so that $M_0'=(\Lop f)\sin p(t-\ell)$. Since $M_0=0$ at both endpoints, it strictly increases, then decreases, then increases back to zero, crossing from positive to negative only once. The derivative of $D_0/\sin p(t-\ell)$ has the same sign as $M_0$, and its limits at both endpoints vanish by the double zeros, so $D_0\ge0$. After splicing, Corollary~\ref{dist} yields a minorant and Theorem~\ref{main} completes this case.

\par\smallskip\textbf{Case 2: $2<p<3$.}
The second derivative at the vertical point need not be integrable here, so we cannot integrate by parts across it as above. We first control the complementary arc and the right half of the main arc, and then handle the left half via a lower-frequency ($\nu$) positive kernel. First prove
\begin{equation}\label{fixedtest}
 \beta>\frac{2}{p(p-1)}+2\lambda\alpha T_0 .
\end{equation}
Take the fixed opposite-sign test $R_0=1/2$, and in this test alone set $U=2^{-\nu}$. Then
\[
 s m_1=\frac{c(1-U/4)+(1-U)/2}{1+U/4},\qquad
 m_2\ge\frac{1/4+U}{1+U/4}.
\]
By convexity $U\le1-\nu/2$, and $3\alpha/2\le c\le\pi\alpha/2$ follows from the chord and tangent bounds for sine on $0\le\alpha\le1/3$. To prove $sm_1>\alpha(1+c)$, subtract $\alpha(1+c)(1+U/4)$ from the numerator on the left and divide by $\alpha$. Using $U/4\le1/4-\nu/8$ yields the lower bound
\[
 \frac32(3/4+\nu/8)+(2+\nu)/4-(1+c)(5/4-\nu/8)
\]
(the second term uses $U\le1-\nu/2$ and $\alpha=\nu/(2+\nu)$, so $(1-U)/(2\alpha)\ge\nu/(4\alpha)=(2+\nu)/4$). Expanding gives $\tfrac38+\tfrac{9}{16}\nu-\tfrac54 c+\tfrac18 c\nu$. When $\nu\le2/5$, dropping the positive term $\tfrac18 c\nu$ and substituting $c\le\pi\nu/4$ gives the lower bound $\tfrac38+(\tfrac{9}{16}-\tfrac{5\pi}{16})\nu$; since $\tfrac{9}{16}-\tfrac{5\pi}{16}<0$, its minimum on this range occurs at $\nu=2/5$ and equals $\tfrac35-\tfrac{\pi}{8}>0$. When $\nu>2/5$, since $0<\nu<1$, the expression $-\tfrac54 c+\tfrac18 c\nu$ is strictly decreasing in $c$; substituting $c\le1/2$ yields precisely $-\tfrac14+\tfrac58\nu>0$. Furthermore, $1-U\le\nu\log2<0.70\nu$ implies $m_2\ge1-0.525\nu>2/[(2+\nu)(1+\nu)]$, since multiplying both sides by $(2+\nu)(1+\nu)$ gives left minus right equal to $\nu(\tfrac{39}{20}-\tfrac{23}{40}\nu-\tfrac{21}{40}\nu^2)\ge0.85\nu>0$ for $0<\nu<1$. This proves \eqref{fixedtest}.

Now consider the maximizing pair. Using $T\le T_0$ and $\nu=p\alpha$, substituting \eqref{fixedtest} into \eqref{quadr} shows $\mathcal P(u)>0$ for all $u\le T$. This covers the complementary arc $[-S,T]$ as well as all negative slopes from the right endpoint up to the vertical angle. By the double zero at the right endpoint, on the right half-arc we have
\[
 f(t)-P(t)=\frac1p\int_t^{\beta_0}\sin p(v-t)\,\Lop f(v)\,\dd v\ge0.
\]
Take first $t<\beta_0$ strictly to the right of the vertical angle, and conclude at the endpoint by continuity.

\par\smallskip\textbf{Left half-arc: lowering the frequency.}
On the side where $\cos t>0$, divide the height difference by $\cos^p t$ and write it as a function of $u=\tan t$:
\[
 D_1(u)=\beta-2\lambda u-u^2-\operatorname{Re}[C_0(1+iu)^p].
\]
Since $1+iu=e^{it}/\cos t$, differentiating twice lowers the frequency to $p-2=\nu$:
\[
 D_1''(u)=-2+p(p-1)|\cos t|^{-\nu}H_1(t),\qquad
 H_1(t)=\operatorname{Re}(C_0e^{i\nu t}).
\]
On the side where $\cos t<0$, use $t-\pi$ as the argument and replace the coefficient by $C_0e^{ip\pi}$. Because $e^{i(p-\nu)\pi}=1$, the second-derivative formula uses the same $H_1$. At the two endpoint double zeros, the chain rule gives $D_1''=\mathcal P(u)/(1+u^2)$, so setting $c_0\coloneqq 2/[p(p-1)]$ yields
\[
 \frac{H_1(t)}{c_0|\cos t|^\nu}
 =1+\frac{\mathcal P(u)}{2(1+u^2)}\quad(t=\ell,\beta_0).
\]
Take the homogeneous arc $H_2$ of frequency $\nu$ obtained by lowering the left endpoint value to $c_0\cos^\nu\ell$ while keeping the right endpoint unchanged. Since $\nu\hp<\pi$, both interpolation weights are nonnegative, so $H_1\ge H_2$. It remains only to verify
\begin{equation}\label{endtest}
 R_0^\nu\left(1+\frac{\mathcal P(-S)}{2(1+S^2)}\right)
 \ge 1-4c^2-2cR_0 .
\end{equation}
The right-hand side equals $\cos(\nu\hp)-T\sin(\nu\hp)$; by the initial-value formula for homogeneous arcs, this gives precisely $H_2'(\ell)\ge(c_0\cos^\nu t)'|_{t=\ell}$. Moreover,
\[
 (\partial_t^2+\nu^2)(H_2-c_0\cos^\nu t)
 =c_0\nu(1-\nu)\cos^{\nu-2}t>0 .
\]
Applying the initial-value formula from the left endpoint, both the derivative term and the integral term are nonnegative, so $H_1\ge c_0\cos^\nu t$ all the way to the vertical point. Consequently $D_1''\ge0$, and the double zero at $T$ gives $D_1\ge0$. Appendix~\ref{appbound} verifies \eqref{endtest} term by term. Combining the two sides gives the full minorant on the main arc. After splicing, the smooth homogeneous arc covers the vertical point, so the cusp of the original obstacle no longer enters the curvature calculation.

\par\smallskip\textbf{Case 3: $p=3$.}
Let the exponent approach $3$ from above, keeping the phase differences $A,C$ of the basic weight fixed (with actual distances $A/p,C/p$) and the first angle fixed. For two points keep the first angle fixed and take the second angle to be the first plus $\pi/p$. The weights stay fixed and all weighted moment integrands are continuous; in particular, the factor $|\cos t|^{p-2}$ near vertical points tends uniformly to zero near $p=3$. The pair quotient is continuous on a compact neighborhood of the exponent and starting angle with a positive lower bound on the denominator, so its maximum is also continuous. Passing to the limit finishes the proof.
\end{proof}

\subsubsection{Deducing \texorpdfstring{$B=B_2$}{B=B₂} from the second-moment estimate}
\begin{proof}[Proof of Theorem~\ref{C2}]
Taking logarithms in \eqref{HKratio}, using
$\log Q(s+h)-\log Q(s)=hH_0(s)+o(|h|)$ uniformly on the compact circle, and letting $h\to0^+$ and $h\to0^-$ separately gives
$\min H_0\le G(v)\le\max H_0$. Thus $m_1$ lies in the domain of $N$ defined in Lemma~\ref{branches}. Let $\psi$ be the inverse of $H_0$ on the closed increasing arc, fixed to a single lift on the real line.

Translating $\mu$ arbitrarily and applying Lemma~\ref{momkey} gives
\[
 m_2+2\lambda m_1\le\max_\eta\{N(\eta)+2\lambda\eta\}.
\]
If $m_1$ is an interior point, set $2\lambda=-N'(m_1)$; by concavity the right-hand side is attained at $m_1$, so $m_2\le N(m_1)$. If $m_1$ is the right endpoint, let $\lambda\to+\infty$: the maximizer must tend to the right endpoint (otherwise finite $N$ cannot offset the linear loss), and $2\lambda(\eta-m_1)\le0$. For the left endpoint, let $\lambda\to-\infty$. By \eqref{moment},
\[
 G'(v)\le H_0'(\psi(G(v))).
\]
Hence $A(v)=\psi(G(v))-v$ is nonincreasing. To avoid divergence of the inverse derivative at the endpoints, truncate $G$ to the closed interval inset by $\delta$ from both ends of its range. The composition is absolutely continuous on compact segments; by the chain rule its derivative is at most $1$ where untruncated and $0$ almost everywhere where truncated. Integrating and letting $\delta\downarrow0$ gives the claimed monotonicity. Moreover, $A(v+\pi)=A(v)-\pi$.

It remains to explain why the global maximum can be sought on the increasing branch alone. Given $0<h<\pi$, stationary points of $Q(t+h)/Q(t)$ satisfy $H_0(t+h)=H_0(t)$. Over one period, as the common value increases, the forward spacing from the increasing branch to the decreasing branch decreases strictly from $\pi$ to $0$, while the reverse spacing increases from $0$ to $\pi$. Thus there is one stationary point of each type. At the former, the second derivative of the logarithm is $H_0'(t+h)-H_0'(t)<0$, so it attains $M(h)$.

Set $s_*=A(0)$ and let $v_0$ maximize $F(v)/Q(s_*+v)$. If $s_*+v_0$ lies in the interior of the decreasing branch, step backward to its dominating counterpart $s_*+v_1$ on the increasing branch, with $0<v_0-v_1<\pi$. By the stationary-point conclusion above and \eqref{HKratio},
\[
 \frac{F(v_0)}{F(v_1)}\le M(v_0-v_1)=\frac{Q(s_*+v_0)}{Q(s_*+v_1)}.
\]
Hence $v_1$ also attains the maximum. Choosing such a maximizer $v_1$ on the closed increasing arc, stationarity gives $G(v_1)=H_0(s_*+v_1)$. Pick the representative differing by an integer number of periods so that $A(v_1)=s_*$. Since $A(0)=s_*$ and $A$ is nonincreasing, $A$ is constant between $0$ and $v_1$, so $G(v)=H_0(s_*+v)$ there and the logarithmic derivative of the ratio vanishes identically. Thus $0$ itself is a maximizer, proving \eqref{single}.

Finally, for any direction $\varphi$, the real projection
$\operatorname{Re}(e^{-i\varphi}a)\cos t+\operatorname{Re}(e^{-i\varphi}b)\sin t$
equals some nonnegative scale times $\cos(t+h)$ (if both coefficients vanish the inequality is trivial). Multiplying \eqref{single} by the $p$-th power of the scale and integrating over $\varphi$, using
\[
 \int_0^{2\pi}|\operatorname{Re}(e^{-i\varphi}z)|^p\,\dd\varphi
 =|z|^p\int_0^{2\pi}|\cos\varphi|^p\,\dd\varphi,
\]
the common factor cancels on both sides to yield $\mu(R)/\mu(q)\le[R(s_*)+R(s_*+\hp)]/Q(s_*)$. Taking the supremum over basic weights and noting that the pair family is contained in the triple family gives $B_3=B_2$. The projection takes place in the complex output plane; the original input remains real.
\end{proof}

\paragraph{Duality.}
Set $p'=p/(p-1)$. When $a,b\in\R$, the operator $aI+bH$ maps real functions to real functions. Viewed on the real Banach space $L^p(\R;\R)$, its dual is $aI-bH$ on $L^{p'}(\R;\R)$; applying the reflection $f(x)\mapsto f(-x)$ reverses the sign of $H$, giving
\[
 \|aI+bH\|_{L^p(\R;\R)\to L^p(\R;\R)}
 =\|aI+bH\|_{L^{p'}(\R;\R)\to L^{p'}(\R;\R)} .
\]
Thus the real-coefficient case for $p>2$ can also be read off from $p'<2$. When $a=0$, $bH$ is a scalar multiple of $H$, whose norm is given by Pichorides' constant, and $\cot(\pi/(2p^*))$ is symmetric between $p$ and $p'$; when $b/a\in\R$ with $a\ne0$ nonreal, factoring out $a$ reduces to $a,b\in\R$; when $b/a\notin\R$, the operator does not preserve reality and real-space duality does not apply. For complex inputs, one always has $\|aI+bH\|_{L^p(\R;\C)}=\|aI+bH\|_{L^{p'}(\R;\C)}$; see Section~\ref{complex}.

\subsection{\texorpdfstring{Criterion for $B_2=B_3$ when $1<p<2$}{Criterion for B₂=B₃ when 1<p<2}}
We have already proved $B=B_2$ for $p\ge2$. When $a=0$, a common complex factor may be pulled out and the real-coefficient theorem for the pure Hilbert transform yields equality; when $a\ne0$, divide by $a$ and set $w\coloneqq b/a$. Complex conjugation does not alter the output modulus on real inputs. The reflection $t\mapsto-t$ reverses the sign of sine and the order of every tuple of points, swapping the outer weights of any triple, so both quotients remain unchanged. We may therefore set
\[
 S=|\operatorname{Re}w|,\quad \rho=|w|,\qquad
 w=S+i\sqrt{\rho^2-S^2},\qquad 0\le S\le\rho .
\]
Here $S$ is the horizontal coordinate of the parameter plane; angular spans are written out explicitly below. Equality is already known along the real-coefficient edge $S=\rho$. Throughout the remainder of this section we take $1<p<2$ and $0\le S<\rho$, and set $\Delta\coloneqq \rho^2-S^2>0$.

\begin{lem}[At most four curvature zeros per period]\label{four}
Set $O(t)\coloneqq \cos t+w\sin t$ and $W=|O|^2=\cos^2t+S\sin(2t)+\rho^2\sin^2t$. For $B>0$, $h_B=\Lop f_B$ is integrable on every period, analytic away from vertical directions, and satisfies
\begin{equation}\label{curv}
 h_B=p(p-1)B|\cos t|^{p-2}
 -p W^{p/2-2}[(p-1)(1+\rho^2)W+(2-p)\Delta].
\end{equation}
Within one period there are at most four smooth zeros counted with multiplicity, and $h_B\to+\infty$ on both sides of vertical directions.
\end{lem}
\begin{proof}
Since $\Delta>0$, the output never vanishes, so $W$ has a positive lower bound. From $O''=-O$ we obtain
$W'=2\operatorname{Re}(O'\overline O)$ and $W''=2(|O'|^2-W)$. Moreover,
$W+|O'|^2=1+\rho^2$ and
$W|O'|^2-(W'/2)^2=(\operatorname{Im}(O'\overline O))^2=\Delta$.
Substituting these two identities into
\[
 (W^{p/2})''=\tfrac p2 W^{p/2-1}W''
 +\tfrac p2(\tfrac p2-1)W^{p/2-2}(W')^2
\]
and adding $p^2W^{p/2}$ yields the second term of \eqref{curv}. The first term comes from $\Lop q$. At vertical points $q'$ is continuous with no atomic jump, and $p-2>-1$ guarantees integrability.

On a period punctured at the vertical direction, $\eta=\tan t$ sweeps the real line once. Set
\begin{align*}
 U(\eta)&=1+2S\eta+\rho^2\eta^2,\\
 V(\eta)&=(p-1)(1+\rho^2)U(\eta)+(2-p)\Delta(1+\eta^2),\\
 K(\eta)&=U^{(p-4)/2}V .
\end{align*}
Since $W=\cos^2t\,U$, factoring out the positive quantity $p|\cos t|^{p-2}$ from \eqref{curv} leaves $(p-1)B-K$. Meanwhile,
$K'=U^{(p-6)/2}[UV'+(p-4)U'V/2]$. The bracket is a cubic polynomial whose leading coefficient $(p-2)\rho^2 V_2$ is strictly negative, where $V_2$ is the quadratic coefficient of $V$. If the zeros of $K-(p-1)B$ have total multiplicity $m$, differentiating lowers each multiple zero's order by one and introduces an additional zero between each pair of distinct zeros, giving at least $m-1$ zeros of $K'$; hence $m\le4$.
\end{proof}

\begin{thm}[Analytic description of the equality set over all parameters]\label{all}
Under $1<p<2$ and $0\le S<\rho$, choose any maximizing pair $\ell,\beta=\ell+\hp$, and set $D\coloneqq f_{B_2}-P_\ell$ and $\gamma=\pi-\hp$. Use the three paths listed in the table:
\[
\begin{array}{c|ccc}
 &\text{start }u&\text{direction }\varepsilon&\text{length }L\\\hline
 \text{main arc}&\ell&1&\hp\\
 \text{left comp. arc}&\ell&-1&\gamma\\
 \text{right comp. arc}&\beta&1&\gamma
\end{array}
\]
For each path, set
\[
 D_0(v)=D(u+\varepsilon v),\qquad
 M_0(v)=D_0'(v)\sin pv-pD_0(v)\cos pv .
\]
Collect the values $D_0(v)$ for all $0<v<L$ on all three paths where $M_0(v)=0$, together with the two terminal values on the complementary arcs, and denote the minimum of this finite set by $\Lambda_p(S,\rho)$. On the folded region $0\le S\le\rho$, the equality set is precisely
\[
 \{S=\rho\}\ \cup\
 \{0\le S<\rho:\ \Lambda_p(S,\rho)\ge0\}.
\]
If $\Lambda_p<0$, the inequality is strict. Picking a different tied maximizing pair may change the numerical value of the minimum, but not whether it passes.
\end{thm}
\begin{proof}
We first explain how to locate all points that must be checked. Find all real roots of the cubic from the preceding lemma, solve $K=(p-1)B_2$ on each resulting monotone segment, and test the subdivision points themselves. Place all these angles together with the vertical points onto the three paths. Since $D_0''+p^2D_0=h_{B_2}(u+\varepsilon v)$, we have
\[
 M_0(v)=\int_0^v h_{B_2}(u+\varepsilon s)\sin(ps)\,\dd s,\qquad
 \left(\frac{D_0}{\sin pv}\right)'=\frac{M_0}{\sin^2 pv}.
\]
The first equality follows by differentiation and the double zero at the start, remaining valid across vertical points by absolute continuity. On each open subsegment the curvature has a single strict sign and $\sin pv>0$, so $M_0$ is strictly monotone and has at most one root. Subdivision points where $M_0=0$ are kept separately, so even multiple curvature zeros are never missed.

Each ratio is therefore monotone between consecutive test points. The double zero at the start implies $D_0(v)=o(v)$, so the ratio has limit $0$ at the start. At the end of the main arc there is also a double zero, and $\sin pv\sim p(\hp-v)$ gives limit $0$ there too. At the ends of the complementary arcs sine is nonzero, so those values must be tested explicitly. Thus these signs control the entire window, and Theorem~\ref{window} finishes the proof. Finiteness here refers to univariate root testing after choosing a maximizing pair; we do not claim that an arbitrary real parameter can be decided in one pass at fixed floating-point precision.
\end{proof}

\paragraph{Constructing a negative-cost triple from a point where the inequality fails.}
If $D(s)<0$ at some point $s$ inside the main arc, take $\ell,s,\beta+\varepsilon$. Since the homogeneous arc is annihilated by the three weights, the cost acts directly on $D$. The middle weight is $\sin(p\varepsilon)$, the terminal residual satisfies $D(\beta+\varepsilon)=o(\varepsilon)$, and the initial residual is zero, so the cost divided by $\varepsilon$ tends to $pD(s)<0$. If failure occurs at a point $s$ on the right complementary arc, take $\ell+\varepsilon,\beta,s$; the initial residual is $o(\varepsilon)$, the middle residual vanishes, and the final weight is $\sin(p\varepsilon)$. Since $0<s-\beta\le\gamma<\hp$, sufficiently small $\varepsilon$ makes both spacings admissible with total span strictly exceeding $\hp$. For a failure point $s$ on the left complementary arc, take $s,\ell,\beta-\varepsilon$, whose first weight is $\sin(p\varepsilon)$. In all three cases Lemma~\ref{witness} yields a divergent sequence. This also shows that a failure test carries an explicit direction for improving the lower bound.

\subsection{Exact value in the strict region and the three-contact equations}
When $B_2<B_3$, the goal is to compute $B_3$. Finding a stationary point of the three-point quotient alone does not prove it is the global maximum. Below we combine the tangency equations with the contact curvature so that every step admits a converse proof.

\begin{thm}\label{unique}
For $0\le S<\rho$ and $1<p<2$, the strict inequality $B_3>B_2$ holds if and only if there exist $B>0$, real numbers $A,C$, and three angles $t_1<t_2<t_3$ satisfying
\begin{gather}
 0<t_2-t_1<\hp,\quad 0<t_3-t_2<\hp,\quad
 \hp<t_3-t_1<\pi,\label{goodangles}\\
 P(t)=A\cos pt+C\sin pt,\qquad
 f_B(t_j)=P(t_j),\quad f'_B(t_j)=P'(t_j)\quad(1\le j\le3),\label{touch}\\
 h_B(t_j)>0\quad\text{if }\cos t_j\ne0.\label{positive}
\end{gather}
The value $B$ given by any solution must equal $B_3$, and the three angles are unique up to a common shift by an integer multiple of $\pi$, with the coefficients of $P$ rewritten accordingly.
\end{thm}
\begin{proof}
\textbf{Ruling out degeneration.}
Set $B=B_3$. By Lemma~\ref{compact} and Proposition~\ref{period}, there exists an optimal basic weight $\mu$ of span at most $\pi$, with potential $V$. Let $g=\SCE_p f_B$. From $\Lop V=\mu$ and integration by parts,
\begin{equation}\label{zero}
 0=\mu(f_B)=\mu(f_B-g)+\int V\,\dd(\Lop g).
\end{equation}
Both terms are nonnegative. Contact must hold wherever the weight is positive, and $g$ must be a homogeneous arc on every open segment where $V>0$. By strictness, neither a critical pair nor a positive combination of critical pairs can be optimal. If the span were exactly $\pi$, after periodization the potential would vanish only at the merged endpoint. Then $\Lop g$ could be supported only there; however, at that point $g$ touches a $C^1$ obstacle, and the one-sided derivative squeeze from Theorem~\ref{window} forces zero jump. Thus $\Lop g=0$. For a nonzero homogeneous solution to be $\pi$-periodic would require $p$ to be an even integer, which is impossible here, while the zero solution cannot lie below $f_B(\pi/2)=-\rho^p$. Hence the actual span is strictly less than $\pi$, and the merged point cannot simply be treated as an equal-weight critical pair.

\par\smallskip\textbf{Positive curvature from contact.}
Since $V>0$ on $(t_1,t_3)$, we have $g=P$ there, and the three positive weights yield contact and derivative matching at all three points. If $h_B<0$ immediately on one side of a contact point, integrating $h_B\,\dd t-\Lop g$ against the sine kernel from the zero initial data at that contact point yields $D=f_B-g<0$ on that side, a contradiction. By Lemma~\ref{four} the zeros are isolated, so $h_B$ must be positive on both sides near each contact. On either of the two adjacent short arcs, with endpoints $u,v$, if the curvature were everywhere nonnegative we would have
\[
 0=f_B(v)-P(v)=p^{-1}\int_u^v h_B(t)\sin p(v-t)\,\dd t>0,
\]
a contradiction. Thus each short arc has at least two sign changes. Together they exhaust all four zeros, so a smooth contact point itself cannot be a zero. This proves \eqref{positive} and simultaneously shows that the curvature is positive on the complementary arc.

\par\smallskip\textbf{Global optimality from the equations.}
Assume now only \eqref{goodangles}--\eqref{positive}. At each leaf the curvature is positive on both sides (guaranteed by positive divergence for a vertical leaf). The integral argument above uses only the double zeros, so it still forces negative curvature on each of the two short arcs. By the four-zero cap, each short arc is strictly positive–negative–positive. On either segment $[u,v]$, set $D=f_B-P$ and consider
\[
 M_0(t)=D'(t)\sin p(t-u)-pD(t)\cos p(t-u).
\]
Then $M_0=0$ at both endpoints and $M_0'=h_B(t)\sin p(t-u)$, so $M_0$ rises from zero, falls to negative values in the middle, and rises back to zero. The quotient $D/\sin p(t-u)$ has limit zero at both endpoints, increases strictly, and then decreases strictly; hence it is strictly positive in the interior.

Use $P$ on $[t_1,t_3]$ and $f_B$ on $[t_3,t_1+\pi]$, and extend $\pi$-periodically. There is no derivative jump at either seam, and positive curvature on the complementary arc gives a minorant, so $B\ge B_3$. Conversely, the three-point basic weight annihilates $P$ and satisfies $P=f_B$ at all three leaves, so its quotient equals $B$, giving $B\le B_3$.

\par\smallskip\textbf{Uniqueness and strictness.}
Substitute the minorant just constructed into \eqref{zero} for any optimal basic weight, after periodizing its potential. On the open complementary arc the minorant curvature is strictly positive, so the continuous nonnegative potential vanishes identically there, along with its jumps. Inside the main arc the obstacle gap vanishes only at the three specified points, so the weight can be supported only at those three points. Cutting along the zero complementary arc and extending by zero, the resulting weight annihilates both $\cos pt$ and $\sin pt$. The adjacent $2\times2$ minors of the corresponding $2\times3$ matrix are $\sin p(t_{j+1}-t_j)>0$, so the kernel is one-dimensional. After normalization it can only be the present triple of positive weights, never a pair. Since $B_2$ is attained, $B_2<B_3$ follows. Integrating from zero initial data on the left after cutting, the weight uniquely determines the potential and its positive segment uniquely determines the endpoints, so the angle lift is also unique up to integer periods.
\end{proof}

\begin{cor}[Eliminating the height and the two harmonic coefficients]\label{solveangles}
For any $C^1$ function $k$, define
\[
 \mathcal T_k(t)\coloneqq \left(k(t)\cos pt-\frac{k'(t)}p\sin pt,\
 k(t)\sin pt+\frac{k'(t)}p\cos pt\right).
\]
Set $U_{ij}\coloneqq \mathcal T_q(t_j)-\mathcal T_q(t_i)$, $V_{ij}=\mathcal T_R(t_j)-\mathcal T_R(t_i)$, and $b_{ij}^*=(U_{ij}\cdot V_{ij})/|U_{ij}|^2$. It suffices to solve
\[
 \det(U_{12},V_{12})=\det(U_{23},V_{23})=0,\qquad b_{12}^*=b_{23}^* .
\]
Set $B=b_{12}^*$ and verify $B>0$, \eqref{goodangles}, and \eqref{positive}. In the strict region, the operator norm equals
\[
 |a|\left(\frac{\sum_{j=1}^3\omega_jW(t_j)^{p/2}}
 {\sum_{j=1}^3\omega_j|\cos t_j|^p}\right)^{1/p},\quad
 \omega=(\sin p(t_3-t_2),-\sin p(t_3-t_1),\sin p(t_2-t_1)).
\]
\end{cor}
\begin{proof}
$\mathcal T_k$ extracts the coefficients of the homogeneous arc from the two initial-value equations. Tangency at three points is equivalent to equality of these coefficient pairs, i.e., $BU_{ij}=V_{ij}$. One cannot divide by $|U_{ij}|^2$ without checking positivity. Differentiating yields
$\mathcal T_q'=(\Lop q)(-\sin pt,\cos pt)/p$, which remains integrable near vertical points. Projecting onto the unit direction of the arc midpoint gives the lower bound
$\cos(p(t_j-t_i)/2)\int_{t_i}^{t_j}(\Lop q)/p>0$, since adjacent distances are strictly less than $\hp$. Thus vanishing of the determinant expresses parallelism precisely, and the dot-product ratio yields the unique scalar multiple. Finally, setting the three-leaf cost to zero recovers the quotient. Non-convergence of a numerical solver cannot be used to assert equality.
\end{proof}

\begin{cor}[Complete boundary for purely imaginary ratios]\label{imagcut}
For $1<p<2$, $w=i\tau$, and $\tau>0$, the strict region is precisely $0<\tau<\tau_c(p)$.
\end{cor}
\begin{proof}
The range $\tau\ge\tau_c(p)$ is covered by Theorem~\ref{pure}. For $0<\tau<\tau_c(p)$, take $-u_*,0,u_*$ from that proof. We already showed $c<u_*<\pi/2$, so \eqref{goodangles} holds. Evenness and tangency give all three sets of equations, and $h$ is strictly positive at the outer leaves. It is also strictly positive at the inner leaf: if $\varphi(1)=0$, then by the sign of $\varphi'$, $\varphi$ would either turn positive immediately to the right of $1$ or stay negative thereafter, neither of which can produce the established positive–negative–positive curvature pattern. Thus $h(0)>0$, and Theorem~\ref{unique} yields strictness. Here the three-contact system rules out every competing pair; comparing symmetric pairs alone does not suffice for this conclusion.
\end{proof}

\subsection{A univariate equation in the strict region}
Although the contact system in the strict region involves only three angles, locating initial angles can still be difficult. Below we reformulate the existence of a minorant as whether a straight line can fit between two ordinary convex envelopes. Throughout this subsection we assume $1<p<2$ and $0\le S<\rho$.

\begin{lem}[Fixed window]\label{fixedwindow}
Set $J\coloneqq [-\pi+\hp/2,\pi-\hp/2]$. A periodic minorant exists if and only if there exists a homogeneous arc $P(t)=A\cos pt+C\sin pt$ satisfying $P\le f_B$ on $J$.
\end{lem}
\begin{proof}
Let $g$ be a finite periodic minorant. From the periodic integral $\int\Lop g=p^2\int g\ge0$ and $g(\pi/2)<0$, the maximum $M$ must be positive. Choose a maximizer $\xi\in[-\pi/2,\pi/2]$. The left derivative is nonnegative, the right derivative is nonpositive, and $p$-sine-convexity requires the left derivative not to exceed the right, so both vanish. For $0\le v\le\pi/2<\hp$, the initial-value formula yields
\[
 g(\xi+v)=M\cos pv+\frac1p\int_{(\xi,\xi+v]}\sin p(\xi+v-s)\,\dd(\Lop g)(s)
 \ge M\cos pv .
\]
The same argument applies on the other side of $\xi$. By periodicity,
\[
 g(t)\ge M\cos\bigl(p\,\operatorname{dist}_\pi(t,\xi)\bigr),
\]
where $\operatorname{dist}_\pi$ is the shortest angular distance modulo $\pi$. At $t=\pi/2$ we have $g(t)<0$, so $\pi/2-|\xi|>\hp/2$, or equivalently $|\xi|<\gamma/2$.

Set $P(t)\coloneqq M\cos p(t-\xi)$. If $t\in J$ and $v=|t-\xi|>\pi/2$, then $v<\pi/2+\gamma<\pi/2+\hp$. From
\[
 \cos p(\pi-v)-\cos pv=2\sin(p\pi/2)\sin p(v-\pi/2)>0
\]
it follows that $P$ remains below the periodized minorant. Conversely, if $P\le f_B$ on $J$, then $A\cos(p\pi/2)\pm C\sin(p\pi/2)<0$. Adding gives $A>0$, and then $|C/A|<-\cot(p\pi/2)=\tan(p\gamma/2)$. We may choose $p\xi=\arctan(C/A)$, so $|\xi|<\gamma/2$. The closed interval $[\xi-\pi/2,\xi+\pi/2]$ lies inside $J$. Taking $P$ on this segment and extending $\pi$-periodically, the junctions match in value and jump upward in slope by $2pM\sin(p\pi/2)>0$, so Corollary~\ref{dist} yields a minorant.
\end{proof}

\begin{prop}[Scalar root]\label{scalar}
Set $v\coloneqq \tan pt$ for $-\hp/2<t<\hp/2$. Define
\[
 U_B(v)=\frac{f_B(t)}{\cos pt},\qquad
 L_B(v)=\max_{\varepsilon=\pm1:\ t+\varepsilon\hp\in J}
 \frac{-f_B(t+\varepsilon\hp)}{\cos pt},
\]
with the maximum over the empty set equal to $-\infty$. For $B>B_2$, set
\[
 \mathcal K(B)\coloneqq \inf_{v\in\R}
 [\operatorname{co}(U_B)(v)+\operatorname{co}(-L_B)(v)] .
\]
This function is finite, continuous, and strictly increasing. If $B_3>B_2$, then $B_3$ is the unique root of $\mathcal K(B)=0$.
\end{prop}
\begin{proof}
On the middle segment $\cos pt>0$, so $P/\cos pt=A+Cv$. The two outer segments each have length $\gamma<\hp$; shifting them inward by $\hp$ and using $P(t\pm\hp)=-P(t)$ yields the lower constraint. The inequalities at the endpoints $\pm\hp/2$ follow by continuity in the original angular variable. Hence Lemma~\ref{fixedwindow} is equivalent to
$L_B\le A+Cv\le U_B$.

Here $\operatorname{co}$ allows the original obstacle to take $+\infty$ somewhere, representing the absence of an upper constraint there. Chords between finite points in the two tails still give a finite upper bound at every interior point. For a lower bound, set $f_\pm\coloneqq f_B(\pm\hp/2)$, so $f_++f_->0$, and pick $-f_-<C<f_+$. As $v\to+\infty$, $U_B(v)=vf_++O(1)$ and $L_B(v)=-vf_-+O(1)$; as $v\to-\infty$, they are $-vf_-+O(1)$ and $vf_++O(1)$, respectively. This holds because $\sqrt{1+v^2}=|v|+O(1/|v|)$, the angular distance to the endpoint is $O(1/|v|)$, and $f_B$ is $C^1$. Hence both $U_B-Cv$ and $-L_B+Cv$ are bounded below. The two convex envelopes therefore possess affine minorants of opposite slopes, so their sum is uniformly bounded below and $\mathcal K$ is finite.

Any line sandwiched between the original obstacles also lies between $-\operatorname{co}(-L_B)$ and $\operatorname{co}(U_B)$. Conversely, if these two envelopes are ordered pointwise, separating the strict hypograph of the lower concave function from the strict epigraph of the upper convex function produces a separating line that cannot be vertical, since both graphs project onto the entire real axis. Hence the desired line fits between them, so $\mathcal K(B)\ge0$ if and only if $B$ is feasible.

For $\eta>0$, on the middle segment we have $q(t)/\cos pt\ge\cos^p(\hp/2)$, so $U_{B+\eta}$ increases by at least $\eta\cos^p(\hp/2)$ while $-L_B$ is nondecreasing. This lower bound on the increment persists after taking envelopes and the infimum. Finally, an ordinary convex envelope at each point is the infimum of all finite-endpoint chord costs (including single points). Unconstrained points are simply ignored, and barycentric elimination for finite endpoints proceeds by Proposition~\ref{short}. Each cost is affine in $B$ (taking the minimum of two affine functions when both lower constraints are present). Thus $\mathcal K$ is an infimum of a family of affine functions, hence a finite concave function and continuous on open intervals. In the strict region the feasible threshold lies in the open interval, so it is a zero, and strict monotonicity ensures uniqueness.
\end{proof}

\subsection{Uniqueness and contact count on the equality set}
Fix $1<p<2$, $a=1$, $w=b=s+it$ with $t>0$, and set
\[
 W(x)=(\cos x+s\sin x)^2+t^2\sin^2 x,\qquad R=W^{p/2},\qquad q=|\cos x|^p .
\]
Angular measures are viewed modulo $\pi$. Call $\mu\ge0$ a normalized dual measure if $\int q\,\dd\mu=1$ and there exists a continuous periodic potential $V\ge0$ with $\Lop V=\mu$. The periodic potential is unique because no nonzero homogeneous solution is $\pi$-periodic. From the periodic Green's function
\[
 V(x)=\int \frac{\cos(p(\pi/2-\operatorname{dist}_\pi(x,y)))}{2p\sin(p\pi/2)}\,\dd\mu(y)
\]
we see that nonnegativity of the potential is closed under weak-$*$ limits. The kernel has slope jump $+1$ at $y$ and is smooth elsewhere, so the identity holds in the sense of distributions. Moreover, from
$\Lop q=p(p-1)|\cos x|^{p-2}\ge p(p-1)$ we obtain
\[
 1=\int V\Lop q\ge p(p-1)\int V=(p-1)\mu(\R/\pi\mathbb Z)/p .
\]
The integration by parts is justified by convolving the periodic function and passing to the limit. Hence the set of dual measures is compact. Every basic weight normalized by its $q$-cost is a dual measure; conversely, for any dual measure, taking a periodic minorant and using \eqref{zero} gives $\int R\,\dd\mu\le B_3$. The maximum over this compact set is therefore precisely $B_3$.

\begin{thm}[Uniqueness and contact count]\label{cert}
At $B=B_3$, the sine curve of Lemma~\ref{fixedwindow} is unique, and the optimal dual measure $\mu_*$ normalized by $\int q\,\dd\mu=1$ is also unique. Identify angles modulo $\pi$ and consider the periodic minorant obtained from the optimal sine curve as in Lemma~\ref{fixedwindow}. Its contact set consists of two or three points. Equality $B_2=B_3$ holds if and only if the optimal dual measure is supported on exactly two points.
\end{thm}
\begin{proof}
Extend the restriction of any feasible sine curve to $[\xi-\pi/2,\xi+\pi/2]$ periodically, as in Lemma~\ref{fixedwindow}. The resulting minorant is
\[
 g(x)=M\cos\bigl(p\,\operatorname{dist}_\pi(x,\xi)\bigr).
\]
Its curvature is $2pM\sin(p\pi/2)\delta_c$, where $c=\xi+\pi/2\bmod\pi$. The point $c$ cannot be a contact point with the $C^1$ obstacle. Indeed, at a contact point the left derivative of a minorant is at least the derivative of the obstacle and its right derivative is at most that derivative, contrary to the upward jump at $c$. Any optimal dual measure satisfies
\[
 0=\int(f_B-g)\,\dd\mu+2pM\sin(p\pi/2)V(c).
\]
Hence all mass lies on the contact set $E$ and $V(c)=0$. By continuity $E$ is bounded away from $c$, so $V$ is homogeneous near $c$ and therefore $V'(c)=0$. Cutting at $c$ to take $I=(\xi-\pi/2,\xi+\pi/2)$ and integrating by parts at both ends yields $\int_I e^{ipx}\,\dd\mu=0$. In particular, we may pick a maximizing basic dual measure whose positive support $S_0\subset E$ has two or three points. Zero moment together with $|I|<2\hp$ implies that adjacent angular spacings are at most $\hp$ and the total span is at least $\hp$; otherwise all vectors would lie in a single open semicircle or leave a phase gap larger than $\pi$, making a positive combination equal to zero impossible.

If $D=f_B-P$ has double zeros at both endpoints of an arc $[u,v]$ of length at most $\hp$, then $h_B=\Lop D$ is orthogonal to $\cos px$ and $\sin px$ on that arc. If $h_B$ did not change sign, test against $\sin p(x-u)$; if it changed sign only once at $z$, test against $\sin p(x-z)$ with the appropriate sign. Either integral would be strictly positive. Hence there are at least two sign changes. Here $D'$ is absolutely continuous and the curvature diverges positively at vertical points while remaining integrable; identically zero subsegments are ruled out by Lemma~\ref{four}.

If $E$ had four points, we could choose four points containing $S_0$. Inserting an interior point only shortens spacings, and the outer remainder is less than $\pi-\hp<\hp$. Then the three gaps would each force two sign changes, contradicting Lemma~\ref{four}. If $E$ has two points, they must form an equal-weight diameter. If it has three points, the matrix with columns $(\cos px,\sin px)^T$ has rank $2$, since on an interval of length less than $2\hp$ no three points share a common diameter; thus the null space is one-dimensional and normalization makes it unique. Since basic dual measures belong to this compact set, when three positive weights occur no pair can be optimal; when only two positive weights occur, zero moment implies the pair is optimal.

Finally, if two feasible sine curves existed, their average would also be feasible. Applying the conclusion just proved to the average sine curve, pick a point of positive mass in its folded segment. That point lies in the interior of the fixed window, and both original sine curves lie below it and touch the same obstacle there with equal value and first derivative; hence the two homogeneous solutions coincide.
\end{proof}

\begin{cor}\label{tie}
If the two-point quotient has two globally maximizing diameters giving distinct periodic measures, then $B_3>B_2$. At every nonreal equality point the optimal diameter is unique, even after a third zero-weight contact has appeared.
\end{cor}
\begin{proof}
If equality held, the normalizations of both diameters would be optimal dual measures, contradicting Theorem~\ref{cert}.
\end{proof}

\subsection{Analytic sufficient conditions outside the circle and near the real axis}

Continue to assume $1<p<2$ and $a\ne0$, and set $z=\rho^2$. Write
\[
 d=\hp,\quad \gamma=\pi-d,\quad \kappa=-\cos d,\quad
 \sigma=\sin d,\quad K=\tan(d/2),\quad \tau=\tau_c(p).
\]

\begin{prop}[Purely analytic exterior region and sector]\label{sectorouter}
Let $1<p<2$, $b/a=\rho e^{i\phi}\ne0$, and $Z=\cos^2\phi$. If
\begin{align*}
 \mathcal G_p(z,Z)={}&3(p-1)z^2+
 [p^2-4p+6+(-p^2+10p-12)Z]z\\
 &+(2p-3)Z^2+3Z-(3-p)\ge0 ,
\end{align*}
then $B_2=B_3$. In particular, either of the following two conditions suffices:
\[
 3|b|^2\ge(3-p)|a|^2,\qquad
 Z\ge\frac{2(3-p)}{3+\sqrt{9+4(3-p)(2p-3)}}.
\]
At $p=3/2$, the latter condition covers all directions within angle $\pi/4$ of the real axis.
\end{prop}
\begin{proof}
Real ratios and $a=0$ follow from the real-coefficient theorem. Otherwise factor out $b$ and reflect to write $a/b=U+iV$ with $U\ge0$, $X=U^2$, $Y=V^2>0$. Set $c=3-p$, $g=p-1$, and $y=\tan x+U$. Applying \eqref{curv} to $Bq-|\sin x+(U+iV)\cos x|^p$ and factoring out $pg|\cos x|^{p-2}$ leaves $B-\mathcal C$, where
\[
 \mathcal C=(y^2+Y)^{p/2-2}
 \{g(1+X+Y)(y^2+Y)+(2-p)Y[1+(y-U)^2]\}/g .
\]
Differentiating gives $\mathcal C'=-(2-p)(y^2+Y)^{p/2-3}C(y)/g$. Set
\[
 A=g(1+X)+Y,\quad L=3(1+X)-cY,\quad \Gamma=AL-c^2YX .
\]
Then $C=Ay^3-2cYUy^2+YLy+2Y^2U$. If $\Gamma\ge0$, then $L\ge0$, $C'>0$ on the negative half-axis, and on the nonnegative half-axis
\[
 C=y[A(y-cYU/A)^2+Y\Gamma/A]+2Y^2U .
\]
Hence $C$ crosses from negative to positive only once (for $U=0$, inspect $y(Ay^2+YL)$ directly). A horizontal line can intersect the curvature curve at most twice, making the four sign changes required by Theorem~\ref{unique} impossible. Substituting $X=Z/z$ and $Y=(1-Z)/z$ gives $z^2\Gamma=\mathcal G_p$. If $X+Y\le3/c$, then
\[
 \Gamma=A[3-c(X+Y)]+X[(3+c)g(1+X)+(3+c-c^2)Y]\ge0 .
\]
Finally, the linear coefficient of $\mathcal G_p$ takes the values $(p-2)^2+2$ and $6(p-1)$ at the endpoints of $0\le Z\le1$. The constant term increases strictly on this interval, and solving for its nonnegativity yields the sector condition.
\end{proof}

\subsection{An algebraic example inside the strict region}\label{algebraic}
Take $p=4/3$, $a=1$, and $b=3i/5$. Below we first compute the two-point quotient, then add a third point starting from the optimal pair, and finally express $B_3$ as a real algebraic root.

\paragraph{Two-point quotient.}
First take $a=1$, $b=it$ with $t>0$, and let $p\ne2$, $d=\pi/p$, $k=\cot d$, $s=\csc d$, $T=\tan(d/2)$, $L=\max(T,T^{-1})$. For a real input $x$, conjugating the second output component of $(I+it\mathfrak h_d)x$ gives $C_tx$, where
\[
\fitdisplay{C_t=\begin{pmatrix}c_0&c_1\\c_1&c_0\end{pmatrix},
 \qquad c_0=1+itk,\quad c_1=-its.}
\]
Conjugation preserves the moduli of both output components, so $B_2^{1/p}$ equals the norm of $C_t$ on \textbf{real inputs}. Its two Fourier eigenvalues are
\[
\fitdisplay{\lambda_+=1-itT,\qquad \lambda_-=1+it/T .}
\]
Denote the one of larger modulus by $\lambda$ and the other by $\mu$; for $p\ne2$ their moduli are strictly distinct. The modulation $\operatorname{diag}(1,-1)$ swaps Fourier directions, reducing the full complex-input problem to the normalized two-point multiplier (multiplying the two Fourier directions by $1$ and $\omega$, respectively), where $\omega=\mu/\lambda$. Both Fourier inputs $(1,1)$ and $(1,-1)$ belong to the real domain here. Thus whenever the full complex norm is attained on the larger Fourier direction, we have $B_2=|\lambda|^p$.

Lemma~1.1 of Wu \cite{Wu} gives the Fourier modulation reduction above. We now invoke directly the complex two-point contraction criterion of its Theorem~1.2 for the exponent pair $(p,p)$ (this diagonal case also appears in Ivanisvili--Nazarov \cite{IN}). Since $|\omega|\le1$, the full complex norm of the normalized multiplier equals $1$ if and only if
\[
 |p-2|\,|1-\omega^2|\le p(1-|\omega|^2).
\]
Hence when this criterion holds, the full complex norm of $C_t$ is $|\lambda|$; since the Fourier vector achieving it is real, the real-input norm is also $|\lambda|$. Here we use the upper bound from the complex norm and the lower bound from the real vector, without treating the complex contraction criterion as necessary for real inputs. Multiplying by $|\lambda|^2$, the two sides use
\[
\fitdisplay{|\lambda_+^2-\lambda_-^2|
  =t(T+T^{-1})\sqrt{4+t^2(T-T^{-1})^2},
 \qquad
 \big|\,|\lambda_+|^2-|\lambda_-|^2\,\big|
  =t^2(T+T^{-1})|T-T^{-1}|.}
\]
Canceling positive factors, squaring, and using $T-T^{-1}=-2\cot d$ yields the explicit bound
\begin{equation}
\fitdisplay{t_{\rm W}(p)=\frac{|p-2|}{2|\cot(\pi/p)|\sqrt{p-1}},
 \qquad
 t\ge t_{\rm W}(p)\quad\Longrightarrow\quad
 B_2(p,1,it)=(1+L^2t^2)^{p/2}.}\label{eq:M41}
\end{equation}

Take $t=3/5$ and $p=4/3$. Then $d=3\pi/4$, $k=-1$, and $t_{\rm W}=1/\sqrt3<3/5$. Equation~\eqref{eq:M41} immediately gives the global two-point value
\[
\fitdisplay{B_2=\left[1+\frac9{25}(1+\sqrt2)^2\right]^{2/3}.}
\]
For instance, taking the three leaves $(-2\pi/5,0,2\pi/5)$ directly yields $2.1258867241\ldots$; below we give a rigorous comparison that does not rely on this decimal. Set $t=3/5$ and $\psi=\sigma/p$, and take $(-\psi,0,\psi)$. For $\sigma>\pi/2$ sufficiently close to $\pi/2$, both gaps are shorter than $d$ and the total span lies between $d$ and $\pi$. Dividing the three weights in \eqref{triple} by $\sin\sigma$ gives $(1,-2\cos\sigma,1)$. Write $r_t(y)=(\cos^2 y+t^2\sin^2 y)^{p/2}$. The three-leaf quotient is
\[
\fitdisplay{R(\sigma)=\frac{r_t(\sigma/p)-\cos\sigma}{q(\sigma/p)-\cos\sigma},
 \qquad R(\pi/2)=B_2 .}
\]
To check the right derivative, set $K=\tan(d/2)$, $c=\cos(d/2)$, $u=t^2$, $m=p/2$, and $A=1+K^2u$. At $\sigma=\pi/2$ we have $q=c^p$, $r_t=c^pA^m$, $dq/d\sigma=-c^pK$, and $dr_t/d\sigma=c^pK(u-1)A^{m-1}$. Substituting into the quotient derivative and using $1+K^2=c^{-2}$ yields
\begin{equation}
\fitdisplay{R'(\pi/2)=\frac{A^{m-1}}{c^p}
   \left[A^{1-m}-1-u\big(K^2-Kc^{p-2}\big)\right].}\label{eq:M47}
\end{equation}
Here $K=1+\sqrt2$ and $c^{p-2}=(4+2\sqrt2)^{1/3}$. Rational arithmetic alone confirms that the bracket is strictly positive. Squaring gives $1.4142<\sqrt2<1.4143$, and cubing gives $1.8971^3<4+2(1.4142)$, so
\[
\fitdisplay{\begin{aligned}
 1.457^3&<1+\tfrac9{25}\big(3+2(1.4142)\big)<A,\\
 1+\tfrac9{25}\big(K^2-Kc^{p-2}\big)
   &<1+\tfrac9{25}\big[3+2(1.4143)-(1+1.4142)(1.8971)\big]<1.450 .
 \end{aligned}}
\]
Since $1-m=1/3$, the right derivative is strictly positive. For all sufficiently small $\epsilon>0$ we have $B_3\ge R(\pi/2+\epsilon)>B_2$. This example simultaneously verifies that the Fourier direction already gives the true two-point norm while growing a third leaf from that diameter still strictly improves it, using only the two-point theorem, the three-leaf weights, and one differentiation. The value of $B_3$ at this point is then uniquely determined by Theorem~\ref{unique} and Corollary~\ref{solveangles}, or by the purely imaginary symmetric univariate formula.

\textbf{Computing the algebraic value of $B_3$ on the same example.} Choose the hyperbolic parameter $h>0$ so that $\cos(\psi/3)=\operatorname{sech}h$ and $\sin(\psi/3)=\tanh h$, and set $z=\sinh^2h$. On $\pi/2<\sigma<p\pi/2$ we have $3-2\sqrt2<z<1/3$. Expanding real and imaginary parts of $(1+i\sinh h)^3$ and $(1+i\sinh h)^4$ gives
\[
\fitdisplay{\cos\psi=\frac{1-3z}{(1+z)^{3/2}},\qquad
 \sin\psi=\frac{\sqrt z(3-z)}{(1+z)^{3/2}},\qquad
 \cos\sigma=\frac{1-6z+z^2}{(1+z)^2}.}
\]
Here $z$ serves only as the leaf-angle parameter for this example. Set $u=9/25$ and define the following univariate functions, with all cube roots positive:
\[
\fitdisplay{\begin{gathered}
 U=1-3z,\quad A=U^2+uz(3-z)^2,\quad C=1-6z+z^2,\\
 N=A^{2/3}-C,\quad D=U^{4/3}-C,\quad
 \Xi(z)=\left(\frac{2A'}{3A^{1/3}}-C'\right)D
                 -N\left(-4U^{1/3}-C'\right).
 \end{gathered}}
\]
The three-leaf quotient is $R=N/D$, with $R_z=\Xi/D^2$. The exact answer for this example is
\begin{equation}
\fitdisplay{{\quad B_3=\frac{N(z_*)}{D(z_*)},\qquad
  z_* \text{ is the unique root of }\Xi(z)=0\text{ in }(1899/10000,1901/10000).\quad}}\label{eq:M48}
\end{equation}

To confirm that \eqref{eq:M48} gives the global norm, first set $B=N/D$ for any root in this interval. Symmetry gives $f_B'(0)=0$, so $P(y)=(B-1)\cos(py)$ is tangent to $f_B$ at $0$. The definition $B=N/D$ gives $f_B(\psi)=P(\psi)$. Viewing this equality as an identity in $z$ and differentiating yields
\[
\fitdisplay{B'(z)[q(\psi)-\cos(p\psi)]
 +\psi'(z)[f_{B(z)}'(\psi)+p(B(z)-1)\sin(p\psi)]=0 .}
\]
Since $\psi'(z)>0$ and $B'(z)=0$ where $\Xi=0$, the point $\psi$ is also a double contact. Evenness gives double contact at $-\psi$. The curvatures follow directly from \eqref{curv}:
\[
\fitdisplay{\begin{aligned}
 h_B(0)&=\tfrac49(B-1-3u),\\
 h_B(\psi)&=\tfrac49\left[
 \frac{B(1+z)}{U^{2/3}}
 -\frac{(1+u)(1+z)}{A^{1/3}}
 -\frac{2u(1+z)^4}{A^{4/3}}\right].
 \end{aligned}}
\]
The table below gives rigorous rational enclosures. The first two rows use $A'=-6U+u(3-z)(3-3z)$ and $C'=-6+2z$. The last row bounds $h_B(0)$ and $h_B(\psi)$ over the entire closed interval, with $B=N/D$.

\begin{center}\small
\begin{tabular}{@{}cc@{}}\toprule
Rational interval substituted & Rigorous enclosure \\\midrule
$z=1899/10000$ & $9.10\times10^{-5}<\Xi<9.11\times10^{-5}$ \\
$z=1901/10000$ & $-9.96\times10^{-5}<\Xi<-9.95\times10^{-5}$ \\
$1899/10000\le z\le1901/10000$ & $0.017<h_B(0)<0.024,\quad 0.178<h_B(\psi)<0.198$ \\
\bottomrule\end{tabular}\end{center}

These bounds can be rechecked using integer arithmetic alone. For a nonnegative rational $b/c$, find the integer $k$ satisfying $k^3c\le 10^{84}b<(k+1)^3c$ and substitute $[k,k+1]/10^{28}$ for its cube root; for a rational interval, apply this to the left and right endpoints separately. Substitute the remaining quantities sequentially from $U,A,C$, taking minimum and maximum of the four endpoint products for multiplication and dividing only by positive denominators. The intermediate value theorem then yields a root. Any root gives three positive-curvature double contacts on an admissible triple, so global sufficiency and uniqueness in Theorem~\ref{unique} establish \eqref{eq:M48}. Here we check rational arithmetic at a single fixed parameter; the general three-contact theorem for the strict region is proved independently in Theorem~\ref{unique}.

Taking further $z_-=0.18999572116844$ and $z_+=0.18999572116846$, the same procedure gives $\Xi(z_-)\in(6.53,6.54)\times10^{-15}$ and $\Xi(z_+)\in(-1.253,-1.252)\times10^{-14}$. On the entire subinterval we have $D>0.4$ and $|\Xi|<10^{-12}$, so $|R(z_*)-R(z_-)|<1.25\times10^{-25}$. Evaluating $N/D$ at the left endpoint yields
\[
\fitdisplay{2.1260682810747314409164298<B_3<2.1260682810747314409164301 .}
\]
The corresponding value is $B_2=2.1252472118038\ldots$. Starting from the raw three-leaf weights, one can check the direction of strictness, the optimal leaf angle, and the actual gap on the very same example.

\subsection{The minimal radius where equality holds at all phases}\label{overview}
The pointwise criterion answers whether $B_2=B_3$ for a given $w=b/a$. Here we ask a different question: how large must the radius be to ensure that equality holds simultaneously at \emph{all phases} on that circle and outside it? Strict inequality on the purely imaginary axis provides a necessary radius, but does not directly imply that all other phases attain equality outside it.

\begin{thm}[Optimal uniform radius, computer-assisted proof]\label{mapmain}
Let $a\ne0$, $1<p<2$, $w=b/a$, and $K=\tan(\hp/2)$. Let $\tau_c(p)>0$ be determined by the unique positive root $z=\tau_c(p)^2$ of
\begin{equation}\label{maincritical}
 (1+K^2 z)^{1-p/2}
 =1+z\bigl[K^2-K(1+K^2)^{1-p/2}\bigr].
\end{equation}
Then $B_2=B_3$ whenever $|w|\ge\tau_c(p)$, and
\[
 \min\{\rho_0\ge0:\ B_2(p,1,w)=B_3(p,1,w)
                  \text{ for every }|w|\ge\rho_0\}=\tau_c(p).
\]
When $p\ge2$, the corresponding uniform radius is zero.
\end{thm}

\paragraph{Division of the proof.}
Equation~\eqref{maincritical} follows by changing variables in the critical equation of Theorem~\ref{pure}, where existence and uniqueness of the positive root were already proved. For any $0\le\rho_0<\tau_c(p)$, pick $\rho\in(\rho_0,\tau_c(p))$; Corollary~\ref{imagcut} gives strict inequality at $w=i\rho$, establishing the necessary lower bound. Proposition~\ref{sectorouter} already gives the upper bound for $\rho^2\ge(3-p)/3$. The remaining task is therefore to continue the admissible two-point minorant along each intermediate circle from the purely imaginary point to the real axis.

Below we continuously follow \emph{stationary} pairs along a fixed radius, without assuming in advance that they remain globally maximizing. As soon as the corresponding tangent sine passes the window test of Theorem~\ref{window}, that pair automatically attains the maximum quotient. Continuation can fail only at the first appearance of an extra contact inside the window. The main text first restricts such a contact to a short angular interval; Appendix~\ref{rcomp} provides the endpoint and reflection comparisons used in the reduction, and Appendices~\ref{lowbox} and~\ref{highbox} rule out the remaining cases on the two exponent intervals. The argument does not need to describe the connected components of the strict set inside the critical circle.

To facilitate comparison with the verification programs, we adopt the local notation
\[
 d=\hp,\quad \gamma=\pi-d,\quad \kappa=-\cos d,\quad
 \sigma=\sin d,\quad K=\tan(d/2),\quad \tau=\tau_c(p),\quad z=\rho^2 .
\]
Throughout this subsection and Appendices~B--D, the variables $x,y,z,r$ and the like are local to their respective calculations rather than the complex-plane coordinates of the introduction.

\subsubsection{Curvature comparison at fixed modulus}\label{radius:curvature}
It suffices to consider $w=S+i\sqrt{\rho^2-S^2}$ with $0\le S\le\rho$. Write
$W=\cos^2 t+2S\sin t\cos t+\rho^2\sin^2t$ and $\Delta=\rho^2-S^2$.
Starting from the output term of \eqref{curv}, fixing $\rho$, and using $W_S=2\sin t\cos t$ and $\Delta_S=-2S$, we obtain
\begin{align*}
 -\partial_S\Lop R
 &=p(2-p)W^{p/2-3}\bigl[(p-1)(1+\rho^2)W\sin t\cos t\\
 &\hspace{36mm}+2SW+(4-p)\Delta\sin t\cos t\bigr].
\end{align*}
When $0<t<\pi/2$ and $0\le S<\rho$, the right-hand side is strictly positive; at $t=0$ it is nonnegative. Hence on the right half-arc, whenever the stationary quotient also satisfies $\beta_S>0$, we have $h_S=\beta_S\Lop q-\partial_S\Lop R>0$. This will be used when discussing the first contact in the window.

\subsubsection{Hyperbolic coordinates and fixed-radius coupling curves}\label{coupling}
Here we borrow the method of Wu \cite{Wu}, Sections~3.2--3.9: reparameterize the stationary equations in hyperbolic coordinates and check signs at a hypothetical first meeting. The meetings to be ruled out are different: that paper excludes intersections between the ridge and the coupling curve in the two-point norm problem; here we exclude a third contact between the tangent sine and the obstacle along a fixed-$|w|$ family of stationary pairs. We re-derive all required stationary equations and covering properties below, without invoking that paper's conclusions on ridges or counts of stationary points.

Set $\alpha=(2-p)/p$, so $\kappa=\sin(\pi\alpha/2)>\alpha$. Define
\[
 F(v)=\sinh(\alpha v)/\cosh v,\quad
 g(v)=\kappa\tanh v-F(v),\quad j(v)=\kappa\tanh v+F(v).
\]
The two-point matrix is $\mathfrak h=\sigma^{-1}\left(\begin{smallmatrix}-\kappa&-1\\1&\kappa\end{smallmatrix}\right)$. Take $v=(e^{-\xi},e^\xi)^T$, and let the two output moduli be $\sqrt L e^{-\eta},\sqrt L e^\eta$ with cosine of phase difference $r$. Set $x=p\xi$ and $y=p\eta$. Since
\[
 v_\xi=\frac{\sinh(2\xi)v+\sigma\mathfrak h v}{\cosh(2\xi)+\kappa},
\]
and $I+w\mathfrak h$ commutes with $\mathfrak h$, the output satisfies the same differential relation. Differentiating the two-point quotient $L^{p/2}\cosh y/\cosh x$ at fixed $w$, using $(|Y|^p)'=p|Y|^{p-2}\Re(Y'\overline Y)$, and canceling scale factors, the stationarity condition becomes
\[
 r\sinh((p-2)\eta)\cosh(p\xi)=
 \sinh((p-2)\xi)\cosh(p\eta)+\kappa\sinh(p(\xi-\eta)).
\]
On $0<y<x$ this reads
\[
 r=\frac{\kappa\tanh y-g(x)}{F(y)},\qquad
 \lambda=\frac{1-r}{1+r}=\frac{g(x)-g(y)}{j(y)-g(x)} .
\]
Set $A_\alpha(v)=\alpha\cosh(\alpha v)\cosh v-\sinh(\alpha v)\sinh v$. Then
$A_\alpha'=-(1-\alpha^2)\sinh(\alpha v)\cosh v<0$, $g'=(\kappa-A_\alpha)/\cosh^2 v>0$, and $g(+\infty)=\kappa$. Hence $-1<r<1$ is equivalent to $g(x)<j(y)$.

Set $\delta=(x-y)/p$, $\Sigma=(x+y)/p$,
$A=\cosh\Sigma+\kappa\cosh\delta$, $B=\sinh\Sigma-\kappa\sinh\delta>0$, and $\mathcal D=A^2+\lambda B^2$. Dividing the two outputs, prescribing the tangent of half their phase difference as $\sqrt\lambda$, and solving the Möbius equation for $w$ gives
\begin{align*}
 w&=\sigma\frac{-\sinh\delta+i\sqrt\lambda\cosh\delta}{A+i\sqrt\lambda B},
 &L&=\frac{(\cosh(2\xi)+\kappa)^2(1+\lambda)}{\mathcal D},\\
 S&=\sigma\frac{-A\sinh\delta+\lambda B\cosh\delta}{\mathcal D},
 &Z=|w|^2&=\sigma^2\frac{\sinh^2\delta+\lambda\cosh^2\delta}{\mathcal D}.
\end{align*}
These formulas can also be obtained by converting the real Gram matrix $L\left(\begin{smallmatrix}e^{-2\eta}&r\\r&e^{2\eta}\end{smallmatrix}\right)$ of the two outputs to the real basis $(v,\mathfrak h v)$. Set $D_\xi=A\cosh\delta+B\sinh\delta=\cosh(2\xi)+\kappa$ and
$E_\eta=A\cosh\delta-B\sinh\delta=\cosh(2\eta)+\kappa\cosh(2\delta)$. Both are positive, and $Z-S^2=\sigma^2\lambda D_\xi^2/\mathcal D^2$.

Fix $x$. For a constant $q_*=g(x)$, $\partial_y[(\kappa\tanh y-q_*)/F(y)]$ is affine in $q_*$. Differentiating first and substituting $q_*=g(y)$ and $\kappa$ gives respectively
\[
 \frac{g'(y)}{F(y)},\qquad
 \frac{\kappa e^{-y}[\sinh(\alpha y)+\alpha\cosh(\alpha y)]}{\sinh^2(\alpha y)} .
\]
Both are positive, so $r_y>0$ and $\lambda_y<0$. Setting $N=\sinh^2\delta+\lambda\cosh^2\delta$ and using $A_y=B/p$, $B_y=A/p$ yields
\[
 -Z_y=\frac{\sigma^2}{\mathcal D^2}
 \left\{\frac{2(1+\lambda)}p
 [\sinh\delta\cosh\delta\,\mathcal D+ABN]-\lambda_yD_\xi E_\eta\right\}>0 .
\]
As $y$ increases from $0$ to $x$, $r$ increases from $-\infty$ to $1$. Denote the unique point where it crosses $-1$ by $y_0(x)$. On $(y_0,x)$, $Z$ decreases strictly from
\[
 Z_{\max}(x)=\sigma^2\frac{\cosh^2((x-y_0)/p)}
 {[\sinh((x+y_0)/p)-\kappa\sinh((x-y_0)/p)]^2}
\]
to zero. As $x\downarrow0$, $Z_{\max}\to\infty$. Since $j(y_0)=g(x)\uparrow\kappa$ and $j(y)-\kappa$ has the same sign as $e^y\sinh(\alpha y)-\kappa$, as $x\to\infty$ we have $y_0\to y_\alpha$, the unique positive root of the latter expression. Hence
\begin{equation}\label{infty}
 \lim_{x\to\infty} Z_{\max}(x)=\rho_\infty^2,\quad
 \rho_\infty=\frac{\sigma}{Q_p-\kappa},\qquad
 Q_p=e^{2y_\alpha/p},\quad Q_p-Q_p^{p-1}=2\kappa .
\end{equation}
Appendix~\ref{rcomp} proves $\rho_\infty<\sigma/2<\tau$. Thus for $\rho>\tau$, up to the first finite endpoint where $Z_{\max}(x)=\rho^2$, the equation $Z(x,y)=\rho^2$ has a unique analytic root $y=y_\rho(x)$. At $x=0$, putting $y=hx$ and canceling common factors, the limit satisfies
\[
 r_0=\frac{1-\rho^2K^2}{1+\rho^2K^2},\qquad
 h_0=\frac{\kappa-\alpha}{\kappa-\alpha r_0}\in(0,1).
\]
There $r_0$ increases strictly with $h$ with nonzero derivative, and $Z$ decreases strictly with $h$ with nonzero derivative, so the starting endpoint is analytic. The two endpoint limits of the reconstruction formula are $i\rho$ and the positive real number $\rho$. The curve lies inside the open upper semicircle, so the intermediate value theorem guarantees coverage of the desired quadrant.

\subsubsection{The first additional contact lies on the positive part of the main arc}\label{first}
Write the two endpoints as $a_0$ and $c=a_0+d$ with $a_0\in(-\pi/2,-d/2)$, let $\beta$ be the quotient at this stationary point, and set $D=\beta q-R-P$, where $P$ is the tangent sine at $a_0$. Stationarity makes $c$ a double zero as well. The test interval for the residual is $[c-\pi,a_0+\pi]$. Take $\tau^2<z<(3-p)/3$. The purely imaginary starting point is supported by Theorem~\ref{pure}. Strictness away from the endpoints can also be verified directly there: if another double zero existed, the four-zero count would force it to be the sole one aside from the mandatory endpoints, and by symmetry it could only be $0$, where vanishing is precisely \eqref{maincritical}; strictness on the outer arcs follows from positive curvature on the complementary arc below.

While the minorant holds, set $h=\Lop(\beta q-R)$. At any smooth contact the leading nonzero term of $D$ has positive even order, so $h$ is positive on a punctured neighborhood. The two double zeros on the main arc require at least two sign changes in between. If one endpoint were flat, it would require at least a double curvature zero there too; hence both endpoints cannot be flat simultaneously, a unique flat endpoint has order exactly four, and no third contact can exist. Therefore
\[
 H=h(a_0)+h(c)>0,\qquad \mathcal R_{a_0a_0}=-H/[q(a_0)+q(c)]<0 .
\]
At the purely imaginary starting point the two endpoints are symmetric, and the curvature is strictly positive at both. Dividing $D(a_0+v)$ by $\sin^2(pv)$ and filling in $h/(2p^2)$ continuously at $v=0,d$, the denominator never vanishes elsewhere because $\gamma<d$. This is a continuous test on the same compact interval $[-\gamma,\pi]$. If support is about to fail, there is a first position where the minimum hits zero, while the entire window remains nonnegative.

Along the coupling curve,
\[
 \tan a_0=\frac{-\kappa-e^{2x/p}}{\sigma},\qquad
 a_{0,x}=-\frac{\sigma}{p(\cosh(2x/p)+\kappa)}<0.
\]
From $\mathcal R_{a_0a_0}a_{0,x}+\mathcal R_{a_0 S}S_x=0$ we obtain $S_x\ne0$. At the starting point the mixed derivative is
\[
 p(1+zK^2)^{p/2-2}
 \frac{-2[(\kappa-\alpha)+zK^2(\kappa+\alpha)]}{(1+\alpha)(1-\kappa)}<0 ,
\]
so up to the first contact we have $S_x>0$ and $a_{0,S}=c_S<0$. At fixed $z$, stationarity lets us freeze the angles when differentiating the value. Writing the two endpoint inputs and outputs as common factors times $e^{\mp x/p}$ and $e^{\mp y/p}$, respectively, gives
\[
 \beta_S=\frac{pL^{(p-2)/2}}{\sigma\cosh x}
 [\kappa\sinh(x+\alpha(x-y))-\sinh(\alpha y)]>0 .
\]
The bracket splits term by term as
\begin{align*}
 &\kappa[\sinh(x+\alpha(x-y))-\sinh x]+(\kappa-\alpha)\sinh x\\
 &\qquad +[\alpha\sinh x-\sinh(\alpha x)]+[\sinh(\alpha x)-\sinh(\alpha y)].
\end{align*}
The four terms are positive by $x>y$, $\kappa>\alpha$, strict convexity, and monotonicity, respectively, so $\beta_S>0$ in the interior of the coupling curve. By Section~\ref{radius:curvature}, on $0\le\theta<\pi/2$ we have $\partial_S\Lop R\le0$ (with equality only at $\theta=S=0$). Since $\Lop q=p(p-1)|\cos\theta|^{p-2}>0$, along the interior of the coupling curve every such fixed angle satisfies $h_S=\beta_S\Lop q-\partial_S\Lop R>0$. Integrating from the purely imaginary endpoint needs only strict positivity on the open interval.

To control the negative half-axis, set $u=\tan\theta$, $Q=1+2Su+zu^2$, and $\Delta=z-S^2$, so that
\[
 h=p|\cos\theta|^{p-2}[(p-1)\beta-G(u)],\qquad
 G=(p-1)(1+z)Q^{p/2-1}+(2-p)\Delta(1+u^2)Q^{p/2-2}.
\]
We have $G(-u)>G(u)$ for $u>0$, and $G$ is strictly decreasing on $[-S/z,0]$. Writing $u=-S/z-v$ with $v>0$, the $v$-derivative of $G$ divided by $(2-p)Q^{p/2-3}$ equals $N=A_0+A_1v-A_2v^2-A_3v^3$, where
\[
\begin{aligned}
 A_0&=\frac{2S\Delta^2}{z^2},
 &A_1&=\frac{\Delta}{z}\bigl[z(3-p-3z)-(6-p)S^2\bigr],\\
 A_2&=2(3-p)S\Delta,
 &A_3&=z\bigl[(2-p)\Delta+(p-1)z(1+z)\bigr].
\end{aligned}
\]
Since $(N/v)'=-A_0/v^2-A_2-2A_3v<0$, the negative half-axis has exactly one peak, which is the global peak. If $h(a_0)=0$, then $h'(a_0)=0$ would place this peak on the horizontal line, giving nonnegative curvature over the entire period and contradicting orthogonality on the main arc. If $\tan a_0$ lay to the right of the peak, using $c<-a_0$ and the reflection comparison would make curvature positive on the entire main arc, again a contradiction. Hence the curvature is strictly positive from $-\pi/2$ to $a_0$.

If the right endpoint were flat for the first time, then $h'(c)=0$, so along the curve $\dd h(c(S))/\dd S=h_S(c)>0$, contradicting the nonpositivity of the left derivative upon first hitting zero from the positive side. At the purely imaginary starting point, $G$ has at most one peak on the positive half-axis because its derivative has the same sign as
$-uz[3z+p-3+z(1+(p-1)z)u^2]$. Since negative curvature must occur on the main arc, $d/2$ lies past the last zero crossing, so curvature is positive on $[d/2,\pi/2)$. Take any current $\theta\in[c(S),\pi/2)$. If $\theta\ge d/2$, integrate $h_S>0$ from the starting point; otherwise integrate from the unique $c(S_\theta)=\theta$, where the initial value is still strictly positive. Thus the entire complementary arc $(c,a_0+\pi)$ is covered by positive curvature from both ends. Its length is $\gamma<d$, so the Green's formula with zero initial data on both sides yields
\[
 D(\theta)>0\qquad(c-\pi\le\theta<a_0\ \text{or}\ c<\theta\le a_0+\pi).
\]
The same reasoning proves strictness on the complementary arc at the starting point. The vertical point has only an integrable singularity.

Finally, use the strictly decreasing reflection quotient from Appendix~\ref{reflection},
$\mathcal H(v)=[R(v)-R(-v)]/(2\sin pv)$. Writing $P=A\cos p\theta+C\sin p\theta$, we have
$D(-v)-D(v)=2\sin(pv)(\mathcal H(v)+C)$.
Comparing at $v=-a_0$ and $v=c$ gives $\mathcal H(-a_0)<-C<\mathcal H(c)<S$; equality would make the reflected point a double zero as well, contradicting $\mathcal H'<0$. Thus $D'(0)=-p(S+C)<0$, so $0$ cannot touch. If the third contact were $-v<0$, the reflection comparison would give $v>c$. Moving from $a_0$ to $-v$ already exhausts the two horizontal crossings of the peak on the negative half-axis, so curvature is positive on $[-v,0]$, and by $G(-u)>G(u)$ also on $(0,c]$. Starting from the zero initial data at $-v$ would then yield $D(c)>0$, a contradiction. Only the following possibility remains:
\begin{equation}\label{unwanted}
\begin{gathered}
 -\pi/2<a_0=c-d<0<x_*<c<d/2,\\
 D(x_*)=D'(x_*)=0,\qquad D\ge0\quad\text{on the whole window}.
\end{gathered}
\end{equation}
Strict positivity of the curvature at the third point follows from the four-zero count.

\subsubsection{Ruling out the third contact and proving optimality of the radius}
\begin{lem}[Finite checks for the continuous parameters]\label{exteriorcheck}
For $\tau^2<z<(3-p)/3$, a supported stationary diameter with both endpoints at positive input cannot satisfy \eqref{unwanted}. At $z=\tau^2$, the same check also rules out this positive-angle double zero at every unbalanced positive real part.
\end{lem}
\begin{proof}
By the positive kernel on the right short arc, $G$ must exceed the horizontal line somewhere to the right of $x_*$, so its derivative must be positive somewhere. Appendices~\ref{lowbox} and~\ref{highbox} supply the required enclosures, residuals, and strict inequalities for $1<p\le11/10$ and $11/10\le p<2$, respectively. The former uses a positive quadratic form near the corner where parameters vanish simultaneously, while the remaining boxes rule out stationarity, curvature, or zero height. The latter first encloses the stationary root of the real part on the critical surface and then compares the radius derivatives with fixed endpoints versus fixed third angle. The two checks overlap at the common endpoint, and the sole zero margin on the critical surface is the purely imaginary balanced corner. The reproducibility notes in Appendix~\ref{highbox} specify the arithmetic enclosures, coverage summary, verification record, and program entry point.
\end{proof}
\begin{proof}[Proof of Theorem~\ref{mapmain}]
Starting from $i\rho$ along the coupling curve of the preceding subsection, if a strict point existed before reaching the real axis, continuity of the minimum over the compact window would produce a first zero. Section~\ref{first} reduces it to \eqref{unwanted}, and Lemma~\ref{exteriorcheck} rules it out. By the intermediate value theorem applied to the coefficient image, equality holds on the entire circle. Larger radii follow from Proposition~\ref{sectorouter}, and the critical circle follows from taking any sequence of outer circles and continuity of the norm. Conversely, every $0<\rho<\tau$ admits the purely imaginary counterexample $i\rho$ by Corollary~\ref{imagcut}, so no smaller nonnegative radius can be uniform. The case $p\ge2$ follows directly from Theorem~\ref{C2}.
\end{proof}

\section{Complex inputs and the discrete Hilbert transform}\label{complex}
\subsection{Reduction of the two-variable obstacle to the product variable}
Complex inputs allow positive and negative frequencies to vary independently. Theorem~2.2 of Goel \cite{Goel} gives an angular obstacle of degree $p/2$ under the assumption that the candidate norm strictly exceeds the moduli of both multipliers, and Lemma~6.1 gives the necessity condition for equally spaced triples. Below we prove the product reduction from \eqref{shiftaxis}, handle the case where the optimal constant equals one of the multiplier moduli, and then apply Section~\ref{sec:trees} to obtain a necessary and sufficient condition over all admissible spacings.

Basic directions for real inputs live in a single complex variable. Complex inputs require two analytic polynomials, and the key to the reduction is opposite-phase rotation. Set
\[
 \alpha=a-ib,\qquad\beta=a+ib,\qquad k=p/2,\qquad
 F(z,w)=B|z+\overline w|^p-|\alpha z+\beta\overline w|^p .
\]
We have $F(e^{it}z,e^{-it}w)=F(z,w)$. Define $M(\zeta)=\inf_{zw=\zeta}F(z,w)$, with $M(0)$ taken as the joint infimum over both axes.
\begin{lem}\label{product}
$N_\C(aI+bH)^p\le B$ if and only if there exists a subharmonic function $V\le M$ with $V(0)=0$. In that case $U(z,w)=V(zw)$ provides a two-variable minorant.
\end{lem}
\begin{proof}
By \eqref{shiftaxis}, we may test with $W(0)=0$ and arbitrary $Z(0)$. Taking $Z$ constant with $W=0$, and then $Z=0$ with $W(\zeta)=w_0\zeta$, yields $B\ge\max(|\alpha|^p,|\beta|^p)$, i.e., $M(0)=0$.

At nonzero coordinates, fix one factor and determine the other by division to obtain a continuous section. At $(0,0)$ use $z=\sqrt{|\zeta|}$, $w=\zeta/z$, and assign value zero at the origin. Taking the limsup along each section and then the infimum shows that $M$ is upper semicontinuous. Fix a nonzero analytic polynomial $g$ with $g(0)=0$. For any real trigonometric polynomial $u$, choose an analytic polynomial $Y$ with $\Re Y=u$, and test $Z=e^Y$, $W=ge^{-Y}$. Both functions can be approximated uniformly on the closed disk by polynomials while keeping $W(0)=0$. Opposite-phase rotation yields
\[
 \int_\T F(e^u,g e^{-u})\,\dd m\ge0 .
\]
Approximating any bounded measurable $u$ by Fejér means (uniformly bounded and converging almost everywhere) preserves the inequality. Enumerate the rationals $u_j$, and at each point select the first $u_j$ among the first $n$ terms minimizing the integrand; this gives a bounded measurable selection whose minimum decreases monotonically with a common integrable upper bound. As long as $g\ne0$, every pair of factors can be rotated so the first coordinate is positive real, and continuity makes the infimum over rational parameters equal to that over all parameters. Boundary zeros are finite, so $\int M(g)\ge0$. The zero polynomial is handled by the axis condition. Theorem~\ref{cole} then gives $V$. Conversely, pulling $V$ back along the holomorphic product map, or directly applying the sub-mean-value inequality to $V(PQ)$, recovers the required test.
\end{proof}

\subsection{Independent optimization of modulus ratios at the leaves}
Set
\begin{align*}
 D(s,\theta)&=|e^{s/2+i\theta}+e^{-s/2}|^p,\\
 R(s,\theta)&=|\alpha e^{s/2+i\theta}+\beta e^{-s/2}|^p,\qquad
 m_B(\theta)=\inf_{s\in\R}\{BD(s,\theta)-R(s,\theta)\}.
\end{align*}
On $zw=e^{i\theta}$, rotate to $z=e^{s/2+i\theta}$ and $w=e^{-s/2}$. Multiplying both factors by $\sqrt r$ gives $M(re^{i\theta})=r^k m_B(\theta)$ for $r>0$. The period here is $2\pi$.
\begin{thm}[Exact variational formula for complex inputs]\label{cnorm}
Represent angles by real numbers, and choose angles and corresponding weights $\lambda_j$ from the following two classes: first, $\theta,\theta+\pi/k$ with equal weights; second, $\theta_1<\theta_2<\theta_3$ with $u=k(\theta_2-\theta_1)$, $v=k(\theta_3-\theta_2)$ satisfying $0<u,v<\pi$ and $\pi<u+v<2\pi$, and weights $(\sin v,-\sin(u+v),\sin u)$. Then
\[
 {\displaystyle N_\C(aI+bH)^p=
 \sup_{\theta_j,\lambda_j,\ s_j\in\R}
 \frac{\sum_j\lambda_j R(s_j,\theta_j)}{\sum_j\lambda_j D(s_j,\theta_j)}.}
\]
Each $s_j$ in the supremum varies independently. This formula holds for all $1<p<\infty$.
\end{thm}
\begin{proof}
A single denominator term vanishes only when $s=0$ and $\theta=\pi\bmod 2\pi$ simultaneously; since adjacent angular spacings are at most $2\pi/p<2\pi$, the total denominator is strictly positive. If the operator estimate holds, take the upper semicontinuous regularization of the supremum of all subharmonic minorants. The family is dominated by the locally upper-bounded function $M$, so the upper envelope theorem yields a subharmonic function, and upper semicontinuity keeps it below $M$. By Lemma~\ref{product} it vanishes at the origin. The scaling comparison of Lemma~\ref{hom} shows that the greatest minorant has the form $r^k\varphi(\theta)$. Local integrability on annuli gives angular $L^1$ integrability, and the distributional Laplacian yields $\varphi''+k^2\varphi\ge0$, a locally finite measure. Thus $\varphi''$ is a locally finite signed measure whose double integral has a continuous representative. A subharmonic function is determined by the limit of its area averages over small disks, so it coincides pointwise with this representative. Applying Theorem~\ref{main} at frequency $k$ shows every basic cost is nonnegative, so every quotient is at most $B$.

Conversely, if every quotient is at most $B$, sending all $s_j$ together to $+\infty$ or $-\infty$ yields the axis condition. Fixing an angle together with its diametral partner and setting the partner's $s$ to zero shows the cost at the first angle is bounded below. Hence $m_B$ is finite everywhere. Taking the infimum independently at each leaf shows that all unrooted basic costs are nonnegative. Section~\ref{sec:trees} produces a periodic minorant, and one may take directly
\[
 \varphi_B(x)=\min\left\{m_B(x),
 \inf_{\ell<x<r,\ r-\ell<\pi/k}
 \frac{\sin k(r-x)m_B(\ell)+\sin k(x-\ell)m_B(r)}
 {\sin k(r-\ell)}\right\}.
\]
The greatest finite minorant inherits the $2\pi$-periodicity of the obstacle and is continuous by Proposition~\ref{short}, hence bounded. Thus $|\zeta|^k\varphi_B(\arg\zeta)$ is subharmonic on the punctured plane and extends by zero at the origin. Lemma~\ref{product} yields the operator estimate, including at the critical supremum itself. Finiteness follows from boundedness of $H$.
\end{proof}

When $\Im(\overline a b)=0$, equation~\eqref{eq:mzphase} already shows that this variational formula equals $B_2(p,a,b)$. For general complex coefficients at $p=2$, Plancherel's theorem gives $N_\C=\max(|a-ib|,|a+ib|)$, whereas $N_\R=(|a|^2+|b|^2)^{1/2}$. The full complex variational formula preserves the relative moduli of the two frequency sets; simply replacing real vectors by complex vectors in Corollary~\ref{family} does not yield this result.

\subsection{Cosine minorant criterion and exponent duality}

In this subsection write $q=k$ locally. Let $0<q<1$, and suppose a finite periodic obstacle $m$ admits a $q$-sine-convex minorant $\varphi$. Take its maximum $A=\varphi(\gamma)$. Integrating $\varphi''+q^2\varphi\ge0$ shows $A\ge0$. Since one-sided derivatives can only jump upward, both side derivatives vanish at a maximum. Setting $\mu=\varphi''+q^2\varphi$, for $0\le t\le\pi$,
\[
\fitdisplay{\varphi(\gamma+t)=A\cos(qt)+\frac1q\int_{(0,t]}\sin(q(t-u))\,d\mu(\gamma+u)\ge A\cos(qt).}
\]
The same holds in the reverse direction along the arc. Let $d_{\mathbb T}$ denote the shortest angular distance on the circle in radians. The function $A\cos(qd_{\mathbb T}(\theta,\gamma))$ has an upward slope jump of $2Aq\sin(q\pi)$ at the antipodal point and solves the homogeneous equation elsewhere. Hence
\begin{equation}
\fitdisplay{m\text{ has a minorant}\quad\Longleftrightarrow\quad
\exists A\ge0,\gamma\in\mathbb T:\quad
A\cos(qd_{\mathbb T}(\theta,\gamma))\le m(\theta)\quad(\forall\theta).}\label{eq:C8}
\end{equation}
Here $\mathbb T$ has period $2\pi$. This proof uses only the initial data of the minorant at its maximum and the sign of the Green's kernel on a semicircle.

Write $N_p(\alpha,\beta)=N_\C(aI+bH)$ below. For the two-valued multiplier on complex inputs, complex Banach-space duality and conjugate reflection let us pass to $r=\min(p,p')$. Taking the adjoint conjugates the coefficients, and the isometric antilinear map $f(x)\mapsto\overline{f(-x)}$ conjugates the coefficients simultaneously without swapping frequencies, so $N_p(\alpha,\beta)=N_{p'}(\alpha,\beta)$ (this step applies only on the full complex space). When $p=2$, the norm is simply $\max(|\alpha|,|\beta|)$. Otherwise replace the exponent in $D,R$ by $r$, set $q=r/2$, and apply \eqref{eq:C8}. Defining
\[
\fitdisplay{\Phi_q(\zeta)=|\zeta|^q\cos(q\operatorname{Arg}\zeta),\quad -\pi\le\operatorname{Arg}\zeta\le\pi,\qquad\Phi_q(0)=0 ,}
\]
we obtain the equivalent constructive criterion
\begin{equation}
\fitdisplay{{\displaystyle N_p^r\le B\quad\Longleftrightarrow\quad
\exists A\ge0,\gamma:\quad
 B|\zeta+1|^r-|\alpha\zeta+\beta|^r\ge A\Phi_q(e^{-i\gamma}\zeta)
 \quad(\zeta\in\mathbb C).}}\label{eq:C9}
\end{equation}
When $w\ne0$, set $\zeta=z/\overline w$, so $zw=|w|^2\zeta$; divide both sides by $|w|^r$ and use $2q=r$. The case $w=0$ is filled in by continuity. The minimal $B$ is attained. With exponent $r=\min(p,p')$, the corresponding minorant is $A\Phi_q(e^{-i\gamma}zw)$.

\subsection{Exact criterion and counterexample for purely imaginary ratios}

If $b/a=it$ with $t$ real, factoring out $a$ leaves $\alpha=1+t$ and $\beta=1-t$. More generally, whenever $\alpha,\beta$ can be made simultaneously real, the obstacle is even. Averaging a minorant with its reflection produces an even minorant $\psi$. Its right derivative at $0$ is nonnegative, so the same initial-value formula along $[0,\pi]$ gives $\psi(\theta)\ge\psi(0)\cos(q\theta)$. When $\alpha\ne\beta$, we have $\psi(\pi)\le-|\alpha-\beta|^r<0$; since $q\in(1/2,1)$, we must have $\psi(0)>0$. Hence we may fix $\gamma=0$ in \eqref{eq:C9}. When $\alpha=\beta$, take $A=0$.

Thus for $1<r<2$ we obtain the explicit one-parameter optimization
\begin{equation}
\fitdisplay{{\displaystyle
N_p^r=\min_{A\ge0}
\sup_{\zeta\in\mathbb C\setminus\{-1\}}
\frac{|\alpha\zeta+\beta|^r+A\Phi_{r/2}(\zeta)}
     {|\zeta+1|^r}.}}\label{eq:C10}
\end{equation}
When the supremum is finite, the inequality at $\zeta=-1$ holds by continuity. The outer objective is the supremum of a family of affine functions, hence convex. To eliminate the unknown $A$, set $D_j=|\zeta_j+1|^r$, $R_j=|\alpha\zeta_j+\beta|^r$, and $h_j=\Phi_q(\zeta_j)$. The exact value is the supremum of the two families of quotients
\begin{equation}
\fitdisplay{\frac{R_1}{D_1}\quad(h_1\ge0),\qquad
\frac{-h_2 R_1+h_1 R_2}{-h_2 D_1+h_1 D_2}\quad(h_1>0>h_2).}\label{eq:C11}
\end{equation}
Splitting $BD_j-R_j\ge Ah_j$ by the sign of $h_j$, positive signs give upper bounds on $A$, negative signs give lower bounds, and zero signs check directly. Every upper bound is nonnegative and dominates every lower bound if and only if \eqref{eq:C11} holds everywhere; taking the supremum of all lower bounds and $0$ recovers $A$. For $1<r<2$, this also supplies the coefficient $A$ needed to construct the minorant.

\textbf{Check 1.} When $a=1,b=i$, we have $I+iH=2P_+$. For $1<r<2$, Lemma~2.2 and (1.13) of HV \cite{HV} give
\[
\fitdisplay{B=2^r\csc^r(\pi/r),\qquad
A=2^r\,\frac{2|\cos(\pi/r)|^{1-r/2}}{\sin(\pi/r)}.}
\]
This $A$ multiplied by $\Phi_{r/2}(zw)$ is precisely the required minorant. At $r=2$ one can also expand $A=8$ directly. For the half-line projection itself, divide by $2$.

\textbf{Check 2.} Taking $\zeta_1=1$ and $\zeta_2=-1$, \eqref{eq:C11} yields
\begin{equation}
\fitdisplay{\|I+itH\|_p\ge\left(1+\frac{|t|^r}{-\cos(\pi r/2)}\right)^{1/r}.}\label{eq:C12}
\end{equation}
For example, at $p=11/10$ and $t=1/9$, the right-hand side is strictly greater than $3/2$, whereas the Gohberg--Krupnik Euclidean $2\times2$ matrix lower bound
\[
\fitdisplay{\sqrt{1+t^2\cot^2(\pi/p)}+|t|\csc(\pi/p)}
\]
is strictly less than $3/2$. By hand, one may use $\sin(\pi/20)<11/70$, $9^{-11/10}>89/1000$, and $(3/2)^{11/10}<1563/1000$ (raising the last two to the tenth power). On the other side, $\sin(\pi/11)>0.28$ follows from $x-x^3/6$ and $3.14<\pi<22/7$, so $|t|\csc(\pi/p)<0.4$ and the sum is less than $\sqrt{1.16}+0.4$. This rules out treating that matrix value as a formula valid for all purely imaginary ratios.

\subsection{Joint estimates and Long's result}\label{joint}
Let $(a_j,b_j)\in\R^2$ and $\omega_j\ge0$ for $1\le j\le m$. On a single real input, consider the optimal constant
\[
 K^p=\sup_{\|f\|_p=1}\sum_{j=1}^m\omega_j\|a_j f+b_j Hf\|_p^p.
\]
Replace $R$ by $R_J(t)=\sum_j\omega_j|a_j\cos t+b_j\sin t|^p$. The obstacle integral for a single analytic polynomial equals the input term minus the sum of all output terms. By the transfer proof of Section~\ref{sec:transfer} (summing finitely many terms before passing to the limit), Cole's theorem, and the cost criterion of Section~\ref{sec:trees},
\[
 K^p=\max_{\nu\in\mathcal D_3}\frac{\nu(R_J)}{\nu(q)}.
\]
When $p=2$, all quotients are equal by zero harmonic moment. When $p>2$, the angle $s_*$ given by \eqref{single} depends only on $\nu$, so applying it to each of the $m$ linear forms and summing replaces $\mathcal D_3$ by $\mathcal D_2$.

Theorem~1.3 of Long \cite{Long} starts from the sum of powers of finitely many real linear forms in (1.4) of that paper, relating the zero-center analytic polynomial test, superharmonic majorants, and nilpotent-matrix tests. Flipping the sign of the obstacle, the first two correspond to Proposition~\ref{centers} and Theorem~\ref{cole} here. His Theorem~7.2, especially (7.4)--(7.7), links nonnegative periodic potentials on the circle to the weak-$*$ closure of angular measures of nilpotent matrices of arbitrary dimension. Our Proposition~\ref{decomp} decomposes tree weights on a fixed finite mesh of the real line; the rooted terms preserve the given root, and the decomposition adds no leaf positions. Both approaches rely on nonnegativity of the potential. Applied to $|au+bv|^p$, real projections generally produce a continuous integral. Below we apply Long's joint inequality to finitely many projections and then pass to the limit.

\subsection{The discrete Hilbert transform}\label{discrete}
For a finitely supported sequence $x$, define
\[
 (Dx)_j=\frac1\pi\sum_{m\ne j}\frac{x_m}{j-m},\qquad j\in\mathbb Z.
\]
Here we use the joint estimate for self-adjoint matrices in equation~(1.16) of Theorem~1.4 of Long \cite{Long} (equation~(1.17) concerns a different shifted discrete operator). To obtain the kernel above, we take the diagonal compression of finite Fourier matrices.

\begin{cor}\label{dresult}
For $1<p<\infty$ and $a,b\in\C$,
\begin{equation}\label{eq:D1}
 \|aI+bD\|_{\ell^p(\mathbb Z;\R)\to\ell^p(\mathbb Z;\C)}
 =N_\R(aI+bH)=B_3(p,a,b)^{1/p}.
\end{equation}
If $\Im(\overline a b)=0$, the equality continues to hold when complex inputs are allowed on both sides, and in that case $B_3=B_2$.
\end{cor}
\begin{proof}
\textbf{Upper bound.} For a real vector $x_0,\ldots,x_{n-1}$, take the unitary Fourier matrix $U_{jk}=n^{-1/2}e^{-2\pi ijk/n}$, and set $A=U\operatorname{diag}(x)U^*$ and $B_{jk}=-i\operatorname{sgn}(j-k)A_{jk}$, both self-adjoint. Direct calculation gives
\begin{equation}
\fitdisplay{(U^*BU)_{\ell\ell}=(D_nx)_\ell
=\frac1n\sum_{m\ne\ell}x_m\cot\frac{\pi(\ell-m)}n.}\label{eq:D2}
\end{equation}
Each difference $d=j-k$ occurs $n-|d|$ times, so the coefficient of $x_m$ is $2n^{-2}\sum_{d=1}^{n-1}(n-d)\sin(2\pi d(\ell-m)/n)$. For $m=\ell$ this vanishes. For $m\ne\ell$, a finite geometric sum gives \eqref{eq:D2}: explicitly, for $z=e^{2\pi i(\ell-m)/n}\ne1$,
\[
 \sum_{d=1}^{n-1}(n-d)z^d=\frac{nz}{1-z},\qquad
 \Im\frac{z}{1-z}=\tfrac12\cot\frac{\pi(\ell-m)}n .
\]
The first identity follows by multiplying the left-hand side by $1-z$ and using $1+z+\cdots+z^{n-1}=0$. The sign differs from Long's Schur symbol by a minus sign, which is resolved by reversing the flag ordering or negating all second coefficients and reflecting the real variable.

For any finite collection of real numbers $a_j,b_j$ and weights $\omega_j\ge0$, let $K$ be the joint norm of $f\mapsto(\omega_j^{1/p}(a_jf+b_jHf))_j$ into $\ell^p(L^p)$. Long's theorem gives
\[
\fitdisplay{\sum_j\omega_j\operatorname{tr}|a_j A+b_j B|^p\le K^p\operatorname{tr}|A|^p.}
\]
Set $Y=a_jA+b_jB$ and evaluate the quadratic form on the $\ell$-th column $u_\ell$ of $U$. If $v_k$ are orthonormal eigenvectors of $Y$ with eigenvalues $\lambda_k$, then
\[
 |\langle Yu_\ell,u_\ell\rangle|^p
 \le\sum_k|\langle u_\ell,v_k\rangle|^2|\lambda_k|^p
 =\langle |Y|^pu_\ell,u_\ell\rangle .
\]
This is Jensen's inequality with weights $|\langle u_\ell,v_k\rangle|^2$. Summing over $\ell$, the right-hand side equals $\operatorname{tr}|Y|^p$. Taking the weighted sum over $j$ yields
\begin{equation}
\fitdisplay{\sum_{\ell,j}\omega_j|a_j x_\ell+b_j(D_nx)_\ell|^p\le K^p\sum_\ell|x_\ell|^p.}\label{eq:D3}
\end{equation}
Viewing the output of the $m$-component joint operator as an $L^p$ function on $\R\times\{1,\ldots,m\}$, real coefficients keep it real-valued, so the complexification argument of Section~\ref{mzsection} ensures that the joint operator has the same norm on real and complex inputs. Embed any finite real sequence modulo $n$ and fix an arbitrary finite output window. Since $n^{-1}\cot(\pi k/n)\to1/(\pi k)$, we get pointwise convergence to $D$ inside the window. Letting $n\to\infty$ first and then enlarging the window yields the infinite-sequence version of \eqref{eq:D3}.

Now set $a_j=\operatorname{Re}(e^{it_j}a)$ and $b_j=\operatorname{Re}(e^{it_j}b)$ at equally spaced points on the circle with uniform weights. For real $u,v$, the limit is
\[
\fitdisplay{\int|\operatorname{Re}(e^{it}(au+bv))|^p\,dm(t)=c_p^p|au+bv|^p ,}
\]
where $c_p=\|\cos\|_{L^p(\mathbb T,dm)}$. The Riemann sums converge uniformly on $u^2+v^2=1$, with error controlled by $o(1)(|u|^p+|v|^p)$. On the continuous side, boundedness of $H$ allows passing to the limit uniformly on the unit ball of inputs, so the $p$-th power of the optimal joint constant tends to $c_p^p$ times the $p$-th power of the right-hand side of \eqref{eq:D1}. The same holds on the discrete side (or via a finite window first). Canceling $c_p^p$ yields the upper bound. Taking optimal constants direction by direction before averaging would lose the joint constant here.

\textbf{Lower bound.} For real $f\in C_c^\infty(\mathbb R)$, set $x_n=f(n\delta)$ and extend $Dx$ as a step function on intervals of length $\delta$. As $n\delta\to y$,
\[
\fitdisplay{(Dx)_n=\frac{\delta}{\pi}\sum_{k\ge1}
\frac{f(n\delta-k\delta)-f(n\delta+k\delta)}{k\delta}
\longrightarrow Hf(y).}
\]
Setting $x^{(\delta)}_n=f(n\delta)$ and taking the $n$-th output on $[n\delta,(n+1)\delta)$, the paired integrand has continuous value $-2f'(y)$ at zero and a uniform compact range of integration for $y$ in a compact neighborhood, so the Riemann sum converges. By Fatou's lemma and boundedness from the upper-bound part,
\[
 \|(aI+bH)f\|_p^p
 \le\liminf_{\delta\downarrow0}\delta\|(aI+bD)x^{(\delta)}\|_p^p
 \le N_\R(aI+bD)^p\|f\|_p^p .
\]
The last step uses $\delta\|x^{(\delta)}\|_p^p\to\|f\|_p^p$. Density and Theorem~\ref{norm} yield \eqref{eq:D1}. If $\Im(\overline a b)=0$, factoring out a common phase leaves both operators reality-preserving, so the Marcinkiewicz--Zygmund complexification of Section~\ref{mzsection} applies to each.
\end{proof}
\paragraph{Complex inputs for the discrete operator.}
For complex sequences, generally $\Re(e^{it}ax)\ne\Re(e^{it}a)x$, so the real-projection estimate above does not apply directly. The sampling lower bound still holds:
\[
 N_\C(aI+bH)\le N_\C(aI+bD).
\]
Here the right-hand side is the norm on $\ell^p(\mathbb Z;\C)$. Applying Corollary~\ref{dresult} with $a=0,b=1$ shows $D$ is bounded on this space. For complex $f\in C_c^\infty$, sampling its real and imaginary parts separately preserves the pointwise limit and Fatou argument. In two additional cases the reverse inequality holds as well.

\emph{Exponent $p=2$.} By Corollary~\ref{dresult} and Plancherel's theorem, $\|D\|_2=1$. Reversing the order of summation on finitely supported sequences gives $D^*=-D$, extending to the whole space by density. Hence $iD$ is self-adjoint with spectrum contained in $[-1,1]$. The spectral theorem and convexity of the modulus on a line segment give
\[
 N_\C(aI+bD)\le\max_{-1\le t\le1}|a-ibt|
 =\max\{|a-ib|,|a+ib|\}=N_\C(aI+bH).
\]
Combining with the sampling lower bound yields equality.

\emph{Coefficients $a=1/2,\ b=i/2$.} For every $1<p<\infty$,
\[
 N_\C\big((I+iD)/2\big)=\csc(\pi/p).
\]
For a complex vector $x$, define $A,B$ by the same formulas as before \eqref{eq:D2}. Although self-adjointness is lost, the computation of \eqref{eq:D2} uses only linearity and remains valid. The matrix $(A+iB)/2$ retains $A_{jk}$ for $j>k$, sets $j<k$ to zero, and halves the main diagonal; it is therefore the average of the two lower-triangular truncations, with and without the diagonal. By Theorem~1.1 and Corollary~8.10 of Long \cite{Long}, the truncation including the diagonal has Schatten-$S_p$ norm at most $d_p=\csc(\pi/p)$. For the strictly lower-triangular truncation, embed $A$ into the first $n$ rows and last $n$ columns of an $(n+1)\times(n+1)$ matrix, apply the diagonal-inclusive truncation, and extract the original $n\times n$ block to obtain the same upper bound.

Taking the diagonal is the average of conjugations by all diagonal unitary matrices with entries $\pm1$, hence a contraction on $S_p$. Taking the diagonal of $U^*(A+iB)U/2$ gives
\[
 \|(x+iD_nx)/2\|_{\ell^p_n}\le
 \|(A+iB)/2\|_{S_p}\le d_p\|A\|_{S_p}=d_p\|x\|_{\ell^p_n}.
\]
The finite-window limit of Corollary~\ref{dresult} yields the discrete upper bound. On the continuous side, the complex-input norm of $(I+iH)/2$ follows from Theorem~2.1 of HV \cite{HV} and line–circle transfer, so the sampling lower bound is precisely $d_p$. Reflection gives the same conclusion for $(I-iD)/2$.

\clearpage

\appendix
\section{\texorpdfstring{Endpoint inequality for the second-moment estimate when $2<p<3$}{Endpoint inequality for the second-moment estimate when 2<p<3}}\label{appbound}
This appendix supplies \eqref{endtest} for Lemma~\ref{momkey}, used only for $0<\nu=p-2<1$. We retain $\alpha=\nu/p$, $c=\sin(\pi\alpha/2)$, and $s=\sin\hp$. Set $y_0\coloneqq -\log R_0=2\xi/p$ and
$I(v)=v\sinh v-\cosh v+1=\int_0^v u\cosh u\,\dd u$.

\subsection{Ratio of the two endpoint moduli at the stationary point}
We have $D>0$ and $D'=-(1-\alpha^2)\sinh(\alpha\xi)\cosh\xi$. Using $\sinh(\alpha\xi)\ge\alpha\xi$ and integrating gives
\[
 0<D\le c+\alpha-\alpha(1-\alpha^2)I(\xi),\qquad
 I(\xi)<\frac{1+c/\alpha}{1-\alpha^2}<2.894 .
\]
The last step uses $c/\alpha\le\pi/2$ and $\alpha<1/3$. Since $I(7/4)>2.894$, we get $\xi<7/4$. From the formula for $A_j'$, $A_j\ge(1-j^2)\sinh\xi$. Substituting into \eqref{statC} and using
\[
 4\alpha(1-\alpha)+2c(1-\alpha^2)-2(c+\alpha)
 =2\alpha(1-2\alpha-c\alpha)>0
\]
together with $\alpha(1-\alpha^2)/(c+\alpha)>1/3$ and $s\le1$, we obtain
$\lambda\ge\sinh\xi/(1-I(\xi)/3)$.

\subsection{Piecewise proof of the endpoint inequality}
If $1/2\le\nu<1$, then $1/5\le\alpha<1/3$. Since $\nu y_0=2\alpha\xi$ and $y_0=(1-\alpha)\xi$, we have
\[
 R_0^\nu+4c^2+2cR_0
 \ge e^{-3.5\alpha}+9\alpha^2+3\alpha e^{-1.75(1-\alpha)}>1 .
\]
The right-hand side is strictly increasing, because $18\alpha>3.5$ and the third term is also increasing. Evaluating at $\alpha=1/5$ gives $e^{-0.7}+0.36+0.6e^{-1.4}>1.004$. Since $\mathcal P(-S)>0$, this already suffices.

If $0<\nu\le1/2$, then $c<0.31$ and $s>0.95$. Substituting $\beta\ge1$ into \eqref{quadr} and completing the $S^2$ term into $1+S^2$ gives
\[
 \frac{\mathcal P(-S)}{2(1+S^2)}
 \ge\nu\left[\frac{1-\nu}{2}+\frac{(1+\nu)(1+\lambda S)}{1+S^2}\right].
\]
Using $1-e^{-\nu y_0}\le\nu y_0$ and $c\ge1.5\nu/(2+\nu)$, we obtain
\[
 2cR_0/\nu\ge1.20R_0,\qquad
 \frac{4c^2}{\nu}+R_0^\nu\frac{1-\nu}{2}
 \ge1.44\nu+\tfrac12[1-\nu(1+y_0)]\ge\tfrac12 .
\]
Moreover, from $S=(c+1/R_0)/s$,
\[
 \frac{S}{1+S^2}
 =\frac{sR_0(1+cR_0)}{1+2cR_0+R_0^2}
 \ge\frac{0.95 R_0}{1+0.31R_0+R_0^2},
\]
since the extra terms upon cross-multiplying are nonnegative. Furthermore, $\xi-y_0=\nu y_0/2$, $\sinh\xi\ge e^{\xi-y_0}\sinh y_0$, and $\log(1+\nu)\ge2\nu/(2+\nu)>\nu y_0/2$ (the first by differentiating the difference, the second using $\xi<7/4$). Hence
$(1+\nu)R_0^\nu\lambda\ge\sinh y_0/(1-I(y_0)/3)$.

Substituting these bounds into \eqref{endtest}, the left-hand side minus the right-hand side divided by $\nu$ is at least
\[
 \tfrac12+1.20 e^{-y_0}+T(y_0)-y_0,\qquad
 T(v)=\frac{0.95(1-e^{-2v})}{2(1+0.31e^{-v}+e^{-2v})(1-I(v)/3)} .
\]
On the range considered, the numerator is increasing and both positive denominator factors are decreasing. For $l\le y_0\le h$, a lower bound is $1/2+1.20e^{-h}+T(l)-h$. Rounding each entry downward:
\[
\begin{array}{c|rrrrrrr}
 l&0&.9&1.1&1.25&1.38&1.5&1.65\\
 h&.9&1.1&1.25&1.38&1.5&1.65&1.75\\ \hline
 \text{lower bound}&.0878&.1665&.0683&.0142&.0251&.1250&1.1850
\end{array}
\]
These are rational comparisons at fixed endpoints. To recheck them, set $E(v)=\sum_{j=0}^{18}v^j/j!$, using $E(v)\le e^v\le E(v)+v^{19}/[19!(1-v/20)]$ on $0\le v\le2$, swapping bounds upon taking reciprocals, and squaring for $e^{-2v}$. Lower-bound $I(v)$ by $\sum_{j=0}^8 v^{2j+2}/[(2j)!(2j+2)]$. In $T(l)$, use the upper bound on $e^{-l}$ and the lower bound on $I(l)$. All entries are positive, completing the endpoint estimate.

\clearpage

\begingroup\linespread{1.055}\small
\setlength{\parskip}{0.6pt}
\clearpage
\section{Endpoint radius of the coupling curve and the reflection difference quotient}\label{rcomp}
\subsection{The real-axis endpoint radius is smaller than the purely imaginary critical radius}
This appendix retains $d=\hp$ and $\kappa=-\cos d$, and writes locally $s=\sin d$ (distinct from the scaling variable in the main text and Appendix~\ref{lowbox}) and $\alpha=(2-p)/p$, with $Q_p,\rho_\infty$ defined by \eqref{infty}.
\subsubsection{Inequality needed to compare endpoint radii}

\begin{lem}
For \(0<v<\pi/2\),
\begin{equation}
\fitdisplay{H(v):=\pi\operatorname{atanh}\frac{\sin v}{2}
-v\log(4-\sin^2v)>0.}\label{eq:R6}
\end{equation}
\end{lem}
This lemma uses only the positive and negative intervals of univariate derivatives, and does not rely on rational exponents.
\begin{proof}
Set \(u=\sin v\) and \(c=\cos v\). Exact differentiation gives
\begin{equation}
\fitdisplay{H''(v)=\frac{2u}{(4-u^2)^2}K(v),\quad
K(v)=-\pi(2+u^2)+2c(4-u^2)+v(4/u-7u).}\label{eq:R7}
\end{equation}
The derivatives of the first two terms are \(-2\pi uc<0\) and \(-6u(2-u^2)<0\), respectively. The derivative of the third term is
\begin{equation}
\fitdisplay{\frac{4-7u^2}{u}-\frac{vc(4+7u^2)}{u^2}
\le\frac{4-7u^2-c(4+7u^2)}u
=-\frac{(1-c)\{7(1+c)^2-4\}}u<0.}\label{eq:R8}
\end{equation}
Here we used only \(v\ge\sin v=u\), and the last brace is strictly positive. Hence \(K\) is strictly decreasing, with
\[
\fitdisplay{K(0+)=12-2\pi>0,\qquad K(\pi/2)=-9\pi/2<0.}
\]
Therefore \(H''\) changes sign exactly once, from positive to negative. Moreover,
\[
\fitdisplay{H(0)=H(\pi/2)=0,\quad H'(0)=\pi/2-\log4>0,\quad
H'(\pi/2)=-\log3<0.}
\]
Thus \(H'\) rises then falls and crosses zero exactly once, so \(H\) increases strictly and then decreases strictly, staying strictly above its zero endpoints in the interior. Rough constants suffice: \(3<\pi<22/7\), and \(\log4<3/2\) from \(e^{3/2}>1+3/2+9/8+27/48>4\).
\end{proof}

\paragraph{Deducing \(\rho_\infty<s/2\).}

Take \(v=\pi\alpha/2\), so \(\kappa=\sin v\). By \eqref{eq:R6},
\begin{equation}
\fitdisplay{\begin{aligned}
(p-1)\log(2+\kappa)-\log(2-\kappa)
&=\frac{2\operatorname{atanh}(\kappa/2)-\alpha\log(4-\kappa^2)}{1+\alpha}\\
&=\frac{2H(v)}{\pi(1+\alpha)}>0.
\end{aligned}}\label{eq:R9}
\end{equation}
Hence \((2+\kappa)^{p-1}>2-\kappa\). The function \(q-q^{p-1}\) is strictly increasing for \(q>1\), and at \(q=2+\kappa\) its value is strictly less than \(2\kappa\). By \eqref{infty},
\begin{equation}
\fitdisplay{Q_p>2+\kappa,\qquad
{\rho_\infty=\frac{s}{Q_p-\kappa}<s/2.}}\label{eq:R10}
\end{equation}

\subsubsection{Bounding \texorpdfstring{$\tau$}{τ} from the second-order condition at the symmetric pair}

Set \(T=\tan(d/2)>1\). Denote the two-point ratio for the purely imaginary parameter \(b=i\sqrt z\) by
\[
\fitdisplay{R_z(a)=\frac{r_z(a)+r_z(a+d)}{q(a)+q(a+d)},\quad
q=|\cos|^p,\quad r_z=(\cos^2+z\sin^2)^{p/2}.}
\]
At the symmetric point \(a=-d/2\), direct differentiation yields
\begin{equation}
\fitdisplay{R_z''(-d/2)=-pz(1+T^2)(1+zT^2)^{p/2-2}
\left[(p-1)T^2(T^2-1)z+(2p-3)T^2-1\right].}\label{eq:R11}
\end{equation}
The prefactor is strictly negative. Thus if the symmetric point is a maximum, one must have \(z\ge t_2^2\), where
\begin{equation}
\fitdisplay{t_2^2=\frac{1-(2p-3)T^2}{(p-1)T^2(T^2-1)}
=\frac{1-\kappa}{1+\kappa}
\left(\frac{2\alpha}{\kappa(1-\alpha)}-1\right).}\label{eq:R12}
\end{equation}

\begin{proof}[Proof of $t_2^2>s^2/4$]
Using \(\kappa<\pi\alpha/2<8\alpha/5\), we obtain
\[
\fitdisplay{\begin{aligned}
(1-\alpha)\left[1+\frac{(1+\kappa)^2}4\right]
&<(1-\alpha)\left(\frac54+\frac45\alpha+\frac{16}{25}\alpha^2\right)\\
&=\frac54-\frac9{20}\alpha-\frac4{25}\alpha^2-\frac{16}{25}\alpha^3<\frac54.
\end{aligned}}
\]
Hence \(2\alpha-\kappa(1-\alpha)[1+(1+\kappa)^2/4]>0\). The exact difference is
\begin{equation}
\fitdisplay{t_2^2-\frac{s^2}4
=\frac{1-\kappa}{\kappa(1-\alpha)(1+\kappa)}
\left\{2\alpha-\kappa(1-\alpha)
\left[1+\frac{(1+\kappa)^2}4\right]\right\}>0.}\label{eq:R13}
\end{equation}
In particular, \(t_2\) is a positive real number.
\end{proof}
At $z=\tau^2$, the symmetric diameter is already optimal, and the curvatures at its two endpoints are symmetric and cannot both be flat, so the second derivative of the diameter quotient is strictly negative. By \eqref{eq:R11}, $\tau>t_2>s/2>\rho_\infty$. The last step uses only Theorem~\ref{pure} for purely imaginary ratios.

\subsection{Strict monotonicity of the reflection difference quotient}\label{reflection}
Here $r(\theta)=R(\theta)$ is the output power from Section~\ref{first}.
\begin{thm}
For any \(1<p<2\) and \(0<S<\sqrt z\), the function
\begin{equation}
\fitdisplay{{\mathcal H(\theta)=
\frac{r(\theta)-r(-\theta)}{2\sin(p\theta)}}
\quad(0<\theta<\pi/2)}\label{eq:H3}
\end{equation}
is strictly decreasing and satisfies
\begin{equation}
\fitdisplay{\lim_{\theta\downarrow0}\mathcal H(\theta)=S,\qquad
\lim_{\theta\uparrow\pi/2}\mathcal H(\theta)=0.}\label{eq:H4}
\end{equation}
\end{thm}

\begin{proof}
The proof factors \(\mathcal H\) into two strictly decreasing positive factors and does not require \(p\) to be rational.

\paragraph{Factorization of the reflection difference quotient.}

Set
\[
\fitdisplay{\gamma=(2-p)/2\in(0,1/2),\qquad
v=\sqrt z\tan\theta,\qquad k=S/\sqrt z\in(0,1).}
\]
Define
\[
\fitdisplay{F_\gamma(\xi)=\frac12\int_{-1}^1(1+\xi u)^{-\gamma}\,du,
\qquad 0\le\xi<1,}
\]
\begin{equation}
\fitdisplay{J_\gamma(v;k)=(1+v^2)^{-\gamma}
F_\gamma\!\left(\frac{2kv}{1+v^2}\right)
=\frac12\int_{-1}^1(1+v^2+2kvu)^{-\gamma}\,du.}\label{eq:H5}
\end{equation}
Applying the integral difference quotient of the power function to the difference of the two output values yields
\begin{equation}
\fitdisplay{{
\mathcal H(\theta)=S\,
\frac{p\sin\theta\cos^{p-1}\theta}{\sin(p\theta)}
J_\gamma(\sqrt z\tan\theta;k).}}\label{eq:H6}
\end{equation}
All factors are strictly positive.

\paragraph{Monotonicity of the angular factor.}

Set \(t=\tan\theta>0\), using the principal branch of the complex power on the right half-plane. Direct integration gives
\begin{equation}
\fitdisplay{\frac{\sin(p\theta)}{\sin\theta\cos^{p-1}\theta}
=\frac{\operatorname{Im}(1+it)^p}{t}
=p\int_0^1\operatorname{Re}(1+iut)^{p-1}\,du.}\label{eq:H7}
\end{equation}
For \(u>0\) and \(t>0\),
\begin{equation}
\fitdisplay{\partial_t\operatorname{Re}(1+iut)^{p-1}
=-(p-1)u\,\operatorname{Im}(1+iut)^{p-2}>0,}\label{eq:H8}
\end{equation}
because \((p-2)\arg(1+iut)\in(-\pi/2,0)\). Hence \eqref{eq:H7} is strictly increasing, and the angular factor in \eqref{eq:H6} is strictly decreasing.

\paragraph{Monotonicity of the radial average.}

Binomial expansion and symmetric integration give
\begin{equation}
\fitdisplay{F_\gamma(\xi)=\sum_{n\ge0}a_n\xi^{2n},\qquad
a_n=\frac{(\gamma)_{2n}}{(2n)!(2n+1)}>0.}\label{eq:H9}
\end{equation}
Define the elasticity
\[
\fitdisplay{E(\xi)=\frac{\xi F_\gamma'(\xi)}{F_\gamma(\xi)}.}
\]
From the positive-coefficient expansion,
\begin{equation}
\fitdisplay{{
\xi E'(\xi)=
\frac{1}{2F_\gamma(\xi)^2}
\sum_{m,n\ge0}a_ma_n\xi^{2m+2n}(2m-2n)^2>0
\quad(0<\xi<1).}}\label{eq:H10}
\end{equation}
This is an explicit sum of nonnegative blocks, with strict positivity from \(m=0,n=1\). The series and its derivatives converge uniformly on every compact subinterval.

Set \(\xi=2kv/(1+v^2)\); then
\begin{equation}
\fitdisplay{\frac{d}{dv}\log J_\gamma(v;k)=
\frac{-2\gamma v+(1-v^2)E(\xi)/v}{1+v^2}.}\label{eq:H11}
\end{equation}
If \(v\ge1\), the right-hand side is immediately strictly negative.

If \(0<v<1\), since \(E\) is strictly increasing and \(k<1\), we have
\begin{equation}
\fitdisplay{\frac{d}{dv}\log J_\gamma(v;k)
<
\frac{d}{dv}\log J_\gamma(v;1).}\label{eq:H12}
\end{equation}
The comparison term \(k=1\) has no singularity here and reduces to a concave power average:
\begin{equation}
\fitdisplay{J_\gamma(v;1)
=\frac{(1+v)^p-(1-v)^p}{2pv}
=\frac12\int_{-1}^1(1+vu)^{p-1}\,du.}\label{eq:H13}
\end{equation}
Therefore
\begin{equation}
\fitdisplay{\frac{d}{dv}J_\gamma(v;1)
=\frac{p-1}{2}\int_0^1u
\bigl[(1+vu)^{p-2}-(1-vu)^{p-2}\bigr]\,du<0.}\label{eq:H14}
\end{equation}
Combining \eqref{eq:H11}--\eqref{eq:H14}, \(J\) is strictly decreasing for all \(v>0\).

Since both positive factors in \eqref{eq:H6} are strictly decreasing, \(\mathcal H'<0\). Taking the limit at \(0\) yields \(S\); at \(\pi/2\) the two outputs tend to the same value while \(\sin(p\pi/2)>0\), so the limit is zero.
\end{proof}

\clearpage

\section{\texorpdfstring{$1<p\le11/10$: ruling out the third contact outside the circle}{1<p≤11/10: ruling out the third contact outside the circle}}\label{lowbox}
This appendix and Appendix~\ref{highbox} prove the two closed halves of Lemma~\ref{exteriorcheck}, respectively. All evaluations are performed on parameter boxes, with the endpoints and bounds in the tables defining the test domain. The angle $x$ denotes the third angle in \eqref{unwanted}, and $y$ denotes the right endpoint angle. To avoid confusion, in this appendix we set locally $\sigma=p-1$, $s=S/\rho^2$, $A=R_y[q](x)/q(x)$, and $\gamma=\sigma(y-x)$, independently of the homonymous symbols in Section~\ref{overview} and Appendix~\ref{rcomp}. Real powers and continuous extensions at division-by-zero points are simplified algebraically before applying interval arithmetic.

\subsection{Range of parameters to be checked}
\begin{prop}
Let \(1<p\le11/10\), \(\sigma=p-1\), and \(L=\log(1/\sigma)\). At a genuine outer third contact from Section~\ref{first}, writing the normalized coefficient as \(w=S+i\sqrt{\rho^2-S^2}\) and \(t=\tan x\), we have
\begin{equation}
\fitdisplay{{\quad \frac15<\rho L<21,\qquad
        0<S/\rho^2+t<480 .\quad}}\label{eq:L1}
\end{equation}
\end{prop}
These bounds use only the actual optimality of the two endpoints and the zero height at the middle leaf, with constants uniform over the entire remaining exponent interval, providing bounded variables for the subsequent full-exponent comparison; the proposition itself does not rule out a third contact inside this bounded region.

\subsubsection{Lower bound on the purely imaginary critical radius}

Set \(b=\pi/2\), \(y_0=b/p\), \(\lambda=b\sigma/p\), \(C=\cos y_0=\sin\lambda\), \(B=\sin y_0=\cos\lambda\), and \(K=B/C\). We have \(C\ge1.4\sigma\), \(B>0.98\), \(\sigma L<0.231\), and \(\sigma L^2<0.531\), the first two from \(\sin\lambda\ge\lambda-\lambda^3/6\) and the quadratic lower bound for cosine. Take \(\rho=1/(5L)\), \(Y=\rho K\), and \(m=p/2\). After multiplying by a positive factor, the central defect on the axis equals
\[
\fitdisplay{Y^2(1-C^\sigma/B)-[(1+Y^2)^{1-m}-1].}
\]
Now \(1-C^\sigma/B\le1-C^\sigma\le\sigma L\), while the second bracket is at least \((1-m)Y^2(1+Y^2)^{-m}\). Using \(K\le1/(1.4\sigma)\) and \((1+Y^2)^m\le1+Y^p\),
\[
\fitdisplay{\sigma L(1+Y^2)^m\le 0.231+e^{0.231}/7<0.45\le1-m .}
\]
Hence the central defect is strictly negative here. Since the positive root on the axis is unique, \(\tau(p)>1/(5L)\). In the exterior region we therefore have \(\sigma/\rho<1.155\) and \(\sigma/\rho^2<13.275\).

\subsubsection{Tangent residual of the output term}

Let \(0<x<y<y_0\), \(u=\rho t\), \(k=S/\rho\), \(h=y-x\), and \(\gamma=\sigma h\). The cubic curvature bound yields \(u<2\). Write \(V_\theta=\cos\theta+w\sin\theta\), \(g_\theta=|V_\theta|\), and
\[
\fitdisplay{c=\frac{\cot y}{\rho},\quad M=\frac{k+c}{\sqrt{1+2kc+c^2}},\quad
 N=\frac{1+kc}{\sqrt{1+2kc+c^2}}.}
\]
Under the real two-dimensional inner product, \(\langle1+wt,V_y/g_y\rangle=M+Nu\). Viewing \(c\) as the variable, the derivative of \(M+Nu\) is
\[
\fitdisplay{\frac{(1-k^2)(1-uc)}{(1+2kc+c^2)^{3/2}}.}
\]
Because \(uc=\tan x/\tan y<1\), we have \(M+Nu\ge k+u\). This is a comparison of actual complex outputs. Set \(H=(g_y/\cos x)^\sigma\) and \(Q=1+2ku+u^2\). Writing \(R_y[f]\) for the remainder of the \(p\)-sine tangent at the right endpoint,
\[
\fitdisplay{B_y:=R_y[r](x)/q(x)
  =Q^m-H[(M+Nu)\cos\gamma+(Mt-N\rho)\sin\gamma].}
\]
We have \(0\le M,N\le1\). Moreover, \(y\ge b-2\lambda\) and \(\cos x\ge\rho/\sqrt5\), so
\[
\fitdisplay{0.95\rho\le g_y/\cos x\le3/\rho,\qquad
 H\le1.5,\quad |H-1|\le1.5\sigma\log(4/\rho).}
\]
Here \(\rho<1\) and \(\sigma\log(4/\rho)\le\sigma\log(20L)<0.39\). Using \(\sqrt Q\le3\) and \(\gamma\le b\sigma\) gives
\begin{equation}
\fitdisplay{B_y\le\sqrt Q-k-u+8\sigma+5\sigma\log(4/\rho).}\label{eq:L2}
\end{equation}
At the purely imaginary starting point of the same \(\rho\), take \(y=y_0\) and \(x=0\), marking its quantities with the superscript \(\mathrm{ax}\). Since \(py_0=\pi/2\), \(B^{\rm ax}=1+g_{y_0}^\sigma g'_{y_0}\ge1-b\sigma/\rho\). Finally,
\begin{equation}
\fitdisplay{1+k+u-\sqrt Q=\frac{2u+2k+k^2}{1+k+u+\sqrt Q}\ge\frac{2}{7}(k+u).}\label{eq:L3}
\end{equation}

\subsubsection{Tangent residual of the input term}

Set \(v=\cos y/\cos x\). The input residual \(A=R_y[q](x)/q(x)\) satisfies
\[
\fitdisplay{A=1-v^\sigma(\cos\gamma+t\sin\gamma),\qquad
 A^{\rm ax}=1-C^\sigma\cos(\sigma y_0).}
\]
We have \(A>0\), because \(\Lop q>0\) on this short arc. Since \(ht\le1\) and \(\cos y/C\le2\),
\begin{equation}
\fitdisplay{A^{\rm ax}-A\le \sigma[4+2\log(1+t)],\qquad A\le\sigma L+1.3\sigma^2.}\label{eq:L4}
\end{equation}
For the first inequality, write \((\cos y/(C\cos x))^\sigma=e^{\sigma l}\) with \(0\le l\le\log2+\log(1+t)\) and \(e^{\sigma l}\le(5/\rho)^\sigma<1.6\); for the second, use \(\cos\gamma\ge1-1.3\sigma^2\) and \(-\log v\le L\).

At a genuine contact, \(\beta=B_2\) dominates the symmetric two-point test with the same coefficients. Setting \(\beta_0=(1+\rho^2K^2)^m\),
\[
\fitdisplay{\beta\ge\frac{\beta_0}{2}[(1+\delta)^m+(1-\delta)^m],\qquad
 \delta=\frac{2SCB}{C^2+\rho^2B^2}\le3.3\,\frac{\sigma}{\rho}<\infty .}
\]
By Gram positivity, \(0\le\delta<1\). Hence both \(\beta\ge(1-\delta)\beta_0\) and \(\beta\ge2^{m-1}\beta_0\) hold. From \(K\le1/(1.4\sigma)\), \(K>0.62/\sigma\), and \(\rho\ge1/(5L)\), we obtain
\[
\fitdisplay{0.55\,\rho\le \sigma\beta_0\le3\rho.}
\]
Specifically, \(\rho K>0.53\) gives \((\rho K)^\sigma>0.93\), and the upper bound uses \(1+(\rho K)^p\). Thus \eqref{eq:L4} and \(\beta_0\delta\le9.9\) yield
\[
\fitdisplay{\beta A-\beta_0 A^{\rm ax}
 \ge -3\rho[4+2\log(1+t)]-9.9\sigma(L+1.3\sigma).}
\]
At the third contact \(\beta A=B_y\), while \(D_{\rm ax}=\beta_0A^{\rm ax}-B^{\rm ax}\ge0\). Combining \eqref{eq:L2}--\eqref{eq:L3} and using \(\sigma L\log(20L)<0.89\) yields
\[
\fitdisplay{\frac{2}{7}(S/\rho^2+t)\le93+6\log(1+t).}
\]
To check the constant, after dividing by \(\rho\) the terms are bounded respectively by \(12+6\log(1+t)\), \(9.9\cdot5(\sigma L^2+1.3\sigma^2L)<28\), \(b\sigma/\rho^2<21\), \(8\sigma/\rho<9.3\), and \(5(\sigma/\rho)\log(4/\rho)<22.3\). Relaxing \(t\) to \(S/\rho^2+t\), the logarithmic upper bound on the right is already strictly below the linear term at \(480\), with smaller derivative thereafter. This gives the second inequality of \eqref{eq:L1}.

Finally, the output residual satisfies directly by projection \(B_y\le3^{1.1}+1.5b\sigma<3.6\). Set \(X_0=-\log v\); then \(X_0\ge L+\log\rho-\log(2b\sqrt5)\) and \(X_0\le L\). If \(L\ge20\), then \(X_0\ge L-\log(5L)-2\ge0.66L\), so
\[
\fitdisplay{A\ge 1-e^{-\sigma X_0}(1+\sigma)
 \ge\sigma(0.79X_0-1)\ge0.47\sigma L.}
\]
Using \(\beta\ge2^{m-1}\beta_0>0.7\beta_0\) yields \(\rho L<21\). If \(L<20\), this follows immediately from \(\rho<1\). This proves the proposition.
\subsection{Equations and elimination of the third contact}
Below we reset the normalized variables; equation labels continue the appendix numbering. Throughout, \(\tau\) denotes the positive critical radius of \eqref{maincritical}.
\subsubsection{Location of the contact points and choice of variables}

When \(a\ne0\), write \(w=b/a=S+i\sqrt{\rho^2-S^2}\) and \(z=\rho^2\), using symmetry to work in the first quadrant. If the exterior formula fails, Section~\ref{first} yields
\[
\fitdisplay{\tau(p)<\rho<\sqrt{(3-p)/3},\quad 0<S<\rho,\qquad
-\pi/2<a_0=y-\pi/p<0<x<y<\pi/(2p).}
\]
There exist \(\beta=B_2=B_3\) and a cotangent function solving \(P''+p^2P=0\). The defect \(D=\beta q-f-P\) has double zeros at \(a_0,x,y\) and is nonnegative on the full test interval \([y-\pi,a_0+\pi]\), where \(q=|\cos\theta|^p\) and \(f=|\cos\theta+w\sin\theta|^p\). In particular, \(\beta\) dominates the symmetric two-point test with the same coefficients.

Set \(\sigma=p-1\), \(m=p/2\), and \(L=\log(1/\sigma)\). In this proof we use
\[
\fitdisplay{v=1/L,\quad r=\rho/v,\quad s=S/\rho^2,\quad t=\tan x,\quad
 k=\rho s,\quad u=\rho t,\quad b_0=\pi/2 .}
\]
We have already shown that any candidate satisfies \(1/5<r<21\), \(s+t<480\), \(0<k<1\), and \(0<u<2\). Somewhere to the right of \(u_x=\rho\tan x\), the curvature cubic must be strictly negative, as follows from \(D''(x)\ge0\) and the positive Green's kernel on the short arc. Here \(s\) and \(t\) are rescalings of the real part of the coefficient and the physical angle, respectively; we do not differentiate along the three-contact branch.

Let \(D_0\) be the defect at physical angle \(0\) for \(S=0\) and the symmetric endpoint \(y_0=\pi/(2p)\) at the same modulus. The purely imaginary criterion and contact count give \(D_0\ge0\) for \(\rho\ge\tau(p)\), with uniqueness of the root given by \eqref{maincritical}. The normalized formulas below verify \(D_0<0\) at \(\rho=(6/5)v\) and \(D_0>0\) at \(\rho=(17/10)v\), so
\begin{equation}
\fitdisplay{6/5<\tau(p)L<17/10,\qquad 6/5<r<21 .}\label{eq:P3}
\end{equation}
The exponent variable covers the entire closed interval \(0\le v\le0.434295\), whose right endpoint strictly exceeds \(1/\log 10\). At \(v=0\) we take the continuous limits of the scaled expressions below.

\subsubsection{Eliminating the left-endpoint power via the endpoint equation}

Set \(\omega=\cot(\pi/(2p))=\tan(b_0\sigma/p)=\sigma\alpha\). Measure the endpoint shift by \(\eta=(\cos y-\cos a_0)/(\cos y+\cos a_0)\in(0,1)\). For \(n=\pm1\), put
\[
\fitdisplay{I_n=1+n\eta,\quad J_n=1-n\eta\omega^2,\quad O=\omega/\rho,\quad
 M_n=J_n^2+2n s\omega I_n J_n+O^2 I_n^2 .}
\]
Dividing both endpoints by the same positive factor leaves endpoint vectors \((I_n,nJ_n/\omega)\). Hence the actual two-point quotient is
\[
\fitdisplay{R=(\rho/\omega)^p\frac{\sum_n M_n^m}{I_+^p+I_-^p}.}
\]
At cotangent endpoints, \(R_\eta=0\). Introduce \(\xi=\operatorname{atanh}\eta\) and \(U=\tanh(\sigma\xi)\), and define
\[
\fitdisplay{J=\frac{\sum_n M_n^{m-1}\partial_\eta M_n}{2\sigma\sum_n M_n^m}.}
\]
The logarithmic derivative of the denominator gives
\begin{equation}
\fitdisplay{J=\frac{U}{\sigma(1+\eta U)},\qquad
 U=\frac{\sigma J}{1-\sigma\eta J},\qquad
 \frac{2 I_+^\sigma}{I_+^p+I_-^p}=1+(1-\eta)\sigma J .}\label{eq:P4}
\end{equation}
The last equality follows directly from \(I_+^\sigma-I_-^\sigma=\sigma J(I_+^p+I_-^p)\). Thus even as the left endpoint approaches the vertical direction, the actual stationary-phase quotient satisfies
\begin{equation}
\fitdisplay{b_\eta:=\frac{\sigma\beta}{\rho}
 =\frac{(\rho/\omega)^\sigma}{\alpha}\,
  \frac{M_+^m+M_-^m}{2I_+^\sigma}[1+(1-\eta)\sigma J].}\label{eq:P5}
\end{equation}
Computing \(J\) requires no division by a tiny matrix derivative. Explicitly,
\[
\fitdisplay{\frac{\partial_\eta M_n}{\sigma}
 =-2n J_n\sigma\alpha^2
       +2s\alpha(J_n-I_n\omega^2)
       +2n(\sigma/\rho^2)\alpha^2 I_n .}
\]
When \(k\le1\) we have \(M_+\ge J_+^2\) and \(M_-\ge(J_- -O I_-)^2\). From \eqref{eq:P3} together with \(\sigma/v\le0.231\) and \(\alpha<1.6\), we get \(O<0.31\). To enclose all possible \(\eta\), start with \([0,1]\), compute the interval for \(J\), set \(W=J/(1-\sigma\eta J)\), and intersect with the interval for \(\tanh[W\,\operatorname{atanh}(\sigma W)/(\sigma W)]\). If the upper bound fails to guarantee \(\sigma W<1\), retain upper endpoint \(1\). Every contraction comes from \eqref{eq:P4}; convergence of the iteration itself is not assumed.

\subsubsection{Residual at the third point and its derivative}

Write \(h=y-x\), \(\gamma=\sigma h\), \(Q=1+2ku+u^2\), and
\[
\fitdisplay{c=\frac{\cot y}{\rho}=\frac{O I_+}{J_+},\quad
 M=\frac{k+c}{\sqrt{1+2kc+c^2}},\quad
 N=\frac{1+kc}{\sqrt{1+2kc+c^2}},\quad
 H=(|\cos y+w\sin y|/\cos x)^\sigma,\quad V_x=(\cos y/\cos x)^\sigma .}
\]
Propagating the \(p\)-sine tangent from the right endpoint to \(x\) gives
\begin{equation}
\fitdisplay{\begin{aligned}
 A&=1-V_x(\cos\gamma+t\sin\gamma),\\
 B&=Q^m-\rho H P_x,\qquad
 P_x=(M/\rho+Nt)\cos\gamma+(Mt/\rho-N)\sin\gamma,\\
 D(x)/q(x)&=\beta A-B,\\
 \frac{1}{p\rho}\partial_t(D/q)
 &=H[N\cos\gamma+(M/\rho)\sin\gamma]-(k+u)Q^{m-1}
                         -b_\eta V_x h\,\operatorname{sinc}\gamma .
\end{aligned}}\label{eq:P6}
\end{equation}
In \eqref{eq:P6}, \(\partial_t\) holds the two endpoints, the coefficients, and \(\beta\) fixed. At a third contact, both the height and this derivative vanish simultaneously. The projection formula comes from the real inner product with \((\cos y+w\sin y)/|\cos y+w\sin y|\). The subscript \(0\) denotes the corresponding quantity at \(s=\eta=t=0\).

Set \(\beta_0=(1+(\rho/\omega)^2)^m\) and \(b_c=\sigma\beta_0/\rho\). The symmetric two-point test with the same coefficients gives
\[
\fitdisplay{\beta\ge \frac{\beta_0}{2}\{(1+\delta)^m+(1-\delta)^m\},\qquad
 \delta=\frac{2s\omega}{1+O^2}\le\frac{2O}{1+O^2}<0.62 .}
\]
Setting \(c_\delta=m(1-m)(1-\delta)^{m-2}/2\), a second-order Taylor estimate on the two terms yields \(\beta\ge\beta_0(1-c_\delta\delta^2)\), with \(0<c_\delta<0.55\). On the candidate short arc, \(0<A\le\sigma L+1.3\sigma^2\). Therefore, setting
\begin{equation}
\fitdisplay{\begin{aligned}
 F={}&b_c\left[\frac{A-A_0}{\sigma}-
       0.55 \left(\frac{2s\alpha}{1+O^2}\right)^2
                       \sigma(\sigma/v+1.3\sigma^2)\right]\\
 &+ H P_x-H_0 P_0-\frac{Q^m-1}{\rho},
\end{aligned}}\label{eq:P7}
\end{equation}
we have \(D(x)/q(x)\ge D_0+\rho F\). On outer boxes, replacing \(0.55\) by a verified upper bound for \(c_\delta\) tightens the same lower bound.

We now give the singularity-free form used to evaluate \eqref{eq:P3}, \eqref{eq:P6}, and \eqref{eq:P7}. Set \(V=J_+^2+\omega^2 I_+^2\), so \(\cos y=\omega I_+/\sqrt V\), \(y=b_0-\arctan(\omega I_+/J_+)\), and the output modulus at the endpoint is \(\rho\sqrt{M_+/V}\). Putting
\[
\fitdisplay{l_0=-\log\alpha+\tfrac12\log(1+\omega^2),\qquad
 \ell=-\log I_++\tfrac12\log[V/(1+\omega^2)]-\tfrac12\log(1+t^2),}
\]
we have \(V_0=\exp[-\sigma/v-\sigma l_0]\) and \(V_x=V_0e^{-\sigma\ell}\). Writing \(\operatorname{exprel}(x)=(e^x-1)/x\) and \(\operatorname{sinc}(x)=\sin x/x\) (continuously extended at zero) and \(g_0=\sigma y_0\), we get
\begin{equation}
\fitdisplay{\begin{aligned}
 (A-A_0)/\sigma={}&V_0\ell\operatorname{exprel}(-\sigma\ell)
  +V_x[\tfrac12\sigma h^2\operatorname{sinc}^2(\gamma/2)
                    -t h\operatorname{sinc}\gamma]\\
 &-\tfrac12 V_0\sigma y_0^2\operatorname{sinc}^2(g_0/2),\\
 \rho A_0/\sigma={}&(r+\rho l_0)\operatorname{exprel}(-\sigma/v-\sigma l_0)
         +\tfrac12\rho V_0\sigma y_0^2\operatorname{sinc}^2(g_0/2),\\
 D_0={}& b_c\,\rho A_0/\sigma-1+\rho H_0P_0 .
\end{aligned}}\label{eq:P8}
\end{equation}
Similarly, \(M/\rho=[s+(\sigma/\rho^2)\alpha I_+/J_+]/\sqrt{1+2kc+c^2}\). Writing \(Q=1+j\) with \(j=2ku+u^2\),
\[
\fitdisplay{(Q^m-1)/\rho=u(2s+t)\,m\!\int_0^1(1+\lambda j)^{m-1}\,d\lambda .}
\]
Every term containing \(\log\rho\) appears as \(\sigma\log v+\sigma\log r\). Terms containing \(1/v^j\) are written as \(e^{-1/v}/v^j\) with \(j\le2\). All these functions are continuous at \(v=0\).

\subsubsection{Ruling out a third contact near the symmetric configuration}

The region \(0\le e=\eta\le1/4\), \(0\le t\le1/4\), \(0\le s\le1/2\) is treated separately. Set
\[
\fitdisplay{E(s,e)=J-\frac{\tanh(\sigma\operatorname{atanh}e)}
                      {\sigma[1+e\tanh(\sigma\operatorname{atanh}e)]}.}
\]
The interval verification program checks \(E_s>0\), \(E_e(0,e)<0\), and \(E(1/2,e)>0\) across the entire candidate \(v,r\) region, with \(E(0,0)=0\). Thus for each \(e\) there is a unique root \(s(e)\in[0,1/2)\), along which \(F\) is smooth. The required second derivatives are enclosed using \(s'=-E_e/E_s\) and \(s''=-(E_{ee}+2E_{es}s'+E_{ss}(s')^2)/E_s\). To compute \(F_{et}\) and \(F_{tt}\), one may use the last line of \eqref{eq:P6} with \(b_\eta\) replaced by \(b_c\) and multiplied by \(p\), since the quadratic upper bound subtracted in \eqref{eq:P7} is independent of \(t\).

For each fixed pair \(p,\rho\), set \(\lambda=\min(8,16D_0/\rho)\ge0\). Interval verification confirms across the entire small rectangle that
\begin{equation}
\fitdisplay{\nabla^2_{(e,t)} F(s(e),e,t)+\lambda I\ \succ 0 .}\label{eq:P9}
\end{equation}
At the origin \(F=0\), and its first derivatives vanish there as well: the common stationary phase makes the left and right tangent sines coincide, and reflection sends \((e,s,t)\) to \((-e,-s,-t)\), so the true normalized defect has zero gradient at the origin; the actual quotient \(\beta\) along this branch is even in \(e\), so \(\beta-\beta_0=O(e^2)\), and the subtracted term in \eqref{eq:P7} is also \(O(e^2)\), giving \(F\) the same gradient at the origin. Integrating \eqref{eq:P9} along line segments gives \(F+\lambda(e^2+t^2)/2>0\) at nonzero points. On this rectangle \((e^2+t^2)/2\le1/16\), so \(D_0\ge\rho\lambda(e^2+t^2)/2\). Combined with \eqref{eq:P7}, this rules out any third contact in this region, including as \(e,t\) tend to zero at arbitrary relative rates.

\subsubsection{Ruling out a third contact in the remaining parameter range}

Within \(0\le s,t\le480\), take the rectangles with \(\max(s,t)\ge1/2\) together with \([0,1/2]^2\). On the latter square, only genuine endpoints outside the small corner rectangle need to be checked. Any candidate must satisfy \(D_0\ge0\), possess a genuine endpoint satisfying \eqref{eq:P4}, allow zero height in \eqref{eq:P7}, contain zero in both the true height and slope enclosures from \eqref{eq:P5}--\eqref{eq:P6}, and have the curvature polynomial negative somewhere on \([u,2]\). Failure of any one condition excludes the entire box. Explicitly, the polynomial is
\[
\fitdisplay{\begin{aligned}
\mathcal C(\zeta)={}&(1-k^2)[\zeta^3-k\zeta^2-(2-\sigma-3\rho^2)\zeta
                            +(3-\sigma)\rho^2 k]\\
 &+\sigma[(\rho^2+k^2)\zeta^3+k(2+3\rho^2+k^2)\zeta^2+
                      3(1+\rho^2)k^2\zeta+(1+\rho^2)k].
\end{aligned}}
\]
When excluding by curvature, the entire interval \([u,2]\) is checked using cubic Bernstein coefficients. All other exclusions use outward-rounded intervals, bisecting the interval for \(\eta\) when necessary and applying \eqref{eq:P4} to each half; failure of splitting aborts that replay.

Shared interval arithmetic, series bounds, and machine rounding bounds follow the arithmetic specification in Appendix~\ref{highbox}. In addition, \(\sigma/v^j\) is monotonically increasing on \(0\le v\le0.434295\) for \(j\le2\), as is \(-\sigma\log v\), so outward bounds are taken directly from the two endpoints of the closed box. When \(v<1/200\), these quantities all lie in \([0,10^{-65}]\). Elsewhere, evaluate \(\exp(-1/(8v))\) first and square in interval arithmetic three times. For large slopes, arctangent uses the complementary formula; hyperbolic tangent for \(x>16\) uses \([1-3\cdot10^{-14},1]\). For \(\operatorname{atanh}(u)/u\), use \([1,(1-u^2)^{-1}]\) on \(0\le u\le0.01\) and the logarithmic difference elsewhere. Derivatives of the difference quotient of \(Q^m-1\) up to second order are enclosed via the integral above over \(\lambda\in[0,1]\). Interval Newton steps for roots use the verified interval for \(E_s\) as denominator, and the Hessian is differentiated via the root equation.

On certain boxes where \(v\ge0.30\) and the upper bound on \(\eta\) does not exceed \(0.95\), a second-order four-variable Taylor model may also be used directly to test the true height, true height minus \(D_0\), or its slope, with variables \(v,r,s,t\). First pick an approximate endpoint polynomial \(e_*\) in \(v,r,s\). Take an interval covering both the full range of \(e_*\) and the true endpoint enclosed by \eqref{eq:P4}, and verify \(E_e<0\) across that entire interval. If \(E_e\le-c<0\) there, adding \(\sup|E(s,e_*)|/c\) to the remainder of the approximate model necessarily covers every true root in the box. Then recompute the height and slope using the original two-endpoint matrix quotient and right tangent. Errors from picking the approximation or center-point iteration never enter the pass criterion directly. These models use the same outward remainder and Bernstein conversion arithmetic as in the \(11/10\le p<2\) case.

Executing the original verification with the arithmetic of this appendix, the five checks for \(1<p\le11/10\) comprise 3,109,678 passing terminal subboxes: 20 for the purely imaginary root, 15 for the stationary-phase root, 601,904 for the corner Hessian, 2,015,307 for the outer region, and 492,432 for the inner region. The master record separately verifies the digests of the source files used in the four bands covering \(11/10\le p<2\).

\clearpage

\section{\texorpdfstring{$11/10\le p<2$: ruling out the third contact outside the circle}{11/10≤p<2: ruling out the third contact outside the circle}}\label{highbox}
This appendix covers $11/10\le p<2$. On the short arc, fixing both endpoints and the test angle, we first adjust the real part to maintain stationarity and then differentiate with respect to the squared radius. All residuals are evaluated only on the indicated true stationary roots. At unbalanced points on the critical circle, replacing the first strict inequality in \eqref{eq:T2} by equality suffices; both the stationary-root enclosure below and the critical surface \eqref{eq:T10} include that endpoint.
\subsection{Two-point quotient, stationary equation, and critical radius}

In this appendix we write locally \(\sigma=p-1\), \(\epsilon=2-p\), \(m=p/2\), \(d=\pi/p\), and \(K=\tan(d/2)\), and denote the left endpoint angle by \(a\) (i.e., \(a_0\) of Section~\ref{first}) and its slope by \(A=\tan a\), distinct from the complex coefficients of the main theorem and the homonymous symbols in the preceding two sections. Normalize \(w=S+i\sqrt{z-S^2}\), where \(z=|b_{\rm op}/a_{\rm op}|^2\). If a genuine third contact \eqref{unwanted} exists in the strict exterior, then
\begin{equation}
\fitdisplay{\tau(p)^2<z<z_0=(3-p)/3,\quad 0<S<\sqrt z,\qquad
 -\pi/2<a=y-d<0<x<y<d/2 .}\label{eq:T2}
\end{equation}
At \(a,x,y\) we have \(D=D_\theta=0\), and \(D\ge0\) on the full interval \([y-\pi,a+\pi]\). Thus the endpoint quotient attains the global two-point maximum. Measuring the common endpoint shift by \(\eta=(\cos y-\cos a)/(\cos y+\cos a)\in(0,1)\), we have \((1+\eta)/(1-\eta)=\exp(2\operatorname{atanh}\eta)\). Set \(I_\pm=1\pm\eta\), \(W_+=K-\eta/K\), and \(W_-=-K-\eta/K\). After dividing both endpoints by a common positive factor, their input and Hilbert-transform components are \((I_+,W_+)\) and \((I_-,W_-)\), with physical slopes \(T=\tan y=W_+/I_+\) and \(A=\tan a=W_-/I_-\). The actual two-point quotient is
\begin{equation}
\fitdisplay{R(\eta,S,z)=\frac{F_+^m+F_-^m}{I_+^p+I_-^p},\qquad
 F_\pm=I_\pm^2+2SI_\pm W_\pm+zW_\pm^2 .}\label{eq:T3}
\end{equation}
The common stationary-phase equation for the left and right endpoints is \(E=\partial_\eta[(R-1-z)/\epsilon]=0\). At \(p=2\) we take the continuous limit of the normalized quantities.

Denote the positive root on the axis by \(z_c=\tau(p)^2\). Set \(g_K=(K-1/K)/\epsilon=(\pi/p)\operatorname{tanc}(\pi\epsilon/(2p))\), where \(\operatorname{tanc}(u)=\tan(u)/u\), and put \(L_K=\tfrac12\log(1+K^2)\), \(l=\tfrac12\log(1+zK^2)\). Then \(z_c\) is the unique positive root of
\begin{equation}
\fitdisplay{\Phi(p,z)=zK[K g_K/(K+1)-L_K\operatorname{exprel}(\epsilon L_K)]
                         -l\operatorname{exprel}(\epsilon l)=0 ,}\label{eq:T4}
\end{equation}
where \(\operatorname{exprel}(u)=(e^u-1)/u\), continuously extended at zero. Multiplying the central defect on the axis by \((1+zK^2)^{1-m}\) gives \(1+z(K^2-K\cos(d/2)^{-\epsilon})-(1+zK^2)^{\epsilon/2}\), and dividing by \(\epsilon\) yields \eqref{eq:T4}. This function is strictly convex, and \eqref{maincritical} defines its positive root. Interval verification separates the root from the origin and provides a quantitative lower bound \(\Phi_z>0\) on the isolating interval.

\subsection{Parameter bounds for candidate contact points}

Write \(X=\tan x/K\). To the right of a genuine third contact there exists \(t>KX\) where the curvature cubic satisfies \(C(t)<0\), with \(\sqrt z\,t<2\). This follows from the positive Green's kernel of the double contact on the right short arc and the cubic curvature decomposition. Explicitly,
\begin{equation}
\fitdisplay{\begin{aligned}
C(t)={}&S[\sigma(1+z)+(4-p)(z-S^2)]\\
&+[z(3z+p-3)+(2p-3\epsilon z)S^2]t\\
&+S[z(2p-3+3\sigma z)+pS^2]t^2
 +z[z(1+\sigma z)-\epsilon S^2]t^3 .
\end{aligned}}\label{eq:T5}
\end{equation}
Necessary restrictions on the four contiguous exponent bands are listed below. Finite decimals denote the corresponding exact rational numbers.

\begin{center}\small
\begin{tabular}{@{}cccc@{}}\toprule
Exponent band & \(b(p)\), upper bound on \(\eta\) & \(h(p)\), upper bound on \(X\) & Isolating interval for \(z_c\) \\\midrule
\(1.7\le p\le2\) & \(0.225+0.32(2-p)\) & \(0.589\) & \((0.29,0.37)\) \\
\(1.4\le p\le1.7\) & \(0.321+0.72(1.7-p)\) & \(0.534+0.16(p-1.5)\) & \((0.34,0.395)\) \\
\(1.2\le p\le1.4\) & \(0.5+1.2(1.4-p)\) & \(0.53+0.22(p-1.4)\) & \((0.35,0.395)\) \\
\(1.1\le p\le1.2\) & \(0.733+1.94(1.2-p)\) & \(0.295+0.90(p-1.1)\) & \((0.288,0.365)\) \\
\bottomrule\end{tabular}\end{center}

On the first two bands, set \(B_0=3-p-3z\), \(M=zB_0/(2p-3\epsilon z)\), and \(C_3^-=z[z(1+\sigma z)-\epsilon M]\). If \eqref{eq:T5} takes a negative value on the positive half-axis, since the quadratic term is nonnegative while the constant and leading coefficients are positive, one must have
\begin{equation}
\fitdisplay{S^2<M,\quad (KX)^2<\frac{z B_0}{C_3^-},\quad
 S<\frac{2(zB_0)^{3/2}}{3\sqrt{3C_3^-}[\sigma(1+z)+(4-p)(z-M)]} .}\label{eq:T6}
\end{equation}
The last inequality uses the maximum of the difference between the linear and cubic terms. Each upper bound may be evaluated at \(z=z_c\): the sign of \(M'\) is determined by \(2p(3-p-6z)+9\epsilon z^2\), which decreases strictly in \(z\) and is already strictly negative at the left endpoints \(p\ge1.7, z\ge0.29\) and \(p\ge1.4, z\ge0.34\) (where it also decreases with \(p\)), so \(zB_0,M\) decrease while \(C_3^-,z-M\) increase. Interval verification converts \eqref{eq:T6} into the \(X\)-bounds in the table and yields \(S<0.016\) and \(S<0.06\), respectively.

On the third and fourth bands, set \(u=\sqrt z\,t\) and \(k=S/\sqrt z\). Then \(C(t)/\sqrt z\) equals
\[
\fitdisplay{(1-k^2)[u^3-ku^2-B_0u+(4-p)zk]
  +\sigma[(z+k^2)u^3+k(2+3z+k^2)u^2+3(1+z)k^2u+(1+z)k].}
\]
For fixed \(k,u\ge0\) with \(k\le1\), this expression is nondecreasing in \(z\). Interval verification checks the entire square \(0\le k\le1\), \(0\le u\le2\) at \(z_c\): whenever \(k\ge s_0(p)/\sqrt{z_c}\) or \(u\ge\sqrt{z_c}\,K h(p)\), the expression is strictly positive, where \(s_0=0.115-0.35(p-1.2)\) on the third band and \(s_0=0.233-1.18(p-1.1)\) on the fourth. Thus any genuine contact satisfies \(S<s_0\sqrt{z/z_c}\) and \(X<h(p)\).

On the resulting interval for the real part, interval verification confirms \(E<0\) for \(b(p)\le\eta\le1\), ruling out those endpoints. Whenever monotonicity is used to push \(S\) to its upper bound, the program first verifies \(E_S>0\) on the whole box. At a possibly vertical left endpoint, the continuous extension of \(I^\sigma\log I\) is used; on \(I\in[0,t]\subset[0,1]\), its absolute value is enclosed by \(\max I^{\sigma_0}|\log I|\), where \(\sigma_0\) is the lower bound of the exponent on the box, equal to \(t^{\sigma_0}|\log t|\) when \(t\le e^{-1/\sigma_0}\) and bounded by \(1/(e\sigma_0)\) otherwise.

\subsection{Real part of the stationary point and tangent residual}

For every \(0\le\eta\le b(p)\) and \(z_c\le z\le z_0\), interval verification provides a closed interval enclosing all candidate real parts, on which \(E_S>1/2\) and \(E\) has opposite signs at the two endpoints. On the first three exponent bands, the slightly widened intervals are \([-0.01,0.05]\), \([-0.022,0.16]\), and \([-0.04,0.36]\). On the fourth band the upper endpoint is set to \((39/40)\sqrt z\) and the lower endpoint slightly below \(-0.04\), verifying \(E_S>1/2\) across this \(z\)-dependent interval all the way to \(\eta=1\). On all bands \(S^2<z\). Thus each box contains a unique genuine stationary-phase root \(S=S(p,\eta,z)\). Holding \(\eta\) fixed keeps both physical endpoint angles fixed.

Set \(D_e=\sum I_\pm^p\), \(L_\pm=\tfrac12\log F_\pm\), and \(h_e(l)=l\operatorname{exprel}(-\epsilon l)\). The singularity-free matrix formula is
\begin{equation}
\fitdisplay{\begin{aligned}
\frac{R-1-z}{\epsilon}
=\frac{1}{D_e}\big[&
 2zK g_K(1-\eta^2/K^2)+4S\eta g_K\\
 &-\sum F_\pm h_e(L_\pm)+(1+z)\sum I_\pm^2h_e(\log I_\pm)\big].
\end{aligned}}\label{eq:T7}
\end{equation}
Its \(S\)-derivative equals \(p[2g_K\eta-\sum I_\pm W_\pm h_e(L_\pm)]/D_e\); the program differentiates the latter with respect to \(\eta\) to verify \(E_S\).

Set \(t=\tan\theta\), \(Q=1+2St+zt^2\), and \(C_0=z+iS\), using the principal power on the right half-plane. Introduce
\[
\fitdisplay{f(t)=[1+z-Q^{p/2}-\operatorname{Re}\{C_0(1+it)^p\}]/\epsilon .}
\]
Subtracting the function spanned by \(1,\operatorname{Re}(1+it)^p,\operatorname{Im}(1+it)^p\) gives \(D/(q\epsilon)\), where \(q=|\cos\theta|^p\). Writing \(L=\tfrac12\log(1+t^2)\) and \(L_Q=\tfrac12\log Q\),
\begin{equation}
\fitdisplay{\begin{aligned}
c&=h_e(L)+\tfrac12\epsilon\theta^2 e^{-\epsilon L}\operatorname{sinc}^2(\epsilon\theta/2),&
s&=e^{-\epsilon L}\theta\operatorname{sinc}(\epsilon\theta),\\
f&=Q h_e(L_Q)+[z(1-t^2)-2St]c-[2zt+S(1-t^2)]s,\\
f'/p&=(S+zt)[h_e(L_Q)-c]-(z-St)s .
\end{aligned}}\label{eq:T8}
\end{equation}
This removes the common vanishing factor as \(p\uparrow2\). Put
\[
\fitdisplay{M_y=f'(T)\cos^\sigma y,\quad V_a=f'(A)\cos^\sigma a,\quad
 N_y=(-M_y\cos d-V_a)/\sin d.}
\]
The interpolating function determined by the two endpoint slopes may be taken as
\[
\fitdisplay{P(t)=\frac{(1+t^2)^{p/2}}p
     [M_y\sin(p\theta-\sigma y)-N_y\cos(p\theta-\sigma y)] .}
\]
Direct differentiation gives \(P'(t)=(1+t^2)^{\sigma/2}[M_y\cos(\sigma(\theta-y))+N_y\sin(\sigma(\theta-y))]\), which equals \(f'(T)\) and \(f'(A)\) at \(T\) and \(A\), respectively. On a genuine stationary phase, the left endpoint value also closes, so
\begin{equation}
\fitdisplay{H(p,\eta,X,z)=f(KX)-f(T)-P(KX)+P(T)
               =\frac{D(\arctan(KX))}{\epsilon q(\arctan(KX))}.}\label{eq:T9}
\end{equation}
Here \(S=S(p,\eta,z)\), and a third contact must satisfy \(H=0\).

On \(1.1\le p\le1.2\), the left slope may be large in magnitude, so the program computes \eqref{eq:T9} directly from the right tangent of the same genuine matrix. Set \(t=KX\), \(\theta=\arctan t\), \(h=y-\theta\), \(v=\cos y/\cos\theta\), \(Q_T=1+2ST+zT^2\), and \(L_T=(z-1)T+S(1-T^2)\). The exact formulas are
\[
\fitdisplay{\begin{aligned}
 \epsilon H={}&R\,[1-v^\sigma(\cos(\sigma h)+t\sin(\sigma h))]
        -Q(t)^m+v^p Q_T^{m-1}[Q_T\cos(ph)-L_T\sin(ph)],\\
 \frac{\epsilon H_X}{pK}={}&-Rv^\sigma\sin(\sigma h)-(S+zt)Q(t)^{m-1}\\
 &+v^\sigma\cos y\, Q_T^{m-1}
       [Q_T\sin(y+\sigma h)+L_T\cos(y+\sigma h)].
\end{aligned}}
\]
Here \(R\) is always the two-endpoint quotient \eqref{eq:T3}; at stationarity the right and left tangents coincide. This avoids subtracting two large primitive minorants at a nearly vertical left endpoint.

\subsection{Residual estimates from the critical circle to the exterior}

The critical-surface verification establishes, across all four contiguous exponent bands,
\begin{equation}
\fitdisplay{H(p,\eta,X,z_c)>0
 \quad\big(0\le\eta\le b(p),\ 0\le X\le h(p),\ (\eta,X)\ne(0,0)\big).}\label{eq:T10}
\end{equation}
On the corner rectangle \(0\le\eta\le1/32\), \(0\le X\le1/16\), the verification shows directly that the Hessian in \((\eta,X)\) is strictly positive definite. At \(\eta=X=0\) the value is exactly zero by \eqref{eq:T4}. Reflection flips the signs of \(S,\eta,X\) and swaps the two endpoints, and the local stationary phase is unique, so both first derivatives vanish identically. Integrating along line segments from the origin gives strict positivity. The remainder of the critical surface is verified directly via a strict lower bound on \(H\).

On \(1.1\le p\le1.7\), four-variable interval verification proves \(\partial_z H>0\) on the actual root. The program first computes \(S_z=-E_z/E_S\) and then compares total derivatives using the defect formulas above with \(p,\eta,X\) held fixed. On \(1.7\le p<2\), a purely polynomial proof is available. Set
\[
\fitdisplay{B=Q C_S-(6-p)tC,\quad Z=QC_z-\tfrac12(6-p)t^2C,\quad W=Z_t B-Z B_t .}
\]
The third-order operator \({\cal T}_p=(1+t^2)\partial_t^3+2\epsilon t\partial_t^2-\sigma\epsilon\partial_t\) annihilates the minorant space and satisfies \({\cal T}_pH=pQ^{m-3}C\), viewing \(H\) as a function of the physical slope \(t\). Splitting the range of \(\eta\) into five segments:

\begin{center}\small
\begin{tabular}{@{}cc@{}}\toprule
\(\eta\) & \(\lambda\) \\\midrule
\([0,0.1]\) & \(0.15\) \\
\([0.1,0.2]\) & \(0.35\) \\
\([0.2,0.25]\) & \(0.5\) \\
\([0.25,0.28]\) & \(0.6\) \\
\([0.28,0.322]\) & \(0.68\) \\
\bottomrule\end{tabular}\end{center}

Ten rational tensor Bernstein boxes verify \(B-\lambda Z>0\) and \(W>0\) over the entire corresponding interval \([A,T]\) on each segment. Explicitly, \(1\le K<53/40\), so for a given segment \([l,h]\) the full slope range is contained in \([-(53/40+h/(53/40))/(1-h),\, (53/40-l/(53/40))/(1+l)]\).

To check the direction of comparison, denote by \(\mathcal A\) the left-endpoint value of the slope interpolation in \eqref{eq:T9} without yet enforcing stationarity. Then \(\mathcal A\) is a positive multiple of \(E\), with the factor depending only on the angles and \(p\). Explicitly, form a normalized defect from the actual two-point quotient and the right tangent sine; it has zero value at both endpoints, zero right slope, and left slope with respect to \(t\) equal to \(-\cos^2 a\,(q(a)+q(y))R_\eta/(\epsilon q(a)y_\eta)\), where \(y_\eta<0\). The two interpolations differ by a minorant function vanishing in value and slope at the right endpoint, whose derivative divided by \(\omega(t)=\operatorname{Re}(1+it)^\sigma>0\) is affine in \(v(t)=\tan(\sigma\arctan t)\), interpolating from the negative of the left slope above to zero at the right endpoint. Integrating back to the left endpoint yields the stated positive multiple, so \(\mathcal A_S>0\).

By the third-order factorization, \({\cal T}_pG\) has the same sign as \((G'/\omega)_{vv}\). For the direction \(\partial_S-\lambda\partial_z\), the source term has the same sign as \(B-\lambda Z>0\). Both endpoint interpolation slopes are constant, so the \(t\)-derivative of the directional derivative divided by \(\omega\) vanishes at both endpoints and is strictly negative in the interior. Integrating leftward from the zero right-endpoint value gives \(\mathcal A_S-\lambda\mathcal A_z>0\). Writing \(\dot S=-\mathcal A_z/\mathcal A_S\) along the stationary-phase root, we obtain \(1+\lambda\dot S>0\). After normalizing by a positive weight, the source term of the radius derivative is
\[
\fitdisplay{\frac{Z+\dot S B}{B-\lambda Z}
 =(1+\lambda\dot S)\frac{Z}{B-\lambda Z}+\dot S .}
\]
This expression is strictly increasing in \(t\), since \((Z/(B-\lambda Z))'=W/(B-\lambda Z)^2>0\). Set \(k=\dot H'/\omega\). Then \(k\) vanishes at both endpoints and \(\int_A^T\omega k\,dt=0\). By what was just proved, \(k_{vv}\) must change sign once from negative to positive; otherwise \(k\) would have fixed sign, contradicting zero integral. Thus \(k\) changes sign in the interior once from positive to negative: it must take both signs, Rolle's theorem rules out more than one interior zero, and the opposite order would force \(k_v\) to be negative, then positive, then negative, contradicting decreasing then increasing. From \(\dot H(A)=\dot H(T)=0\) it follows that \(\dot H>0\) on the entire open arc.

Therefore, on all four exponent bands, we can integrate from \(z_c\) to any candidate \(z\) along the same genuine stationary-phase root with \(p,\eta,X\) held fixed. By \eqref{eq:T10}, \(H>0\) there, contradicting \(D(x)=0\). This completes the exclusion on this exponent range.

\subsection{Interval arithmetic and error control}

The basic geometry, critical-surface, and radius programs all perform interval tests on entire closed boxes. A box that fails to pass is bisected along one coordinate into two abutting closed boxes; any unresolved box causes replay to fail. Exponent splittings use the same endpoint functions, widened slightly outward to cover the designated rational numbers.

The critical surface uses fourth-order trivariate Taylor polynomials in the exponent, endpoint shift, and test slope. The radius derivative for \(11/10\le p\le17/10\) uses fourth-order four-variable polynomials, adding the squared radius. Each model represents \(P(\xi)+[-r,r]\) on \(\xi\in[-1,1]^d\), with coefficients interpreted as exact binary numbers corresponding to binary64 values. Both root models first construct an approximate solution and then verify the residual: \(\Phi(p,P_z)\) for the \(z_c\)-polynomial \(P_z\), and \(E(p,\eta,z,P_S)\) for the stationary-phase polynomial \(P_S\). Inside the proven isolating intervals, errors are controlled by the true denominator lower bounds \(\Phi_z\) and \(E_S>1/2\), respectively; machine precision used in constructing the approximate solution never enters the pass criterion. Radius derivatives and Hessians are obtained by implicit differentiation of the root equations, never by formally differentiating a remainder that carries only function-value bounds.

Each endpoint of a basic arithmetic operation is widened outward by \(2^{-49}(1+|u|)\), covering one IEEE binary64 operation plus the rounding of the widening itself. Candidate endpoints of square roots are rechecked by squaring in interval arithmetic. Logarithms reduce the input by integer powers of \(2\) into \([1,2]\) and use the degree-49 series for \(\operatorname{atanh}((x-1)/(x+1))\), including for \(\log2\) itself. For \(|r|\le1/3\), Horner recurrence error is controlled by a geometric series of ratio at most \(1/9\), keeping the error in \(\log2\) below \(2\cdot10^{-15}\); after multiplying by at most \(30\), an outward widening of \(2\cdot10^{-13}\) covers it. Arctangent is reduced to \(|r|\le3/5\), truncated at degree \(79\), and widened outward by \(10^{-13}\). The constant \(\pi\) reuses an integer enclosure from Machin's identity.

Exponential, sine, cosine, \(\operatorname{sinc}\), \(\operatorname{exprel}\), and required derivatives use degree-40 series. On verified arguments \(|r|\le4.00000001\), the tail is at most \(e^{|r|}|r|^{41}/41!\), and the accumulated coefficient and Horner error is at most \(\gamma_{130}e^{|r|}<10^{-12}\), where \(\gamma_j=j2^{-53}/(1-j2^{-53})\). An outward widening of \(2\cdot10^{-12}\) is applied. Exponentials divide the argument by \(16\) before evaluation and restore by four outward interval squarings. Full-interval enclosures of \(\operatorname{sinc}^{(j)}\) also use the upper bound \(1/(j+2)\) on the magnitude of the next derivative, directly from its cosine integral.

When multiplying polynomials, the sum of absolute values of all truncated terms (grouped by total degree) is added to the remainder, along with the two cross terms and the remainder product. Sums of absolute values and remainder bounds are multiplied by \(1+2\cdot10^{-13}\), plus \(10^{-299}\) to cover subnormal numbers. Models hold at most \(300\) coefficients; fourth-order trivariate and four-variable models have only \(35\) and \(70\). Total convolution rounding uses \(5\cdot10^{-13}\|P\|_1\|Q\|_1\), exceeding \(\gamma_{2\cdot300+3}\|P\|_1\|Q\|_1\). Additions and scalar multiplications account for rounding separately. Elementary functions are expanded around exact binary constant terms, using geometric tail bounds for reciprocals and logarithms, logarithmic series tails based on the distance \(\sqrt{1+c^2}\) to complex poles for arctangent, and full-interval derivative bounds for exponentials and trigonometric functions. Remainders also use \(\operatorname{exprel}^{(j)}(u)=\int_0^1 v^j e^{vu}\,dv\) and trigonometric integrals for \(\operatorname{sinc}^{(j)}\). Whenever a required expansion radius cannot be guaranteed, the box is bisected further.

Positivity is tested either directly via the sum of absolute coefficients or by converting the polynomial to the tensor Bernstein basis and subtracting the remainder. On \([-1,1]\), the degree-\(N\) elevation coefficient of \(t^k\) is \(\sum_j(-1)^{k-j}\binom{k}{j}\binom{N-k}{i-j}/\binom{N}{i}\), whose numerator is a small integer of magnitude at most the denominator. Rounding of tensor multiplication and dot products of at most \(300\) terms is covered by an additional \(5\cdot10^{-13}\|P\|_1\) bound. All of the above are rigorous bounds over entire boxes; finite-point evaluations are used only to construct approximate solutions and for calibration.

\subsection{Parameter-domain coverage and replay procedure}\label{radius:replay}
This subsection records only the computations required for Theorem~\ref{mapmain}. The goal is not to sample \(B_2=B_3\) at isolated points, but to rule out candidate contacts box by box across the entire closed parameter domain derived in Appendices~\ref{lowbox} and~\ref{highbox}. Any box not excluded by its interval bound is bisected further; an unfinished subbox may never be treated as excluded.
\subsubsection{Audit of rounding and truncation errors}

Each endpoint of the original scalar interval arithmetic is widened outward by \(2^{-49}(1+|x|)\). For IEEE binary64 operations with round-to-nearest and \(u=2^{-53}\), one normal operation incurs error at most \(u|x|/(1-u)\), plus \(2^{-1074}\) for subnormals. The arithmetic of the widening term and the final rounded addition/subtraction still cover this error. Square roots use the library function only for candidate endpoints, which are then reverified by directed squaring. The independent replay uses adjacent representable floating-point numbers for basic arithmetic and encloses \(\pi\) via \(\pi/4=\arctan(1/2)+\arctan(1/3)\) with rational alternating series. Logarithms, arctangents, exponentials, and trigonometric functions are all reimplemented with independently set widenings. Only finite basic operations are used on the domain, and positivity is decided strictly from interval endpoints.

The original logarithm reduces the input to \([1,2]\) and evaluates both \(\log\) and \(\log2\) via the \(\operatorname{atanh}\) series with \(|r|\le1/3\). Truncating at degree \(49\) leaves tail bound \((1/3)^{51}/[51(1-1/9)]\). Each Horner step multiplies prior error by at most \(1/9+O(u)\), so including coefficients, rounding of \(r^2\), and the final multiplication, the error in \(\log2\) is below \(2\cdot10^{-15}\). At most \(30\) reduction steps plus the final addition remain below \(2\cdot10^{-13}\). The original arctangent tail is below \((3/5)^{81}/81\), and including coefficient and Horner errors stays below \(10^{-13}\).

In the original degree-40 expansion, rounding of factorials up to \(40\), coefficient arithmetic, and Horner evaluation are controlled by \(\gamma_{130}\exp(|x|)\), where \(\gamma_n=nu/(1-nu)\). For \(|x|\le4.00000001\), integer and rational remainders verify \(\exp(|x|)<55\) and
\[
\fitdisplay{55\left(\gamma_{130}+\frac{4.00000001^{41}}{41!}\right)<2\cdot10^{-12}.}
\]
Derivatives of \(\operatorname{exprel}\) and \(\operatorname{sinc}\) satisfy the same or smaller coefficient bounds via their integral representations. The replay uses degree-44 even/odd split evaluation with \(2^{-38}\) widening, verifying via the same exact inequality that \(\gamma_{180}\) and the degree-45 remainder are covered. In the \(1<p\le11/10\) check, \(e^{-1/v}/v^j\) increases monotonically on \(0<v\le0.434295\) for \(0\le j\le2\), as does \(-e^{-1/v}\log v\). For \(v<1/200\), substituting \(1/v=200\) on the right gives the \(10^{-65}\) upper bound; for \(v\ge1/200\), directed squaring restores the exponential.

Coefficients of total-degree Taylor models are interpreted as exact binary numbers. Truncated products are summed by total degree into the absolute remainder, together with cross terms between function remainders and polynomials. Even at the maximum allowed \(300\) coefficients, the error in each output coefficient's sum of products is bounded by \(\gamma_{603}\|P\|_1\|Q\|_1\), below the original \(5\cdot10^{-13}\|P\|_1\|Q\|_1\). The error in the sum of absolute coefficients is below the original relative widening \(2\cdot10^{-13}\). Every step also carries an absolute guard of \(10^{-299}\), covering subnormal errors in finite sums. Each univariate weight in the Bernstein dot product has magnitude at most \(1\), and at most four weights are multiplied, so cumulative rounding is likewise covered by \(5\cdot10^{-13}\|P\|_1\). Geometric tail bounds for reciprocals and logarithms, the distance to \(\pm i\) for arctangent, and integral remainders for entire functions correspond to the three expansion types in the code; the replay enlarges the margins at each of these points.

\subsubsection{Subdivision and coverage of the parameter domain}

For \(11/10\le p<2\), the four band endpoints are \(11/10,6/5,7/5,17/10,2\). Each binary64 boundary is decoded to an exact rational number, verifying that the three closed pieces of each band share exact edges. From the highest band to the lowest, the maximum upper bounds on endpoint shift and test slope are \((.321,.589)\), \((.537,.566)\), \((.74,.53)\), and \((.927,.385)\), all strictly inside the boxes used by the program. The corresponding upper bounds on \(z_0\) are \(13/30,8/15,3/5,19/30\). On the critical surface, the corner, lower-strip, and right-strip closed rectangles cover the entire bounding box. Every bisection uses the same floating-point midpoint as the common edge of both children, leaving no real-number gaps. The leaf relation \(N_{\rm nodes}=2N_{\rm leaves}-1\) serves as an extra integrity check; coverage itself follows from the root box, shared-edge bisection, and necessity of each filter.

From the critical circle to any candidate radius, \(p,\eta,X\) are held fixed. The matrix stationary-phase root has opposite signs at the two endpoints and satisfies \(E_S>1/2\) throughout. On the smallest finite band, eliminating large \(\eta\) uses the sign at the upper end of the real-part interval, requiring monotonicity first. The separately verified \texttt{rootD} covers all \(0\le\eta\le1\) and the full real-part segment from its lower enclosure up to \(39\sqrt z/40\), and every candidate satisfies \(S\le .233\,\sqrt{z/.288}<39\sqrt z/40\), so the invocation is valid. Both the critical-root and real-part-root Taylor polynomials are enclosed via residuals and derivative lower bounds, and Hessians or radius derivatives of the true height are recomputed via implicit differentiation.

On \(17/10\le p<2\), rational lower bounds for \(B-\lambda Z\) and \(Z'B-ZB'\) are computed independently. Each variable undergoes the homogeneous substitution \(t=(l+hX)/(1+X)\) and multiplication by \((1+X)^n\); dividing the resulting power coefficients by binomial coefficients yields the Bernstein control points. Regenerating all control points from the two polynomials in integer arithmetic reproduces the exact two minimum fractions on every box. All ten boxes are also verified to lie inside the corresponding five bounding boxes, to have pairwise disjoint interiors, and to have volumes summing to the bounding-box volumes. If any point were missing from a finite union of closed boxes, its relatively open complement would have positive volume; hence the bounding boxes are completely covered.

Fixing the endpoint slopes \(A<T\), set \(\omega=\operatorname{Re}(1+it)^{p-1}\) and \(v=\tan((p-1)\arctan t)\). The normalized defect \(V\) preconstructed from the right tangent satisfies \(V(A)=V(T)=V'(T)=0\). The left-endpoint residual of the two-slope interpolation satisfies
\[
\fitdisplay{H(A)=\frac{V'(A)}{\omega(A)}
 \int_A^T\omega(t)\frac{v(T)-v(t)}{v(T)-v(A)}\,dt,\qquad
 V'(A)=-\frac{\cos^2(a_0)[q(a_0)+q(y)]}{(2-p)q(a_0)y_\eta}\,R_\eta .}
\]
Because \(y_\eta<0\), this confirms the positive sign of the multiplier used in the appendix for the rotation comparison. The factored operator is \((1+t^2)\omega(v')^2\partial_v^2(F'/\omega)\), with \(-\mathcal T_p Q^{p/2}=p(2-p)Q^{p/2-3}C\). Along the stationary-phase root, the relative ratio of the normalized radius source term is strictly increasing. Both endpoint slopes and the positively weighted integral vanish, so the radius derivative rises then falls and stays positive in the interior. The other three exponent bands directly provide positive lower bounds for the same radius derivative.

For \(1<p\le11/10\), the continuous range of \(v=1/\log(1/(p-1))\) lies inside \([0,0.434295]\). The replay checks 160 outer and 16 inner rectangles on each of the four \(v\)-slices, totaling 704 contact rectangles, together with checks for the axis root, stationary-phase root, and corner Hessian. At the \(p\downarrow 1\) end there is no smallest positive cutoff for \(p-1\). Handing off the inner check to the corner test happens only on \(s\le1/2\), \(\eta,t\le1/4\); boxes crossing \(\eta=1/4\) still retain the upper half. Second derivatives along \(s(\eta)\) are obtained from the root equation. For each genuine pair \(p,\rho\), \(\lambda=\min(8,16D_0/\rho)\) is a single constant; each box adds its lower bound to the Hessian diagonal, so the verified positive definiteness holds for this common constant as well. Integrating along line segments from the origin rules out any nonzero double contact, allowing \(s,t\) to approach zero at arbitrary relative rates.

The independent replay for \(1<p\le11/10\) completes with 20 terminal subboxes for the axis root, 15 for the stationary-phase root, 601,904 for the corner, 2,015,307 for the outer region, and 492,432 for the inner region. On the critical circle for \(11/10\le p<2\), the four exponent bands use 944, 3,411, 34,124, and 20,235 non-corner terminal subboxes, respectively, and all ten exact rational boxes for \(17/10\le p<2\) are reconstructed. After widening the rounding error bounds, several terminal subbox counts differ from the initial run, while every subdivision still closes completely. Independently re-solving the stationary phase from the original trigonometric matrices, test points at \(1+e^{-70},\sqrt2,(1+\sqrt5)/2,2-2^{-40}\) and both coordinate charts at the seam \(11/10\) verify that the residual, the slope for \(1<p\le11/10\), and the radius derivative for \(11/10\le p<2\) all fall inside the intervals produced by the independent replay. These points check the formulas; the continuous-exponent conclusion comes from the full-box checks.

\subsubsection{How to run the replay program}
The companion archive \verb|Critical_Radius_Verification.zip| contains only the replay material for the critical radius, together with rational-arithmetic checks for the fixed example in the main text and Appendix~\ref{appbound}. After unpacking, run from the directory containing \program{README.md}:
\begin{quote}
\verb|node ri_three_tasks_review_2026-11-08/review_replay.cjs|
\end{quote}
The program rebuilds the verification record using independent scalar intervals and widened Taylor rounding bounds, checking basic arithmetic and bounding-box coverage first, followed by each exponent band. The final line of a successful replay is
\begin{quote}
\program{INDEPENDENT ARITHMETIC AND COVERAGE PASS}.
\end{quote}
This checks the interval inequalities and coverage; it does not replace the analytic reduction in the main text from failure of a minorant to an extra double zero. Software versions, check scope, and file digests are listed in the documentation inside the archive.

\section*{Acknowledgments}
The author used AI tools to explore proof strategies, develop parts of the arguments, assist with calculations, and draft, translate, and edit the manuscript. The author checked the proofs and all calculations reported in the paper and takes full responsibility for the results and the final text.

\endgroup
\end{document}